\documentclass[12pt, reqno]{amsart}
\usepackage{}
\usepackage{cancel}
\usepackage{xcolor}
\usepackage{stmaryrd}
\usepackage{amsmath}
\usepackage{amsfonts}
\usepackage{amssymb}
\usepackage{mathrsfs}
\usepackage{longtable}
\usepackage[all,cmtip]{xy}           %xypic macro for latex2.09
\usepackage{xspace}
\usepackage{bbding}
\usepackage{makecell}
\usepackage{txfonts}
\usepackage[shortlabels]{enumitem}
\usepackage{cite}
\usepackage{ulem}
\usepackage{tikz}
\usepackage{titletoc}
\usepackage{enumitem}
\setlistdepth{10}
\usepackage{ifpdf}
\ifpdf
 \usepackage[colorlinks,final,hyperindex]{hyperref}
\else
 \usepackage[colorlinks,final,backref=page,hyperindex,hypertex]{hyperref}
\fi
\usepackage[active]{srcltx}

\makeatletter

\begin{document}
\newcommand {\emptycomment}[1]{} %to remove paragraphs
% Editorial revisions in this round are printed in blue.
\newcommand{\RevisionBlue}[1]{{\color{blue}#1}}

\baselineskip=15pt
\newcommand{\nc}{\newcommand}
\newcommand{\delete}[1]{}
\nc{\mfootnote}[1]{\footnote{#1}} % Use this to show footnotes
\nc{\todo}[1]{\tred{To do:} #1}

%\delete{
\nc{\mlabel}[1]{\label{#1}}  % Use this to suppress names
\nc{\mcite}[1]{\cite{#1}}  % Use this to suppress names
\nc{\mref}[1]{\ref{#1}}  % Use this to suppress names
\nc{\meqref}[1]{\eqref{#1}} % Use this to suppress names
\nc{\mbibitem}[1]{\bibitem{#1}} % Use this to show number
%}

\delete{
\nc{\mlabel}[1]{\label{#1}  % Use the next two lines to show names
{\hfill \hspace{1cm}{\bf{{\ }\hfill(#1)}}}}
\nc{\mcite}[1]{\cite{#1}{{\bf{{\ }(#1)}}}}  % Use this lines to show names
\nc{\mref}[1]{\ref{#1}{{\bf{{\ }(#1)}}}}  % Use this lines to show names
\nc{\meqref}[1]{\eqref{#1}{{\bf{{\ }(#1)}}}} % Use this lines to show names
\nc{\mbibitem}[1]{\bibitem[\bf #1]{#1}} % Use this to show name
}

\newcommand {\comment}[1]{{\marginpar{*}\scriptsize{\it Comments:} #1}}
\nc{\mrm}[1]{{\rm #1}}
\nc{\id}{\mrm{id}}  \nc{\Id}{\mrm{Id}} \nc{\End}{\mrm{End}}
\nc{\admset}{\{\pm x\}\cup (-x+K^{\times}) \cup K^{\times} x^{-1}}
%%%%%%%%%%%%%%%%%%%%%%%%

\def\a{\alpha}
\def\ad{associative D-}
\def\padm{$P$-admissible~}
\def\asi{ASI~}
\def\aybe{aYBe~}
\def\b{\beta}
\def\bd{\boxdot}
\def\bbf{\overline{f}}
\def\bF{\overline{F}}
\def\bbF{\overline{\overline{F}}}
\def\bbbf{\overline{\overline{f}}}
\def\bg{\overline{g}}
\def\bG{\overline{G}}
\def\bbG{\overline{\overline{G}}}
\def\bbg{\overline{\overline{g}}}
\def\bT{\overline{T}}
\def\bt{\overline{t}}
\def\bbT{\overline{\overline{T}}}
\def\bbt{\overline{\overline{t}}}
\def\bR{\overline{R}}
\def\br{\overline{r}}
\def\bbR{\overline{\overline{R}}}
\def\bbr{\overline{\overline{r}}}
\def\bu{\overline{u}}
\def\bU{\overline{U}}
\def\bbU{\overline{\overline{U}}}
\def\bbu{\overline{\overline{u}}}
\def\bw{\overline{w}}
\def\bW{\overline{W}}
\def\bbW{\overline{\overline{W}}}
\def\bbw{\overline{\overline{w}}}
\def\btl{\blacktriangleright}
\def\btr{\blacktriangleleft}
\def\calo{\mathcal{O}}
\def\ci{\circ}
\def\d{\delta}
\def\dd{\diamondsuit}
\def\D{\Delta}
\def\frakB{\mathfrak{B}}
\def\G{\Gamma}
\def\g{\gamma}
\def\gg{\mathfrak{g}}
\def\hh{\mathfrak{h}}
\def\k{\kappa}
\def\l{\lambda}
\def\ll{\mathfrak{L}}
\def\lh{\leftharpoonup}
\def\lr{\longrightarrow}
\def\N{Nijenhuis~}
\def\o{\otimes}
\def\om{\omega}
\def\opa{\cdot_{A}}
\def\opb{\cdot_{B}}
\def\p{\psi}
\def\r{\rho}
\def\ra{\rightarrow}
\def\rep{representation~}
\def\rh{\rightharpoonup}
\def\rr{{\Phi_r}}
\def\s{\sigma}
\def\st{\star}
\def\ss{\mathfrak{sl}_2}
\def\ti{\times}
\def\tl{\triangleright}
\def\tr{\triangleleft}
\def\v{\varepsilon}
\def\vp{\varphi}
\def\vth{\vartheta}
\def\wn{\widetilde{N}}
\def\wb{\widetilde{\beta}}

%%%%%%%%%%%%%%%%%%%%%%%% Statements
\newtheorem{thm}{Theorem}[section]
\newtheorem{lem}[thm]{Lemma}
\newtheorem{cor}[thm]{Corollary}
\newtheorem{pro}[thm]{Proposition}
\theoremstyle{definition}
\newtheorem{defi}[thm]{Definition}
\newtheorem{ex}[thm]{Example}
\newtheorem{rmk}[thm]{Remark}
\newtheorem{pdef}[thm]{Proposition-Definition}
\newtheorem{condition}[thm]{Condition}
\newtheorem{question}[thm]{Question}
\renewcommand{\labelenumi}{{\rm(\alph{enumi})}}
\renewcommand{\theenumi}{\alph{enumi}}

\nc{\ts}[1]{\textcolor{purple}{MTS:#1}}
\nc{\zc}[2]{\textcolor{red}{ZC:#2}}
\newcommand{\mh}[1]{\textcolor{olive}{MH:#1}}
\font\cyr=wncyr10

%%%%%%%%%%%%%%%%%%%%%%%%%%%%%%%%%%%%%%%%%%%%%%%%%%%%%%%%%%%%%%%%%%

 \title[Braided Nijenhuis JJ-Bialgebras and classifications]{Nijenhuis Jacobi-Jordan Bialgebras: Braided structures and low-dimensional classifications}

 \author[He]{Menghan He}
 \address{School of Mathematics and Statistics, Henan Normal University, Xinxiang 453007, China}
         \email{hemenghan2025@stu.htu.edu.cn}

 \author[Ma]{Tianshui Ma \textsuperscript{*}}
 \address{School of Mathematics and Statistics, Henan Normal University, Xinxiang 453007, China}
         \email{matianshui@htu.edu.cn}

  \thanks{\textsuperscript{*}Corresponding author}

\date{}

%arXiv:2612.06751

\begin{abstract}
We introduce braided Nijenhuis Jacobi-Jordan bialgebras via crossed modules and establish compatibility criteria, bosonisation and reconstruction results. We study transmutation in quasitriangular and coquasitriangular settings, together with finite-dimensional duality and factorisability. Starting from the classification of nonzero two- and three-dimensional Jacobi-Jordan algebras by Burde and Fialowski, we determine compatible bialgebra coproducts and quasitriangular structures over $\mathbb{C}$ and classify the corresponding Nijenhuis Jacobi-Jordan bialgebra structures. We also construct explicit two-dimensional braided examples.
\end{abstract}
 \subjclass[2020]{
17B38,  %Yang-Baxter equations and Rota-Baxter operators
17A30.  %algebras satisfying other identities
%16T25,   %Yang-Baxter equation
%16T10,   %bialgebra
%16W99,  %rings and algebras with additional structure/none of above, but in this section
%16T05,  %Hopf algebras and their applications
%17B62.   %Lie bialgebras, Lie coalgebras
%57R56,   %Topological quantum field theories
%81R60   %noncommutative geometry
}
\keywords{Jacobi-Jordan bialgebra, Nijenhuis operator, bosonisation, transmutation, low-dimensional classification}

\maketitle

\vspace{-1.1cm}
{\small
 \tableofcontents
}
 \vspace{-1.1cm}

 \allowdisplaybreaks

\section{Introduction}\label{sec:introduction}
A Jacobi-Jordan algebra (also called a mock-Lie algebra) is a commutative algebra satisfying the Jacobi identity. These algebras form a commutative counterpart of Lie algebras and have attracted attention both for their intrinsic structure and for their connections with Lie-type constructions. In particular, D.~Burde and A.~Fialowski determined low-dimensional Jacobi-Jordan algebra types~\cite{BF}, further structural aspects were considered by Zusmanovich~\cite{Z}. The associated bialgebra theory brings in compatible coalgebra structures, Yang-Baxter-type equations and Manin triples, see~\cite{BCHM,CB}.

Nijenhuis operators provide an additional layer of algebraic structure and compatibility. Ma, Mabrouk, Makhlouf and Song~\cite{MMMS} have investigated Nijenhuis operators and mock-Lie bialgebras, including matched pairs, Manin triples, and related deformation-theoretic and Yang-Baxter-type constructions. Recently, NL-bialgebras were considered in \cite{Ra}, where the compatible conditions between Nijenhuis operators and Lie bialgebras were investigated. The main question considered in the present paper is how Nijenhuis data can be incorporated into braided Jacobi-Jordan bialgebras and how the resulting general constructions can be illustrated through explicit low-dimensional calculations.

The braided viewpoint is motivated by bosonisation and transmutation methods originating in the theory of braided groups and braided Lie bialgebras~\cite{Majid1994,Majid2000}. We introduce crossed modules over Nijenhuis Jacobi-Jordan bialgebras and give the compatibility conditions defining the corresponding braided bialgebra structures. We construct bosonisations and show how braided structures can be recovered from split projections of Nijenhuis Jacobi-Jordan bialgebras. We also treat transmutation along bialgebra morphisms in the quasitriangular setting, its coquasitriangular counterpart, the dual of a finite-dimensional braided bialgebra, and a self-duality result associated with factorisability.

A second aim is to obtain explicit low-dimensional classification results over $\mathbb{C}$. We take as our starting point the classification of nonzero two- and three-dimensional Jacobi-Jordan algebras by D.~Burde and A.~Fialowski~\cite{BF}. This provides the underlying algebra types, but not the additional bialgebra or Nijenhuis structures. For each fixed representative, we first determine the compatible coproducts and quasitriangular structures. We then determine the Nijenhuis operators and impose the remaining compatibility conditions required for Nijenhuis Jacobi-Jordan bialgebras, obtaining the corresponding classifications in dimensions two and three. Throughout, the parameter lists are given relative to fixed bases of the underlying algebra types.

The paper is organised as follows. Section~\ref{sec:preliminaries} recalls Jacobi-Jordan bialgebras, Nijenhuis operators and their (co)representations. Section~\ref{sec:braided-bialgebras} establishes the crossed module and braided frameworks, bosonisation and transmutation constructions, and finite-dimensional duality results. Section~\ref{sec:low-dimensional-classifications} develops the classifications over $\mathbb{C}$ in successive stages: Subsections~\ref{subsec:two-dimensional} and~\ref{subsec:three-dimensional} treat the two- and three-dimensional Nijenhuis Jacobi-Jordan bialgebras, respectively, and Subsection~\ref{subsec:braided-examples} gives explicit two-dimensional braided examples. Section~\ref{sec:conclusion} concludes the paper.

 \noindent{\bf Notations:} Throughout this paper, all vector spaces, tensor products and linear homomorphisms are over the complex number field $\mathbb{C}$. We denote by $\id_M$ the identity map from $M$ to $M$, and by $\sigma: M\o N\to N\o M$ the flip map.

\section{Preliminaries}
\label{sec:preliminaries}
In this section, we recall from \cite{BCHM,MMMS} the definitions and constructions needed later.

\begin{defi}\label{de:ab}
A \textbf{Jacobi-Jordan algebra} $(A,\cdot)$ is a vector space $A$ equipped with a bilinear operation $\cdot:A\o A\to A$ such that for all $x,y,z \in A$,\vskip-6mm
\begin{eqnarray}
&x\cdot y-y\cdot x=0,& \label{eq:a1}
\\
&x\cdot(y\cdot z)+y\cdot(z\cdot x)+z\cdot(x\cdot y)=0.&\label{eq:a2}
\end{eqnarray}\vskip-3mm
\end{defi}

\begin{defi}\label{de:abb} Let $(A,\cdot)$ be a Jacobi-Jordan algebra, $V$ be a vector space and $\rho:A\rightarrow \End(V)$ be a linear map. The pair $(V,\rho)$ is called a \textbf{representation} of $(A,\cdot)$, if for all $x,y \in A, v\in V$,
\begin{eqnarray}
\rho(x\cdot y)(v)=-\rho(x)\rho(y)v-\rho(y)\rho(x)v.\label{eq:abb1}
\end{eqnarray}
\end{defi}

Dual to the notion of Jacobi-Jordan algebras, we have
\begin{defi}\label{de:ac}
A \textbf{Jacobi-Jordan coalgebra} is a pair $(A,\D)$, where $A$ is a vector space and $\D: A\rightarrow A\o A$ (with Sweedler notation: $\D(x)=x_{(1)}\o x_{(2)}$) is a linear map such that for all $x\in A$,\vskip-8mm
\begin{eqnarray}
&x_{(1)}\o x_{(2)}=x_{(2)}\o x_{(1)},& \label{eq:ac1}
\\
&x_{(1)}\o x_{(2)(1)}\o x_{(2)(2)}+x_{(2)(2)}\o x_{(1)}\o x_{(2)(1)}+x_{(2)(1)}\o x_{(2)(2)}\o x_{(1)}=0.&\label{eq:ac2}
\end{eqnarray}\vskip-3mm
\end{defi}

\begin{defi}\label{de:acc} Let $(A,\D)$ be a Jacobi-Jordan coalgebra, $V$ be a vector space and $\vp:V\rightarrow A\o V $ be a linear map. The pair $(V,\vp)$ is called a \textbf{corepresentation} of $(A,\D)$, if for all $v\in V$,
\begin{eqnarray*}
v_{-1(1)}\o v_{-1(2)}\o v_0+v_{-1}\o v_{0-1}\o v_{00}+v_{0-1}\o v_{-1}\o v_{00}=0,%\label{eq:acc1}
\end{eqnarray*}
where $\vp$ is defined by $\vp(v)=v_{-1}\o v_{0}$.
\end{defi}

\begin{rmk}\label{rmk:ad}
\begin{enumerate}[(1)]
\item \label{it:rmk:ad1} If $(A,\D)$ is a Jacobi-Jordan coalgebra, then $(A^*,\D^*)$ is a Jacobi-Jordan algebra, where $\D^*:A^*\o A^*\rightarrow A^*$ is defined by $\langle \D^*(\xi\o \eta), x \rangle=\langle\xi, x_{(1)}\rangle \langle\eta, x_{(2)}\rangle, ~\forall \xi,\eta \in A^*,x\in A$.
\item \label{it:rmk:ad2} If $(A,\cdot)$ is a finite-dimensional Jacobi-Jordan algebra, then $(A^*,\cdot^*)$ is a Jacobi-Jordan coalgebra, where $\cdot^*:A^*\rightarrow A^*\o A^*$ is defined by $\langle \cdot^*(\xi),x\o y\rangle=\langle\xi, x\cdot y\rangle, ~\forall \xi\in A^*,x,y \in A$.
 \end{enumerate}
 \end{rmk}

 \begin{defi}\label{de:ae} A \textbf{Jacobi-Jordan bialgebra} is a triple $(A,\cdot,\D)$, where $(A,\cdot)$ is a Jacobi-Jordan algebra and $(A, \D)$ is a Jacobi-Jordan coalgebra such that for all $x,y \in A$,
 \begin{eqnarray}
 \D(x\cdot y)=-(L(x)\o \id+\id \o L(x))\D(y)-(L(y)\o \id+\id \o L(y))\D(x).\label{eq:ae1}
 \end{eqnarray}
 \end{defi}

 Here $L(x):A\to A$ denotes left multiplication, $L(x)y=x\cdot y$, and $\id$ denotes the identity operator.

 We next recall a special class of Jacobi-Jordan bialgebras, namely coboundary bialgebras.

 \begin{defi}\label{de:aee} A Jacobi-Jordan bialgebra $(A,\cdot,\D)$ is called {\bf coboundary} if there exists an element $r\in A\o A$ such that for any $x\in A$,\vskip-6mm
 \begin{eqnarray}
 \D_{r}(x)=(L(x)\o \id-\id\o L(x))r.\label{eq:aee1}
 \end{eqnarray}
 \end{defi}

 \begin{defi}\label{eq:aeee}\vskip-2mm Let $(A,\cdot)$ be a Jacobi-Jordan algebra and $r\in A\o A$. Then the equation\vskip-6mm
 \begin{eqnarray}
 r_{12}\cdot r_{13}+r_{13}\cdot r_{23}-r_{12}\cdot r_{23}=0 \label{eq:aeee1}
 \end{eqnarray}
 is called the {\bf Jacobi-Jordan Yang-Baxter equation (JJYBe) in $(A,\cdot)$}.
 In this equation, if $r= r^1\otimes r^2$, the leg products are understood as $r_{12}\cdot r_{13}=r^1\cdot \bar{r}^1\otimes r^2\otimes \bar{r}^2,~r_{13}\cdot r_{23}=r^1\otimes \bar{r}^1\otimes r^2\cdot \bar{r}^2,~r_{12}\cdot r_{23}=r^1\otimes r^2\cdot \bar{r}^1 \otimes \bar{r}^2$.
 \end{defi}

 \begin{defi}\label{de:eeeee} Let $(A,\cdot)$ be a Jacobi-Jordan algebra. If $r\in A\o A$ is a solution of the JJYBe in $(A,\cdot)$ and satisfies\vskip-8mm
 \begin{eqnarray}
 &(\id \o L(x)-L(x)\o \id)(r+\sigma(r))=0,&\label{eq:aeeee1} \forall x\in A,
 \end{eqnarray}
 then the Jacobi-Jordan bialgebra $(A,\cdot,\D_{r})$ induced by $r$ is called \textbf{quasitriangular} Jacobi-Jordan bialgebra. In addition, if $r$ is skew-symmetric, $(A,\cdot, \D_{r})$ is called \textbf{triangular} Jacobi-Jordan bialgebra.
 \end{defi}

 A dual construction uses a bilinear form $\omega$ to define a multiplication from a coalgebra.

 \begin{thm}\label{thm:afa} Let $(A,\D)$ be a Jacobi-Jordan coalgebra and $\omega \in(A\o A)^*$. Define a binary operator $\cdot_{\omega}:A\o A\rightarrow A$ by\vskip-6mm
 \begin{eqnarray}
 &x\cdot_{\omega}y=\omega(x_{(2)},y)x_{(1)}-\omega(x,y_{(2)})y_{(1)}, &\label{eq:afa1}\forall~x,y\in A.
 \end{eqnarray}
 If $\omega$ satisfies the following coJacobi-Jordan Yang-Baxter equation (abbr. coJJYBe) and the invariant condition:\vskip-6mm
 \begin{eqnarray}
 &\omega(x_{(1)},y)\omega(x_{(2)},z)+\omega(x,z_{(1)})\omega(y,z_{(2)})-\omega(x,y_{(1)})
 \omega(y_{(2)},z)=0,&\label{eq:afa2}\\
 &x_{(1)}\omega(x_{(2)},y)+x_{(1)}\omega(y,x_{(2)})-y_{(1)}\omega(x,y_{(2)})-y_{(1)}\omega(y_{(2)},x)=0,&\label{eq:afa3}
 \end{eqnarray}
 where $x,y,z\in A$. Then $(A,\cdot_{\omega},\D)$ is a Jacobi-Jordan bialgebra. This bialgebra is called a \textbf{coquasitriangular} Jacobi-Jordan bialgebra. If $\omega$ is skew-symmetric, i.e., $\omega(x,y)=-\omega(y,x)$, the resulting bialgebra is called \textbf{cotriangular}.
 \end{thm}

 We now incorporate Nijenhuis operators into these algebraic and coalgebraic structures.
 \begin{defi}\label{de:affff} A \textbf{Nijenhuis Jacobi-Jordan algebra} is a pair $((A,\cdot),N)$, where $(A,\cdot)$ is a Jacobi-Jordan algebra and $N:A\rightarrow A$ a linear map such that\vskip-6mm
 \begin{eqnarray}
     N(x)\cdot N(y)+N^2(x\cdot y)=N(N(x)\cdot y+x\cdot N(y)),\label{eq:af1}~~\forall x,y\in A.
     \end{eqnarray}
  \end{defi}

 \begin{defi}\label{de:aff}\vskip-2mm Let $((A,\cdot), N)$ be a Nijenhuis Jacobi-Jordan algebra, $(V,\rho)$ a representation of $(A,\cdot)$ and $\a:V\rightarrow V$ a linear map. Then the pair $((V,\rho),\a)$ is called a \textbf{representation} of $((A,\cdot),N)$, if for all $x\in A$ and $v\in V$,\vskip-6mm
 \begin{eqnarray}
 \rho(N(x))\a(v)+\a^2(\rho(x)v)=\a(\rho(N(x))v)+\a(\rho(x)\a(v)).\label{eq:aff1}
 \end{eqnarray}
 \end{defi}

\begin{defi}\label{de:afffff}\vskip-2mm A \textbf{Nijenhuis Jacobi-Jordan coalgebra} is a pair $((A,\D),S)$, where $(A,\D)$ is a Jacobi-Jordan coalgebra and $S:A\rightarrow A$ a linear map such that\vskip-6mm
 \begin{eqnarray}
     (S\o S)\D(x)+\D(S^2(x))=(S\o \id)\D(S(x))+(\id\o S)\D(S(x)),~~ \forall x\in A. \label{eq:af2}
     \end{eqnarray}
  \end{defi}

 \begin{defi}\label{de:afff}\vskip-2mm  Let $((A,\D), S)$ be a Nijenhuis Jacobi-Jordan coalgebra, $(V,\vp)$ a corepresentation of $(A,\D)$ and $\b:V\rightarrow V$ a linear map. Then the pair $((V,\vp),\b)$ is called a \textbf{corepresentation} of $((A,\D),S)$, if for all $v\in V$,\vskip-6mm
 \begin{eqnarray}
 S(v_{-1})\o \b(v_0)+\b^2(v)_{-1}\o \b^2(v)_0=S(\b(v)_{-1})\o \b(v)_0+\b(v)_{-1}\o\b(\b(v)_0).\label{eq:afff1}
 \end{eqnarray}
 \end{defi}

 \begin{defi}\label{de:S-adjoint-admissible}\vskip-2mm An \textbf{$S$-adjoint-admissible Nijenhuis Jacobi-Jordan algebra} is a Nijenhuis Jacobi-Jordan algebra $((A,\cdot),N)$ such that $S$ is adjoint-admissible to $((A,\cdot),N)$, i.e., for all $x,y\in A$,\vskip-10mm
 \begin{eqnarray}
 S(N(x)\cdot y)+x\cdot S^2(y)=N(x)\cdot S(y)+S(x\cdot S(y)).\label{eq:af3}
 \end{eqnarray}
 \end{defi}

 \begin{defi}\label{de:N-coadjoint-admissible}\vskip-2mm An \textbf{$N$-coadjoint-admissible Nijenhuis Jacobi-Jordan coalgebra} is a Nijenhuis Jacobi-Jordan coalgebra $((A,\D),S)$ such that $N^*$ is adjoint-admissible to $((A^*,\D^*),S^*)$, i.e., for all $x\in A$,\vskip-6mm
     \begin{eqnarray}
     (S\o \id)\D(N(x))+(\id \o N^2)\D(x)=(S\o N)\D(x)+(\id \o N)\D(N(x)).\label{eq:af4}
     \end{eqnarray}
 \end{defi}

 \begin{defi}\label{de:af} A \textbf{Nijenhuis Jacobi-Jordan bialgebra} is a vector space $A$, together with linear maps $\cdot:A\o A\rightarrow A$, $\D:A\rightarrow A\o A$, $N,S:A\rightarrow A$ such that
 \begin{enumerate}[(1)]
 \item \label{it:de:af1} $(A,\cdot,\D)$ is a Jacobi-Jordan bialgebra,
 \item \label{it:de:af2} $((A,\cdot),N)$ is an $S$-adjoint-admissible Nijenhuis Jacobi-Jordan algebra,
 \item \label{it:de:af3} $((A,\D),S)$ is an $N$-coadjoint-admissible Nijenhuis Jacobi-Jordan coalgebra.
 \end{enumerate}
 We denote the Nijenhuis Jacobi-Jordan bialgebra by $((A,\cdot,\D),N,S)$.
 \end{defi}

 \begin{defi}\label{de:ag}Let $((A,\cdot),N)$ be an $S$-adjoint-admissible Nijenhuis Jacobi-Jordan algebra and $r\in A\o A$. Define a linear map $\D_{r}$ by Eq.\eqref{eq:aee1}. Then $((A,\cdot,\D_{r}),N,S)$ is a Nijenhuis Jacobi-Jordan bialgebra if Eqs.\eqref{eq:aeee1}-\eqref{eq:aeeee1} and the following equations hold:\vskip-6mm
 \begin{eqnarray}
 &(N\o \id-\id \o S)(r)=0,&\label{eq:ag1}\\
 &(S\o \id-\id \o N)(r)=0.&\label{eq:ag2}
 \end{eqnarray}
 Such a Nijenhuis Jacobi-Jordan bialgebra is called \textbf{quasitriangular}. We note that if $r$ is skew-symmetric, Eq.\eqref{eq:aeeee1} holds automatically, and Eq.\eqref{eq:ag1} holds if and only if Eq.\eqref{eq:ag2} holds. In this case, we call such a Nijenhuis Jacobi-Jordan bialgebra \textbf{triangular}.
 \end{defi}

 \section{Braided Nijenhuis Jacobi-Jordan bialgebras}\label{sec:braided-bialgebras}

 \subsection{Nijenhuis Jacobi-Jordan crossed modules}\label{subsec:crossed-modules}
 We begin with crossed modules, since they provide the ambient category for the braided objects constructed below.
 \begin{defi}\label{de:ah} Let $((A,\cdot),N)$ be an $S$-adjoint-admissible Nijenhuis Jacobi-Jordan algebra, $((V,\rho),\a)$ be a representation of $((A,\cdot),N)$ and $\b:V\rightarrow V$ be a linear map. Then we call $((V,\rho),\a,\b)$ a \textbf{representation of the $S$-adjoint-admissible} Nijenhuis Jacobi-Jordan algebra $((A,\cdot),N)$ if for all $x\in A,v\in V$, the following equations hold
 \begin{eqnarray}
 &\b(\rho(N(x))v)+\rho(x)\b^2(v)=\rho(N(x))\b(v)+\b(\rho(x)\b(v)),&\label{eq:ah1}\\
 &\b(\rho(x)\a(v))+\rho(S^2(x))v=\rho(S(x))\a(v)+\b(\rho(S(x))v).&\label{eq:ah2}
 \end{eqnarray}
 A homomorphism of representations from $((V,\rho),\a,\b)$ to $((V',\rho'),\a',\b')$ is a linear map $f:V\rightarrow V'$ such that for all $x\in A$ and $v\in V$, the following equations hold:
 \begin{eqnarray}
 &f(\rho(x)v)=\rho'(x)f(v),&\label{eq:ah3}\\
 &f\a=\a'f,~f\b=\b'f.&\label{eq:ah4}
 \end{eqnarray}
 \end{defi}

 \begin{defi}\label{de:ai}Let $((A,\D),S)$ be an $N$-coadjoint-admissible Nijenhuis Jacobi-Jordan coalgebra, $((V,\vp),$ $\b)$ be a corepresentation of $((A,\D),S)$ and $\a:V\rightarrow V$ be a linear map. Then we call $((V,\vp),$ $\a,\b)$ a \textbf{corepresentation of the $N$-coadjoint-admissible} Nijenhuis Jacobi-Jordan coalgebra $((A,\D),S)$ if for all $v\in V$, the following equations hold:
 \begin{eqnarray}
 &S(\a(v)_{-1})\o \a(v)_{0}+v_{-1}\o \a^2(v_{0})=S(v_{-1})\o \a(v_0)+\a(v)_{-1}\o \a(\a(v)_0),&\label{eq:ai1}\\
 &\a(v)_{-1}\o \b(\a(v)_0)+N^2(v_{-1})\o v_0=N(v_{-1})\o \b(v_0)+N(\a(v)_{-1})\o \a(v)_0.&\label{eq:ai2}
 \end{eqnarray}
 A homomorphism of corepresentations from $((V,\vp),\a,\b)$ to $((V',\vp'),\a',\b')$ is a linear map $f:V\rightarrow V'$ such that Eq.\eqref{eq:ah4} and the following equation holds
 \begin{eqnarray*}
 &(\id\o f)\vp(v)=\vp'f(v).&%\label{eq:ai3}
  \end{eqnarray*}
 \end{defi}

 \begin{defi}\label{de:ba}Let $((A,\cdot,\D),N,S)$ be a Nijenhuis Jacobi-Jordan bialgebra. A \textbf{crossed module of} $((A,\cdot,\D),N,S)$ is a quintuple $((V,\rho,\vp),\a,\b)$, where $((V,\rho),\a,\b)$ is a representation of the $S$-adjoint-admissible Nijenhuis Jacobi-Jordan algebra $((A,\cdot),N)$, and $((V,\vp),\a,\b)$ is a corepresentation of the $N$-coadjoint-admissible Nijenhuis Jacobi-Jordan coalgebra $((A,\D),S)$ such that for all $x\in A,v\in V$, the following equation holds
 \begin{eqnarray}
 \vp(\rho(x)v)=-x\cdot v_{-1}\o v_{0}-v_{-1}\o \rho(x)v_0-x_{(1)}\o \rho(x_{(2)})v.\label{eq:ba1}
 \end{eqnarray}
 A homomorphism from $((V,\rho,\vp),\a,\b)$ to $((V',\rho',\vp'),\a',\b')$ is both a homomorphism of representations of adjoint-admissible Nijenhuis Jacobi-Jordan algebras and a homomorphism of corepresentations of coadjoint-admissible
 Nijenhuis Jacobi-Jordan coalgebras. Consequently, all crossed modules of $((A,\cdot,\D),N,S)$ together with their homomorphisms form a category denoted by ${}_{((A,\cdot,\D),N,S)}^{((A,\cdot,\D),N,S)}\mathcal{CM}$.
 \end{defi}

 \begin{thm}\label{tem:bc}
Let $((A, \cdot, \D_r), N, S)$ be a quasitriangular Nijenhuis Jacobi-Jordan bialgebra, $((V,\rho),\a,\b)$ be a representation of $S$-adjoint-admissible Nijenhuis Jacobi-Jordan algebra $((A,\cdot),N)$, and define a linear map $\vp:V \rightarrow A\o V$ by
\begin{eqnarray}
\vp(v)=-r^1\o \rho(r^2)v, \label{eq:bc1}  ~\forall~ v\in V.
\end{eqnarray}
Then $((V,\rho,\vp),\a,\b)$ is a crossed module of $((A, \cdot, \D_r), N, S)$. We denote the category of all the representations $((V,\rho),\a,\b)$ together with all homomorphisms $f$ of representations by ${}_{((A,\cdot,\D_r),N,S)}\mathcal{CM}$.
\end{thm}

\begin{proof} For any $v\in V$, we compute:
\begin{eqnarray*}
&&\hspace{-16mm}v_{-1(1)}\o v_{-1(2)}\o v_0+v_{-1}\o v_{0-1}\o v_{00}+v_{0-1}\o v_{-1}\o v_{00}\\
&\stackrel{(\ref{eq:bc1})(\ref{eq:aee1})}{=}&\hspace{-3mm}-r^1\cdot\bar{r}^1\o\bar{r}^2\o\rho(r^2)v
+\bar{r}^1\o r^1\cdot\bar{r}^2\o\rho(r^2)v+r^1\o\bar{r}^1\o\rho(\bar{r}^2)\rho(r^2)v\\
&&\hspace{5mm}+\bar{r}^1
\o r^1\o\rho(\bar{r}^2)\rho(r^2)v\\
&\stackrel{(\ref{eq:abb1})}{=}&\hspace{-3mm}-r^1\cdot\bar{r}^1\o\bar{r}^2\o\rho(r^2)v
+\bar{r}^1\o r^1\cdot\bar{r}^2\o\rho(r^2)v-\bar{r}^1\o r^1\o\rho(r^2\cdot \bar{r}^2)v \stackrel{(\ref{eq:aeee1})}{=}0.
\end{eqnarray*}
Thus $(V,\vp)$ is a corepresentation of $(A,\D_{r})$. Next we verify that Eqs.\eqref{eq:afff1}, \eqref{eq:ai1} and \eqref{eq:ai2} hold:
\begin{eqnarray*}
&&\hspace{-8mm}S(v_{-1})\o \b(v_0)+\b^2(v)_{-1}\o \b^2(v)_0-S(\b(v)_{-1})\o \b(v)_0-\b(v)_{-1}\o\b(\b(v)_0)\\
&&\stackrel{(\ref{eq:bc1})}{=}-S(r^1)\o\b(\rho(r^2)v)-r^1\o\rho(r^2)\b^2(v)+S(r^1)\o\rho(r^2)
\b(v)+r^1\o\b(\rho(r^2)\b(v))\\
&&\stackrel{(\ref{eq:ag2})}{=}r^1\o\rho(N(r^2))\b(v)-r^1\o\b(\rho(N(r^2))v)-r^1\o\rho(r^2)\b^2(v)
+r^1\o\b(\rho(r^2)\b(v))\stackrel{(\ref{eq:ah1})}{=}0.
\end{eqnarray*}
Thus $((V,\vp),\b)$ is a corepresentation of $((A,\D_{r}),S)$. Since
\begin{eqnarray*}
&&\hspace{-8mm}S(\a(v)_{-1})\o \a(v)_{0}+v_{-1}\o \a^2(v_{0})-S(v_{-1})\o \a(v_0)-\a(v)_{-1}\o \a(\a(v)_0)\\
&&\stackrel{(\ref{eq:bc1})}{=}-S(r^1)\o\rho(r^2)\a(v)-r^1\o\a^2(\rho(r^2)v)
+S(r^1)\o\a(\rho(r^2)v)+r^1\o\a(\rho(r^2)\a(v))\\
&&\stackrel{(\ref{eq:ag2})}{=}r^1\o\a(\rho(N(r^2))v)-r^1\o\rho(N(r^2))\a(v)+
r^1\o\a(\rho(r^2)\a(v))-r^1\o\a^2(\rho(r^2)v) \stackrel{(\ref{eq:aff1})}{=}0,
\end{eqnarray*}
and
\begin{eqnarray*}
&&\hspace{-8mm}\a(v)_{-1}\o \b(\a(v)_0)+N^2(v_{-1})\o v_0-N(v_{-1})\o \b(v_0)-N(\a(v)_{-1})\o \a(v)_0\\
&&\stackrel{(\ref{eq:bc1})}{=}-r^1\o\b(\rho(r^2)\a(v))-N^2(r^1)\o\rho(r^2)v
+N(r^1)\o\b(\rho(r^2)v)+N(r^1)\o\rho(r^2)\a(v)\\
&&\stackrel{(\ref{eq:ag1})}{=}-r^1\o\b(\rho(r^2)\a(v))-r^1\o\rho(S^2(r^2))v
+r^1\o\b(\rho(S(r^2))v)+r^1\o\rho(S(r^2))\a(v) \stackrel{(\ref{eq:ah2})}{=}0.
\end{eqnarray*}
We obtain that $((V,\vp),\a,\b)$ is a corepresentation of the $N$-coadjoint-admissible Nijenhuis Jacobi-Jordan coalgebra $((A,\D_{r}),S)$.

We now prove that Eq.\eqref{eq:ba1} holds:
\begin{eqnarray*}
&&\hspace{-8mm}(\rho(x)v)_{-1}\o (\rho(x)v)_{0}+x\cdot v_{-1}\o v_{0}+v_{-1}\o \rho(x)v_0+x_{(1)}\o \rho(x_{(2)})v\\
&&\stackrel{(\ref{eq:bc1})(\ref{eq:aee1})}{=}-r^1\o(\rho(r^2)\rho(x)v+\rho(x)\rho(r^2)v+\rho(x\cdot r^2)v) \stackrel{(\ref{eq:abb1})}{=}0.
\end{eqnarray*}
Then the proof is complete.
\end{proof}

\begin{cor}\label{cor:bd}
The functor \vskip-10mm \begin{equation*}\quad\mathcal{F}:{}_{((A,\cdot,\D_r),N,S)}\mathcal{CM}\to {}_{((A,\cdot,\D_{r}),N,S)}^{((A,\cdot,\D_{r}),N,S)}\mathcal{CM} \end{equation*}
 \begin{equation*}
\begin{array}{ccc}
V & \longmapsto & V \\
f & \longmapsto & f
\end{array}
\end{equation*}
is an embedding functor.
\end{cor}

\begin{proof} According to Theorem \ref{tem:bc}, we only need to verify that $f:V\to V'$ is a homomorphism of corepresentations of coadjoint-admissible Nijenhuis Jacobi-Jordan coalgebras. For all $v \in V$, $(\id \o f)\vp(v)-\vp'f(v)\stackrel{(\ref{eq:bc1})}{=}-r^1\o f(\rho(r^2)v)+r^1\o \rho'(r^2)f(v)\stackrel{(\ref{eq:ah3})}{=}0$, finishing the proof.
\end{proof}

\begin{thm}\label{thm:agg} Let $((A,\D),S)$ be an $N$-coadjoint-admissible Nijenhuis Jacobi-Jordan coalgebra and $\omega\in (A\o A)^*$. Define a bilinear operation $\cdot_{\omega}$ by Eq.\eqref{eq:afa1}. Then $((A,\cdot_{\omega},\D),N,S)$ is a Nijenhuis Jacobi-Jordan bialgebra if Eqs.\eqref{eq:afa2}-\eqref{eq:afa3} and the following equations hold:
 \begin{eqnarray}
 &\omega(N(x),y)-\omega(x,S(y))=0,&\label{eq:agg1}\\
 &\omega(S(x),y)-\omega(x,N(y))=0.&\label{eq:agg2}
 \end{eqnarray}
 Then we call this Nijenhuis Jacobi-Jordan bialgebra \textbf{coquasitriangular}. We note that if $\omega$ is skew-symmetric, Eq.\eqref{eq:afa3} holds automatically, and Eq.\eqref{eq:agg1} holds if and only if Eq.\eqref{eq:agg2} holds. In this case, we call such a Nijenhuis Jacobi-Jordan bialgebra \textbf{cotriangular}.
\end{thm}

\begin{proof} We only need to verify Eq.\eqref{eq:af1} and Eq.\eqref{eq:af3} hold if Eqs.\eqref{eq:agg1}-\eqref{eq:agg2} hold. For all $x, y\in A$, one calculates
{\small\begin{eqnarray*}
&&\hspace{-7mm}N(x)\cdot_{\omega} N(y)+N^2(x\cdot_{\omega} y)-N(N(x)\cdot_{\omega} y+x\cdot_{\omega} N(y))\\
&&\hspace{-4mm}\stackrel{(\ref{eq:afa1})}{=}\omega(N(x)_{(2)},N(y))N(x)_{(1)}-\omega(N(x),N(y)_{(2)})N(y)_{(1)}
+\omega(x_{(2)},y)N^2(x_{(1)})-\omega(x,y_{(2)})N^2(y_{(1)})\\
&& -\omega(N(x)_{(2)},y)N(N(x)_{(1)})
+\omega(N(x),y_{(2)})N(y_{(1)})-\omega(x_{(2)},N(y))N(x_{(1)})+\omega(x,N(y)_{(2)})N(N(y)_{(1)})\\
&&\hspace{-4mm}\stackrel{(\ref{eq:af4})}{=}(\omega(S(x_{(2)}),y)-\omega(x_{(2)},N(y)))N(x_{(1)})
+(\omega(N(x)_{(2)},N(y))-\omega(S(N(x)_{(2)}),y))N(x)_{(1)}\\
&&\hspace{5mm}+(\omega(N(x),y_{(2)})
-\omega(x,S(y_{(2)})))N(y_{(1)})+(\omega(x,S(N(y)_{(2)}))-\omega(N(x),N(y)_{(2)}))N(y)_{(1)},\\
&&\hspace{-6mm}S(N(x)\cdot_{\omega} y)+x\cdot_{\omega} S^2(y)-N(x)\cdot_{\omega} S(y)-S(x\cdot_{\omega} S(y))\\
&&\hspace{-4mm}\stackrel{(\ref{eq:afa1})}{=}\omega(N(x)_{(2)},y)S(N(x)_{(1)})
-\omega(N(x),y_{(2)})S(y_{(1)})+\omega(x_{(2)},S^2(y))x_{(1)}-\omega(x,S^2(y)_{(2)})S^2(y)_{(1)}\\
&&\hspace{0mm}-\omega(N(x)_{(2)},S(y))N(x)_{(1)}+\omega(N(x),S(y)_{(2)})S(y)_{(1)}-\omega(x_{(2)},S(y))S(x_{(1)})
+\omega(x,S(y)_{(2)})S(S(y)_{(1)})\\
&&\hspace{-4.5mm}\stackrel{(\ref{eq:af2})(\ref{eq:af4})}{=}(\omega(N(x_{(2)}),y)
-\omega(x_{(2)},S(y)))S(x_{(1)})+(\omega(N(N(x)_{(2)}),y)-\omega(N(x)_{(2)},S(y)))N(x)_{(1)}\\
&&\hspace{5mm}+(\omega(x_{(2)},S^2(y))-\omega(N^2(x_{(2)}),y))x_{(1)}+(\omega(x,S(y_{(2)}))-\omega(N(x),y_{(2)}))S(y_{(1)})\\
&&\hspace{5mm}+(\omega(N(x),S(y)_{(2)})-\omega(x,S(S(y)_{(2)})))S(y)_{(1)}
\end{eqnarray*}
}
Thus Eqs.\eqref{eq:af1} and \eqref{eq:af3} follow from Eqs.\eqref{eq:agg1} and \eqref{eq:agg2}.
\end{proof}

Dual to Theorem \ref{tem:bc}, we have

\begin{thm}\label{tem:be} Let $((A, \cdot_{\omega}, \D), N, S)$ be a coquasitriangular Nijenhuis Jacobi-Jordan bialgebra, $((V,\vp),\a,\b)$ be a corepresentation of the $N$-coadjoint-admissible Nijenhuis Jacobi-Jordan coalgebra $((A,\D),S)$, and define a linear map $\rho:A \rightarrow \End(V)$ by
\begin{eqnarray*}
\rho(x)v=-\omega(x,v_{-1})v_0, %\label{eq:be1}
  ~\forall~ x\in A, v\in V.
\end{eqnarray*}
Then $((V,\rho,\vp),\a,\b)$ is a crossed module of $((A, \cdot_{\omega}, \D), N, S)$. We denote the category of all the corepresentations $((V,\vp),\a,\b)$ together with all homomorphisms $f$ of corepresentations by ${}^{((A,\cdot_{\omega},\D),N,S)}\mathcal{CM}$.
\end{thm}

Similar to Corollary \ref{cor:bd}, we have

\begin{cor}\label{cor:bf} The functor \vskip-10mm \begin{equation*}\quad \mathcal{F}:{}^{((A,\cdot_{\omega},\D),N,S)}\mathcal{CM}\to {}_{((A,\cdot_{\omega},\D),N,S)}^{((A,\cdot_{\omega},\D),N,S)}\mathcal{CM} \end{equation*}
 \begin{equation*}
\begin{array}{ccc}
V & \longmapsto & V \\
f & \longmapsto & f
\end{array}
\end{equation*}
is an embedding functor.
\end{cor}

\subsection{Braided structures, bosonisation, and transmutation}\label{subsec:braided-structures}
 Having constructed crossed modules from quasitriangular and coquasitriangular data, we equip objects in these categories with internal products and coproducts. The resulting braided bialgebras can then be related to ordinary Nijenhuis Jacobi-Jordan bialgebras through bosonisation.

\subsubsection{Braided Nijenhuis Jacobi-Jordan bialgebras and bosonisation}
\label{subsubsec:bosonisation}
\begin{defi}\label{de:ca} Let $((A,\cdot),N)$ and $((V,\circ),\a)$ be two Nijenhuis Jacobi-Jordan algebras and $((V,\rho),\a)$ be a representation of $((A,\cdot),N)$. Then a pair $(((V,\circ),\a),\rho)$ is called a \textbf{representation algebra of} $((A,\cdot),N)$ if for all $x\in A,u,v\in V$,
\begin{eqnarray}
&\rho(x)(u\circ v)=-u\circ(\rho(x)v)-v\circ(\rho(x)u).&\label{eq:ca1}
\end{eqnarray}
\end{defi}

\begin{pro}\label{pro:ca-semidirect}
Let $((A,\cdot),N)$ and $((V,\circ),\a)$ be two Nijenhuis Jacobi-Jordan algebras, and let
$((V,\rho),\a)$ be a representation of $((A,\cdot),N)$. Define a bilinear product $\star$ on $A\oplus V$ by
\begin{equation}\label{eq:ca-semidirect}
(x+u)\star(y+v)
=x\cdot y+\rho(x)v+\rho(y)u+u\circ v,
\end{equation}
for all $x,y\in A$ and $u,v\in V$. Then $(((V,\circ),\a),\rho)$ is a representation algebra of $((A,\cdot),N)$ if and only if $((A\oplus V,\star),N\oplus\a)$ is a
Nijenhuis Jacobi-Jordan algebra. In this case, we call $\bigl((A\oplus V,\star),N\oplus\alpha\bigr)$ an \textbf{NJJ product algebra of $\bigl((A,\,\cdot),N\bigr)$ and $\bigl((V,\,\circ),\alpha\bigr)$}, and denote it by $(A\#V,N\oplus\alpha)$.
\end{pro}

\begin{proof} Since $(A,\cdot)$ and $(V,\circ)$ are Jacobi-Jordan algebras, and $(V,\rho)$
is a representation of $(A,\cdot)$, the Jacobi-Jordan identity for $\star$
reduces, on mixed triples $(x,u,v)$, to Eq.~\eqref{eq:ca1}. Moreover, the Nijenhuis identity for $N\oplus\a$ on $A\times A$ and $V\times V$ follows from the Nijenhuis
identities for $N$ and $\a$, respectively. On $A\times V$, it is
equivalent to Eq.~\eqref{eq:aff1}. Thus the Nijenhuis identity is satisfied,
and the desired equivalence follows.
\end{proof}

\begin{defi}\label{de:cb} Let $((A,\D),S)$ and $((V,\nabla),\b)$ be two Nijenhuis Jacobi-Jordan coalgebras and $((V,\vp),\b)$ be a corepresentation of $((A,\D),S)$. Then a pair $(((V,\nabla),\b),\vp)$ is called a \textbf{corepresentation coalgebra of} $((A,\D),S)$ if for all $v\in V$,
\begin{eqnarray}
&v_{-1}\o v_{01}\o v_{02}+v_{2-1}\o v_{1}\o v_{20}+v_{2-1}\o v_{20}\o v_{1}=0,&\label{eq:cb1}
\end{eqnarray}
where $\nabla(v)=v_1\o v_2$.
\end{defi}

\begin{pro}\label{pro:cb-semidirect}
Let $((A,\D),S)$ and $((V,\nabla),\b)$ be two Nijenhuis Jacobi-Jordan coalgebras, and let
$((V,\vp),\b)$ be a corepresentation of $((A,\D),S)$. Define a linear map $\D_{\times}:A\oplus V\to (A\oplus V)\o(A\oplus V)$ by\vskip-6mm
\begin{equation}\label{eq:cb-semidirect}
\D_{\times}(x+v)=\D(x)+\nabla(v)+\vp(v)+\sigma\vp(v),
\end{equation}
for all $x\in A$ and $v\in V$. Then $(((V,\nabla),\b),\vp)$ is a corepresentation coalgebra of $((A,\D),S)$ if and only if $((A\oplus V,\D_{\times}), S\oplus\b)$ is a Nijenhuis Jacobi-Jordan coalgebra. In this case, we call $\bigl((A\oplus V,\Delta_\times),S\oplus\beta\bigr)$ an \textbf{NJJ coproduct coalgebra of $\bigl((A,\Delta),S\bigr)$ and $\bigl((V,\nabla),\beta\bigr)$}, and denote it by $(A\times V,S\oplus\beta)$.
\end{pro}

\begin{proof} Dual to Proposition \ref{pro:ca-semidirect}.
\end{proof}

\begin{defi}\label{de:cd} Let $(A,\cdot)$ be a Jacobi-Jordan algebra and $(V,\nabla)$ a Jacobi-Jordan coalgebra and $(V,\rho)$ a representation of $(A,\cdot)$. Then a pair $((V,\nabla),\rho)$ is called a \textbf{representation coalgebra of} $(A,\cdot)$ if for all $x\in A, v\in V$,
\begin{eqnarray}
&\nabla(\rho(x)v)=-\rho(x)v_1\o v_2-v_1\o\rho(x)v_2.&\label{eq:cd1}
\end{eqnarray}
\end{defi}

\begin{defi}\label{de:ce} Let $(A,\D)$ be a Jacobi-Jordan coalgebra and $(V,\circ)$ a Jacobi-Jordan algebra and $(V,\vp)$ a corepresentation of $(A,\D)$. Then a pair $((V,\circ),\vp)$ is called a \textbf{corepresentation algebra of} $(A,\D)$ if for all $ u,v\in V$,
\begin{eqnarray}
&\vp(u\circ v)=-v_{-1}\o u\circ v_0-u_{-1}\o v\circ u_0.&\label{eq:ce1}
\end{eqnarray}
\end{defi}

\begin{thm}\label{thm:crossed-bialgebra} Let $((A,\cdot,\D),N,S)$ be a Nijenhuis Jacobi-Jordan bialgebra, and let $((V,\circ),\a)$ and $((V,\nabla),\b)$ be a Nijenhuis Jacobi-Jordan algebra and a Nijenhuis Jacobi-Jordan coalgebra,respectively. Suppose that $(((V,\circ),\a),\rho)$ is a representation algebra of $((A,\cdot),N)$ and $(((V,\nabla),\b),\vp)$ is a corepresentation coalgebra of $((A,\D),S)$. Equip $A\oplus V$ with the product $\star$ and the coproduct $\D_{\times}$ defined by Eqs.~\eqref{eq:ca-semidirect} and \eqref{eq:cb-semidirect}, respectively.
Then $((A\oplus V,\star,\D_{\times}),N\oplus\a,S\oplus\b)$ is a Nijenhuis Jacobi-Jordan bialgebra if and only if the following conditions hold:
\begin{enumerate}[(1)]
\item \label{it:thm:crossed-bialgebra-1} $((V,\rho,\vp),\a,\b)$ is a crossed module of $((A,\cdot,\D),N,S)$;
\item \label{it:thm:crossed-bialgebra-2} $((V,\nabla),\rho)$ is a representation coalgebra of $(A,\cdot)$;
\item \label{it:thm:crossed-bialgebra-3} $((V,\circ),\vp)$ is a corepresentation algebra of $(A,\D)$;
\item \label{it:thm:crossed-bialgebra-4} $\b$ is adjoint-admissible to $((V,\circ),\a)$, i.e.,
  \begin{eqnarray}
  &\b(\a(u)\circ v)+u\circ\b^2(v)=\a(u)\circ\b(v)+\b(u\circ\b(v)),&\label{eq:cg1}\forall~u,v\in V,
  \end{eqnarray}
  $\a$ is coadjoint-admissible to $((V,\nabla),\b)$, i.e.,
  \begin{eqnarray}
  &\b(\a(v)_1)\o\a(v)_2+v_1\o\a^2(v_2)=\b(v_1)\o\a(v_2)+\a(v)_1\o\a(\a(v)_2),&\label{eq:cg2}\forall~v\in V;
  \end{eqnarray}
\item \label{it:thm:crossed-bialgebra-5} for all $u,v\in V$,
  \begin{eqnarray}
  &\nabla(u\circ v)=-u\circ v_1\o v_2-v_1\o u\circ v_2-v\circ u_1\o u_2-u_1\o v\circ u_2+\psi(u\o v),&\label{eq:cg3}
  \end{eqnarray}
  where\vskip-8mm
  \begin{eqnarray}
  &\qquad\psi(u\o v)=-\rho(v_{-1})u\o v_0-v_0\o\rho(v_{-1})u-\rho(u_{-1})v\o u_0-u_0\o\rho(u_{-1})v.&\label{eq:cg4}
  \end{eqnarray}
\end{enumerate}
In this case, we call this bialgebra \textbf{NJJ biproduct bialgebra} and denote it by $\bigl(A^{\#}_{\times} V,\,N\oplus\alpha,\,S\oplus\beta\bigr)$.
\end{thm}

\begin{proof} By Propositions~\ref{pro:ca-semidirect} and \ref{pro:cb-semidirect},
 $((A\oplus V,\star),N\oplus\a)$ is a Nijenhuis Jacobi-Jordan algebra, and $((A\oplus V,\D_{\times}),S\oplus\b)$ is a Nijenhuis Jacobi-Jordan coalgebra. Thus it remains to verify the bialgebra compatibility and the two admissibility conditions.

\textbf{Step 1.} For all $x,y\in A, u,v\in V$, we compute:
{\small\begin{eqnarray*}
&&\hspace{-11mm}\D_{\times}((x+u)\star(y+v))+(L(x+u)\o \id+\id \o L(x+u))\D_{\times}(y+v)+(L(y+v)\o \id\\
&&+\id \o L(y+v))\D_{\times}(x+u)\\
&&\hspace{-5mm}=\D(x\cdot y)+(\rho(x)v+\rho(y)u+u\circ v)_{-1}\o(\rho(x)v+\rho(y)u+u\circ v)_{0}+(\rho(x)v+\rho(y)u\\
&&+u\circ v)_{0}\o(\rho(x)v+\rho(y)u+u\circ v)_{-1}+(\rho(x)v+\rho(y)u+u\circ v)_{1}\o(\rho(x)v+\rho(y)u+u\circ v)_{2}\\
&&+x\cdot y_{(1)}\o y_{(2)}+\rho(y_{(1)})u\o y_{(2)}+x\cdot v_{-1}\o v_0+\rho(v_{-1})u\o v_0+\rho(x)v_0\o v_{-1}+u\circ v_0\o v_{-1}\\
&&+\rho(x)v_1\o v_2+u\circ v_1\o v_2+y_{(1)}\o x\cdot y_{(2)}+y_{(1)}\o \rho(y_{(2)})u+v_{-1}\o \rho(x)v_0+v_{-1}\o u\circ v_0\\
&&+v_0\o x\cdot v_{-1}+v_0\o \rho(v_{-1})u+v_1\o \rho(x)v_2+v_1\o u\circ v_2+y\cdot x_{(1)}\o x_{(2)}+\rho(x_{(1)})v\o x_{(2)}\\
&&+y\cdot u_{-1}\o u_0+\rho(u_{-1})v\o u_0+\rho(y)u_0\o u_{-1}+v\circ u_0\o u_{-1}+\rho(y)u_1\o u_2+v\circ u_1\o u_2\\
&&+x_{(1)}\o y\cdot x_{(2)}+x_{(1)}\o \rho(x_{(2)})v+u_{-1}\o \rho(y)u_0+u_{-1}\o v\circ u_0+u_0\o y\cdot u_{-1}\\
&&+u_0\o\rho(u_{-1})v+u_1\o\rho(y)u_2+u_1\o v\circ u_2.
\end{eqnarray*}
}
Then Eq.\eqref{eq:ae1} holds for $\D_{\times}$ and $\star$ if and only if Eqs.(\ref{eq:cd1}), (\ref{eq:ce1}), (\ref{eq:ba1}) and (\ref{eq:cg3}) hold.

\textbf{Step 2.} For any $x,y\in A, u,v\in V$, we compute:
{\small\begin{eqnarray*}
&&\hspace{-11mm}(S+\b)((N(x)+\a(u))\star(y+v))+(x+u)\star(S+\b)^2(y+v)\\
&&-(N(x)+\a(u))\star
(S(y)+\b(v))-(S+\b)((x+u)\star(S(y)+\b(v)))\\
&&\hspace{-5mm}=S(N(x)\cdot y)+\b(\rho(N(x))v+\rho(y)\a(u)+\a(u)\circ v)+x\cdot S^2(y)+\rho(x)\b^2(v)+\rho(S^2(y))u\\
&&+u\circ \b^2(v)-N(x)\cdot S(y)-\rho(N(x))\b(v)-\rho(S(y))\a(u)-\a(u)\circ \b(v)-S(x\cdot S(y))\\
&&-\b(\rho(x)\b(v)+\rho(S(y))u+u\circ\b(v)),
\end{eqnarray*}
and
\begin{eqnarray*}
&&\hspace{-11mm}((S+\b)\o \id)\D_{\times}(N(x)+\a(u))+(\id \o (N+\a)^2)\D_{\times}(x+u)\\
&&-((S+\b)\o(N+\a))\D_{\times}(x+u)-(\id\o (N+\a))\D_{\times}(N(x)+\a(u))\\
&&\hspace{-5mm}=S(N(x)_{(1)})\o N(x)_{(2)}+\b(\a(u)_{1})\o \a(u)_2+S(\a(u)_{-1})\o \a(u)_0+\b(\a(u)_0)\o \a(u)_{-1}\\
&&+x_{(1)}\o N^2(x_{(2)})+u_1\o \a^2(u_2)+u_{-1}\o \a^2(u_0)+u_0\o N^2(u_{-1})-S(x_{(1)})\o N(x_{(2)})\\
&&-S(u_{-1})\o \a(u_0)-\b(u_0)\o N(u_{-1})-\b(u_1)\o\a(u_2)-N(x)_{(1)}\o N(N(x)_{(2)})\\
&&-\a(u)_{-1}\o \a(\a(u)_0)-\a(u)_0\o N(\a(u)_{-1})-\a(u)_1\o \a(\a(u)_2).
\end{eqnarray*}
}
Then Eq.\eqref{eq:af3} holds for $\star$ and $N+\a, S+\b$ if and only if Eqs.(\ref{eq:ah1}), (\ref{eq:ah2}) and (\ref{eq:cg1}) hold.
Then Eq.\eqref{eq:af4} holds for $\D_{\times}$ and $N+\a, S+\b$ if and only if Eqs.(\ref{eq:ai1}), (\ref{eq:ai2}) and (\ref{eq:cg2}) hold.

Combining the above equivalences, $\bigl(A^{\#}_{\times} V,\,N\oplus\alpha,\,S\oplus\beta\bigr)$ is a Nijenhuis Jacobi-Jordan bialgebra if and only if conditions  \ref{it:thm:crossed-bialgebra-1}-\ref{it:thm:crossed-bialgebra-5} hold. This completes the proof.
\end{proof}

\begin{defi}\label{de:cf}Let $((A,\cdot,\D),N,S)$ be a Nijenhuis Jacobi-Jordan bialgebra, $((V,\circ),\a)$ a Nijenhuis Jacobi-Jordan algebra and $((V,\nabla),\b)$ a Nijenhuis Jacobi-Jordan coalgebra, then $(((V,\circ,\nabla),$ $\rho,\vp),\a,\b)$ is called a \textbf{braided Nijenhuis Jacobi-Jordan bialgebra} in ${}_{((A,\cdot,\D),N,S)}^{((A,\cdot,\D),N,S)}\mathcal{CM}$ if the following conditions are satisfied:
\begin{enumerate}[(1)]
\item \label{it:de:cf1} $(((V,\circ),\a),\rho)$ is a representation algebra of $((A,\cdot),N)$,
\item \label{it:de:cf2} $(((V,\nabla),\b),\vp)$ is a corepresentation coalgebra of $((A,\D),S)$,
\item \label{it:de:cf3} $((V,\nabla),\rho)$ is a representation coalgebra of $(A,\cdot)$,
\item \label{it:de:cf4} $((V,\circ),\vp)$ is a corepresentation algebra of $(A,\D)$,
\item \label{it:de:cf5} $((V,\rho,\vp),\a,\b)$ is a crossed module of $((A,\cdot,\D),N,S)$,
\item \label{it:de:cf6} $\b$ is adjoint-admissible to $((V,\circ),\a)$ and
  $\a$ is coadjoint-admissible to $((V,\nabla),\b)$,
\item \label{it:de:cf7} for all $u,v\in V$, \eqref{eq:cg3} holds.
\end{enumerate}
\end{defi}

\begin{cor}\label{cor:cff}
 Under the assumption of Theorem \ref{thm:crossed-bialgebra}, $(((V,\circ,\nabla),\rho,\vp),\alpha,\beta)$ is a braided Nijenhuis Jacobi-Jordan bialgebra in ${}_{((A,\cdot,\D),N,S)}^{((A,\cdot,\D),N,S)}\mathcal{CM}$ if and only if $\bigl(A^{\#}_{\times} V,\,N\oplus\alpha,\,S\oplus\beta\bigr)$ is an NJJ biproduct bialgebra.
\end{cor}

\begin{defi}\label{defi:ch} Let $((A,\cdot,\D),N,S)$ be a Nijenhuis Jacobi-Jordan bialgebra and $(((V,\circ,\nabla),$ $\rho,\vp),\a,\b)$ in ${}_{((A,\cdot,\D),N,S)}^{((A,\cdot,\D),N,S)}\mathcal{CM}$ be a braided Nijenhuis Jacobi-Jordan bialgebra. Its \textbf{bosonisation} is the NJJ biproduct bialgebra $(A^{\#}_{\times} V,N\oplus\a,S\oplus\b)$ with $((A,\cdot,\D),N,S)$ as a sub-Nijenhuis Jacobi-Jordan bialgebra, $((V,\circ),\a)$ as a sub-Nijenhuis Jacobi-Jordan algebra and
\begin{eqnarray*}
&x\cdot_{bos}v=\rho(x)v,\quad \D_{bos}(v)=\nabla(v)+v_{-1}\o v_{0}+v_{0}\o v_{-1},&%\label{eq:ch1}
 \forall x\in A,v\in V.
\end{eqnarray*}
\end{defi}

\begin{pro}\label{de:ci} Let $((A,\cdot,\D_{r}),N,S)$ be a quasitriangular Nijenhuis Jacobi-Jordan bialgebra, $((V,\circ),\a)$ a Nijenhuis Jacobi-Jordan algebra and $((V,\nabla),\b)$ a Nijenhuis Jacobi-Jordan coalgebra, then $(((V,\circ,\nabla),\rho),\a,\b)$ is a braided Nijenhuis Jacobi-Jordan bialgebra in\\ ${}_{((A,\cdot,\D_{r}),N,S)}\mathcal{CM}$ if and only if the following conditions are satisfied:
\begin{enumerate}[(1)]
\item \label{it:de:ci1} $((V,\rho),\a,\b)$ is a representation of the $S$-adjoint-admissible Nijenhuis Jacobi-Jordan algebra $((A,\cdot),N)$,
\item \label{it:de:ci2} $(((V,\circ),\a),\rho)$ is a representation algebra of $((A,\cdot),N)$,
\item \label{it:de:ci3} $((V,\nabla),\rho)$ is a representation coalgebra of $(A,\cdot)$,
\item \label{it:de:ci4} $\b$ is adjoint-admissible to $((V,\circ),\a)$,
  $\a$ is coadjoint-admissible to $((V,\nabla),\b)$,
\item \label{it:de:ci5} for all $u,v\in V$
  \begin{eqnarray}
  &\nabla(u\circ v)=-u\circ v_1\o v_2-v_1\o u\circ v_2-v\circ u_1\o u_2-u_1\o v\circ u_2+\psi(u\o v),&\label{eq:ci1}
  \end{eqnarray}
  where
  \begin{eqnarray}
  &\psi(u\o v)=\rho(r^1)u\o\rho(r^2)v+\rho(r^2)v\o\rho(r^1)u+\rho(r^1)v\o\rho(r^2)u
  +\rho(r^2)u\o\rho(r^1)v.&\nonumber %\label{eq:ci2}
  \end{eqnarray}
\end{enumerate}
\end{pro}

\begin{proof} We take $\vp$ to be the corepresentation from Eq.\eqref{eq:bc1}, then Theorem~\ref{tem:bc} supplies the crossed module structure. The representation algebra and representation coalgebra conditions are already part of Proposition~\ref{de:ci}. We verify the two remaining corepresentation requirements directly.

Since $\nabla$ is symmetric and satisfies Eq.\eqref{eq:cd1}, the left side of Eq.\eqref{eq:cb1} becomes
\begin{align*}
 &- r^1\o\nabla(\rho(r^2)v)
   - r^1\o v_1\o\rho(r^2)v_2
   - r^1\o\rho(r^2)v_2\o v_1\\
 &\quad= r^1\o\bigl(
     \rho(r^2)v_1\o v_2+v_1\o\rho(r^2)v_2
     -v_1\o\rho(r^2)v_2-\rho(r^2)v_2\o v_1
   \bigr)=0.
\end{align*}
The last equality uses $\nabla(v)=\sigma\nabla(v)$. Next, by Eq.\eqref{eq:ca1},
\begin{align*}
 \vp(u\circ v)=- r^1\o\rho(r^2)(u\circ v)= r^1\o\bigl(u\circ\rho(r^2)v+v\circ\rho(r^2)u\bigr)=-v_{-1}\o u\circ v_0-u_{-1}\o v\circ u_0,
\end{align*}
which is Eq.\eqref{eq:ce1}. Finally, substitution of Eq.\eqref{eq:bc1} into Eq.\eqref{eq:cg4} yields
\begin{align}
 \psi(u\o v)=
   \rho(r^1)u\o\rho(r^2)v
  +\rho(r^2)v\o\rho(r^1)u\notag+\rho(r^1)v\o\rho(r^2)u
  +\rho(r^2)u\o\rho(r^1)v.
\end{align}
Thus Eq.\eqref{eq:ci1} is exactly Eq.\eqref{eq:cg3}, the remaining braided conditions coincide term by term. Conversely, the crossed module representation, the
representation algebra and representation coalgebra conditions, Eqs. \eqref{eq:cg1}, \eqref{eq:cg2} and \eqref{eq:cg3} give all the conditions in Proposition~\ref{de:ci}.\end{proof}

\begin{defi}\label{defi:cn}Let $(((V,\circ,\nabla),\rho),\a,\b) \in {}_{((A,\cdot,\D_{r}),N,S)}\mathcal{CM}$ be a braided Nijenhuis Jacobi-Jordan bialgebra. Its \textbf{bosonisation} is the NJJ biproduct bialgebra $(A^{\#}_{\times}V,$ $N\oplus\a,S\oplus\b)$ with $((A,\cdot,\D_{r}),N,S)$ as the sub-Nijenhuis Jacobi-Jordan bialgebra, $((V,\circ),\a)$ as the sub-Nijenhuis Jacobi-Jordan algebra and
\begin{eqnarray*}
x\cdot_{bos} v=\rho(x)v, \quad~\D_{bos}(v)=\nabla(v)-r^1\o \rho(r^2)v-\rho(r^2)v\o r^1,~\forall x\in A, v\in V.
\end{eqnarray*}
\end{defi}

Dual to Proposition \ref{de:ci}, we have
\begin{pro}\label{de:cii} Let $((A,\cdot_{\omega},\D),N,S)$ be a coquasitriangular Nijenhuis Jacobi-Jordan bialgebra, $((V,\circ),\a)$ a Nijenhuis Jacobi-Jordan algebra and $((V,\nabla),\b)$ a Nijenhuis Jacobi-Jordan coalgebra, then $(((V,\circ,\nabla),\vp),\a,\b)$ is a braided Nijenhuis Jacobi-Jordan bialgebra in\\ ${}^{((A,\cdot_{\omega},\D),N,S)}\mathcal{CM}$ if and only if the following conditions are satisfied:
\begin{enumerate}[(1)]
\item \label{it:de:cii1} $((V,\vp),\a,\b)$ is a corepresentation of the $N$-coadjoint-admissible Nijenhuis Jacobi-Jordan coalgebra $((A,\D),S)$, %that is Eqs.\eqref{eq:ai1} and \eqref{eq:ai2} hold,
\item \label{it:de:cii2} $(((V,\nabla),\b),\vp)$ is a corepresentation coalgebra of $((A,\D),S)$,
\item \label{it:de:cii3} $((V,\circ),\vp)$ is a corepresentation algebra of $(A,\D)$,
\item \label{it:de:cii4} $\b$ is adjoint-admissible to $((V,\circ),\a)$, %that is, Eq.\eqref{eq:cg1} holds, and
  $\a$ is coadjoint-admissible to $((V,\nabla),\b)$, %that is, Eq.\eqref{eq:cg2} holds,
\item \label{it:de:cii5} for all $u,v\in V$
  \begin{eqnarray*}
  &\nabla(u\circ v)=-u\circ v_1\o v_2-v_1\o u\circ v_2-v\circ u_1\o u_2-u_1\o v\circ u_2+\psi(u\o v),&%\label{eq:cii1}
  \end{eqnarray*}
  where\begin{eqnarray*}
  \begin{aligned}
  \hspace{-0.35cm}\psi(u\o v)=\omega(v_{-1},u_{-1})u_0\o v_0&+\omega(v_{-1},u_{-1})v_0\o u_0\\
  &+\omega(u_{-1},v_{-1})v_0\o u_0+\omega(u_{-1},v_{-1})u_0\o v_0.
  &%\label{eq:cii2}
  \end{aligned}
  \end{eqnarray*}
\end{enumerate}
\end{pro}

\begin{defi}\label{defi:cnn}Let $(((V,\circ,\nabla),\vp),\a,\b) \in {}^{((A,\cdot_{\omega},\D),N,S)}\mathcal{CM}$ be a braided Nijenhuis Jacobi-Jordan bialgebra. Its \textbf{bosonisation} is the NJJ biproduct bialgebra $(A^{\#}_{\times}V,$ $N\oplus\a,S\oplus\b)$ with $((A,\cdot_{\omega},\D),N,S)$ as the sub-Nijenhuis Jacobi-Jordan bialgebra, $((V,\circ),\a)$ as the sub-Nijenhuis Jacobi-Jordan algebra and
\begin{eqnarray*}
x\cdot_{bos} v=-\omega(x,v_{-1})v_{0}, \quad~\D_{bos}(v)=\nabla(v)+v_{-1}\o v_0+v_0\o v_{-1}~\forall x\in A, v\in V.
\end{eqnarray*}
\end{defi}

\subsubsection{Transmutation of Nijenhuis Jacobi-Jordan bialgebras}
\label{subsubsec:transmutation}
 Bosonisation assembles an ordinary bialgebra from braided data. We first establish its converse under a split projection, recovering the braided kernel from the ordinary bialgebra. We then turn to transmutation, which constructs braided structures from quasitriangular or coquasitriangular bialgebra morphisms without requiring such a split projection.

 \begin{defi}\label{de:cff}Let $((B,\circ,\nabla_{B}),\a,\b)$ and $((A,\cdot,\D),N,S)$ be Nijenhuis Jacobi-Jordan bialgebras. A \textbf{split projection} of $((B,\circ,\nabla_{B}),\a,\b)$ onto $((A,\cdot,\D),N,S)$ is a pair $(\pi,i)$ of Nijenhuis Jacobi-Jordan bialgebra homomorphisms $((B,\circ,\nabla_{B}),\a,\b)\overset{\pi}{\underset{i}{\rightleftarrows}}((A,\cdot,\D),N,S)$ such that $\pi$ is a surjection, $i$ is an inclusion, and $\pi\circ i=\id$.
 \end{defi}

 \begin{thm}\label{thm:chh} Any Nijenhuis Jacobi-Jordan bialgebra $((B,\circ,\nabla_{B}),\a,\b)$ with a split Nijenhuis Jacobi-Jordan bialgebra projection $((B,\circ,\nabla_{B}),\a,\b)\overset{\pi}{\underset{i}{\rightleftarrows}}((A,\cdot,\D),N,S)$ is of this form, with $V=\ker\pi$ and a braided Nijenhuis Jacobi-Jordan bialgebra $(((V,\circ,\nabla),\rho,\vp),\a|_{V},\b|_{V})$ in ${}_{((A,\cdot,\D),N,S)}^{((A,\cdot,\D),N,S)}\mathcal{CM}$ given by $((V,\circ),\a|_{V})\subset ((B,\circ),\a)$ as a Nijenhuis Jacobi-Jordan algebra and
 \begin{eqnarray*}
 &\rho(x)v=i(x)\circ v,\quad \vp=(\pi\o \id)\circ \nabla_{B},\quad \nabla=(\id-i\circ\pi)^{\o 2}\circ\nabla_{B},&~\forall x\in A,v\in V,
 \end{eqnarray*}
 where $\nabla_{B}(v)=v_{[1]}\o v_{[2]}$.

 Moreover, the map $\Phi:A^{\#}_{\times}V\to B, \Phi(x+v)=i(x)+v$, is an isomorphism of Nijenhuis Jacobi-Jordan bialgebras, with inverse $\Phi^{-1}:B\to A^{\#}_{\times}V,~~\Phi^{-1}(b)=\pi(b)+(\id_B-i\circ\pi)(b)$. Hence $((B,\circ,\nabla_B),\alpha,\beta)\cong \bigl(A^{\#}_{\times}V,\, N\oplus\alpha|_V,\,S\oplus\beta|_V\bigr)$, where $\bigl(A^{\#}_{\times}V,\, N\oplus\alpha|_V,\,S\oplus\beta|_V\bigr)$ denotes the NJJ biproduct, equivalently the bosonisation, of $((A,\cdot,\D),N,S)$ and $((V,\circ,\nabla), \a|_{V},\b|_{V})$.
 \end{thm}

 \begin{proof} Consider a split projection, namely a surjective bialgebra homomorphism $\pi:((B,\circ,\nabla_{B}),$ $\a,\b)\rightarrow ((A,\cdot,\D),N,S)$ and an inclusion $i:((A,\cdot,\D),N,S)\rightarrow ((B,\circ,\nabla_{B}),\a,\b)$ between Nijenhuis Jacobi-Jordan bialgebras. Set $V=\ker\pi$. We show $(((V,\circ,\nabla),\rho,\vp),\a|_{V},\b|_{V})$ is a braided Nijenhuis Jacobi-Jordan bialgebra in ${}_{((A,\cdot,\D),N,S)}^{((A,\cdot,\D),N,S)}\mathcal{CM}$.

 First of all, we show $\a|_{V},\b|_{V}:V\rightarrow V$. For all $v\in V$, we have $\pi(\a(v))=N(\pi(v))=0, \pi(\b(v))=S(\pi(v))=0$.  Hence $\a(v),\b(v)\in \ker\pi=V$. Next we show $\rho: A\to \End(V)$. For all $x\in A$ and $v\in V$, we have $\pi(\rho(x)v)=\pi(i(x)\circ v)=\pi(i(x))\cdot \pi(v)=0$. Thus $\rho(x)v\in \ker\pi=V$. For all $v\in V$, we have $(\id\o \pi)\vp(v)=\pi(v_{[1]})\o \pi(v_{[2]})=\D(\pi(v))=0$. Hence $\vp:V\rightarrow A\o V$. In what follows, we take nine steps to finish the proof.

\textbf{Step 1.} We show that $(((V,\circ),\a|_{V}),\rho)$ is a representation algebra of $((A,\cdot),N)$.

For all $x,y\in A, u,v \in V$,
\begin{eqnarray*}
\rho(x\cdot y)v+\rho(x)\rho(y)v+\rho(y)\rho(x)v
\hspace{-3mm}&=&\hspace{-3mm}i(x\cdot y)\circ v+i(x)\circ(i(y)\circ v)+i(y)\circ (i(x)\circ v)\\
&=&\hspace{-3mm}(i(x)\circ i(y))\circ v+i(x)\circ(i(y)\circ v)+i(y)\circ (i(x)\circ v)\\
&=&\hspace{-3mm}v\circ (i(x)\circ i(y))+i(x)\circ(i(y)\circ v)+i(y)\circ (i(x)\circ v)\stackrel{(\ref{eq:a2})}{=}0.
\end{eqnarray*}
Thus $(V,\rho)$ is a representation of $(A,\cdot)$. 
\begin{eqnarray*}
&&\hspace{-6mm}\rho(N(x))\a(v)+\a^2(\rho(x)v)-\a(\rho(N(x))v)-\a(\rho(x)\a(v))\\
&&=i(N(x))\circ \a(v)+\a^2(i(x)\circ v)-\a(i(N(x))\circ v)-\a(i(x)\circ \a(v))\\
&&=\a(i(x))\circ \a(v)+\a^2(i(x)\circ v)-\a(\a(i(x))\circ v)-\a(i(x)\circ \a(v))\stackrel{(\ref{eq:af1})}{=}0.
\end{eqnarray*}
Thus $((V,\rho),\a|_{V})$ is a representation of $((A,\cdot),N)$.
\begin{eqnarray*}
&&\rho(x)(u\circ v)+u\circ (\rho(x)v)+v\circ (\rho(x)u)=i(x)\circ (u\circ v)+u\circ (i(x)\circ v)+v\circ (i(x)\circ u)\stackrel{(\ref{eq:a2})}{=}0.
\end{eqnarray*}
Thus Eq.\eqref{eq:ca1} holds.

\textbf{Step 2.} We show that $((V,\nabla),\b|_{V})$ is a Nijenhuis Jacobi-Jordan coalgebra.

Writing $p=\id-i\circ \pi$, we have
\begin{eqnarray*}
 (\id\o \nabla)\nabla(v)
 \hspace{-3mm}&=&\hspace{-3mm}(\id\o \nabla)(p(v_{[1]})\o p(v_{[2]}))\\
 &=&\hspace{-3mm}p(v_{[1]})\o p(p(v_{[2]})_{[1]})\o p(p(v_{[2]})_{[2]})\\
&=&\hspace{-3mm}(p\o p\o p)(\id \o \nabla_{B})\nabla_{B}(v)-p(v_{[1]})\o p((i\circ\pi(v_{[2]}))_{[1]})\o p((i\circ\pi(v_{[2]}))_{[2]})\\
&=&\hspace{-3mm}(p\o p\o p)(\id \o \nabla_{B})\nabla_{B}(v)-p(v_{[1]})\o p\circ i\circ\pi(v_{[2][1]})\o p\circ i\circ\pi(v_{[2][2]})\\
&=&\hspace{-3mm}(p\o p\o p)(\id \o \nabla_{B})\nabla_{B}(v).
\end{eqnarray*}
Thus this equation holds since $i\circ \pi$ is a Jacobi-Jordan coalgebra map and $p\circ i\circ\pi=0$. Hence $\nabla$ obeys the coJacobi identity since $\nabla_{B}$ does. We next show that $((V,\nabla),\b|_{V})$ is a Nijenhuis Jacobi-Jordan coalgebra. Since $\pi$ and $i$ preserve the operator, $p\b=\b p$.
Consequently the Nijenhuis coalgebra residual is exactly
\begin{align*}
&\hspace{-6mm}(\b\otimes\b)\nabla(v)+\nabla(\b^2(v))
 -(\b\otimes\id+\id\otimes\b)\nabla(\b(v))\\
&=(p\otimes p)\bigl(
 (\b\otimes\b)\nabla_B(v)+\nabla_B(\b^2(v))
 -(\b\otimes\id+\id\otimes\b)\nabla_B(\b(v))\bigr)\stackrel{(\ref{eq:af2})}{=}0.
\end{align*}
Thus $((V,\nabla),\b|_{V})$ is a Nijenhuis Jacobi-Jordan coalgebra.

\textbf{Step 3.} We next show that $(((V,\nabla),\b|_{V}),\vp)$ is a corepresentation coalgebra of $((A,\D),S)$.
\begin{eqnarray*}
&&\hspace{-5mm}(\D\o\id)\vp(v)+(\id\o\vp)(\vp(v))+(\sigma\o\id)(\id\o\vp)(\vp(v))\\
&&=\D(\pi(v_{[1]}))\o v_{[2]}+\pi(v_{[1]})\o \pi(v_{[2][1]})\o v_{[2][2]}+\pi(v_{[2][1]})\o \pi(v_{[1]})\o v_{[2][2]}\\
&&=(\pi\o\pi\o\id)(v_{[1][1]}\o v_{[1][2]}\o v_{[2]}+v_{[1]}\o v_{[2][1]}\o v_{[2][2]}+v_{[2][1]}\o v_{[1]}\o v_{[2][2]})\stackrel{(\ref{eq:ac2})}{=}0.
\end{eqnarray*}
Hence $(V,\vp)$ is a corepresentation of $(A,\D)$.
\begin{eqnarray*}
&&\hspace{-6mm}(S\o\b)\vp(v)+\vp(\b^2(v))-(S\o \id)\vp(\b(v))-(\id \o \b)\vp(\b(v))\\
&&=S(\pi(v_{[1]}))\o \b(v_{[2]})+\pi(\b^2(v)_{[1]})\o \b^2(v)_{[2]}-S(\pi(\b(v)_{[1]}))\o\b(v)_{[2]}\\
&&\quad-\pi(\b(v)_{[1]})\o \b(\b(v)_{[2]})\\
&&=(\pi\o\id)(\b(v_{[1]})\o \b(v_{[2]})+\b^2(v)_{[1]}\o \b^2(v)_{[2]}-\b(\b(v)_{[1]})\o \b(v)_{[2]}-\b(v)_{[1]}\o \b(\b(v)_{[2]}))\\
&&\stackrel{(\ref{eq:af2})}{=}0.
\end{eqnarray*}
Hence $((V,\vp),\b|_{V})$ is a corepresentation of $((A,\D),S)$.
\begin{eqnarray*}
&&\hspace{-5mm}(\id\o\nabla)\vp(v)+(\sigma\o\id)(\id \o \vp)\nabla(v)+(\vp\o\id)\nabla(v)\\
&&=\pi(v_{[1]})\o v_{[2][1]}\o v_{[2][2]}-\pi(v_{[1]})\o v_{[2][1]}\o i\circ\pi(v_{[2][2]})-\pi(v_{[1]})\o i\circ\pi(v_{[2][1]})\o v_{[2][2]}\\
&&\quad+\pi(v_{[1]})\o i\circ\pi(v_{[2][1]})\o i\circ \pi(v_{[2][2]})+\pi(v_{[2][1]})\o v_{[1]}\o v_{[2][2]}-\pi((i\circ \pi(v_{[2]}))_{[1]})\o v_{[1]}\\
&&\quad\o (i\circ\pi(v_{[2]}))_{[2]}-\pi(v_{[2][1]})\o i\circ\pi(v_{[1]})\o v_{[2][2]}+\pi ((i\circ\pi(v_{[2]}))_{[1]})\o i\circ \pi(v_{[1]})\\
&&\quad\o (i\circ\pi(v_{[2]}))_{[2]}+\pi(v_{[1][1]})\o v_{[1][2]}\o v_{[2]}-\pi(v_{[1][1]})\o v_{[1][2]}\o i\circ\pi(v_{[2]})\\
&&\quad-\pi ((i\circ\pi(v_{[1]}))_{[1]})\o (i\circ \pi(v_{[1]}))_{[2]}\o v_{[2]}+\pi ((i\circ\pi(v_{[1]}))_{[1]})\o (i\circ \pi(v_{[1]}))_{[2]}\o i\circ\pi(v_{[2]})\\
&&=(\pi\o\id\o\id)(v_{[1]}\o v_{[2][1]}\o v_{[2][2]}+v_{[2][1]}\o v_{[1]}\o v_{[2][2]}+v_{[1][1]}\o v_{[1][2]}\o v_{[2]})\\
&&\quad-(\pi\o\id\o i\circ\pi)(v_{[1]}\o v_{[2][1]}\o v_{[2][2]}+v_{[2][1]}\o v_{[1]}\o v_{[2][2]}+v_{[1][1]}\o v_{[1][2]}\o v_{[2]})\\
&&\quad-(\pi\o i\circ\pi\o\id)(v_{[1]}\o v_{[2][1]}\o v_{[2][2]}+v_{[2][1]}\o v_{[1]}\o v_{[2][2]}+v_{[1][1]}\o v_{[1][2]}\o v_{[2]})\\
&&\quad+(\pi\o i\circ\pi\o i\circ\pi)(v_{[1]}\o v_{[2][1]}\o v_{[2][2]}+v_{[2][1]}\o v_{[1]}\o v_{[2][2]}+v_{[1][1]}\o v_{[1][2]}\o v_{[2]})\\
&&\stackrel{(\ref{eq:ac2})}=0.
\end{eqnarray*}
Thus $(((V,\nabla),\b|_{V}),\vp)$ is a corepresentation coalgebra of $((A,\D),S)$.

\textbf{Step 4.} We show that $((V,\nabla),\rho)$ is a representation coalgebra of $(A,\cdot)$.
\begin{eqnarray*}
&&\hspace{-5mm}\nabla(\rho(x)v)+\rho(x)v_1\o v_2+v_1\o\rho(x)v_2\\
&&=-i(x)\circ v_{[1]}\o v_{[2]}+i(x)\circ v_{[1]}\o i\circ\pi(v_{[2]})+i\circ\pi(i(x)\circ v_{[1]})\o v_{[2]}-i\circ\pi(i(x)\circ v_{[1]})\\
&&\quad\o i\circ\pi(v_{[2]})-v_{[1]}\o i(x)\circ v_{[2]}+v_{[1]}\o i\circ\pi(i(x)\circ v_{[2]})+i\circ\pi(v_{[1]})\o i(x)\circ v_{[2]}\\
&&\quad-i\circ\pi(v_{[1]})\o i\circ\pi(i(x)\circ v_{[2]})-v \circ i(x)_{[1]}\o i(x)_{[2]}+v\circ i(x)_{[1]}\o i\circ \pi(i(x)_{[2]})\\
&&\quad+i\circ\pi(v\circ i(x)_{[1]})\o i(x)_{[2]}-i\circ \pi(v\circ i(x)_{[1]})\o i\circ\pi(i(x)_{[2]})-i(x)_{[1]}\o v\circ i(x)_{[2]}\\
&&\quad+i(x)_{[1]}\o i\circ\pi(v\circ i(x)_{[2]})+i\circ\pi(i(x)_{[1]})\o v\circ i(x)_{[2]}-i\circ\pi(i(x)_{[1]})\o i\circ\pi(v\circ i(x)_{[2]})\\
&&\quad+i(x)\circ v_{[1]}\o v_{[2]}-i(x)\circ v_{[1]}\o i\circ\pi(v_{[2]})-i(x)\circ (i\circ\pi(v_{[1]}))\o v_{[2]}+i(x)\circ(i\circ\pi(v_{[1]}))\\
&&\quad\o i\circ\pi(v_{[2]})+v_{[1]}\o i(x)\circ v_{[2]}-v_{[1]}\o i(x)\circ (i\circ\pi(v_{[2]}))-i\circ\pi(v_{[1]})\o i(x)\circ v_{[2]}\\
&&\quad+i\circ\pi(v_{[1]})\o i(x)\circ(i\circ\pi(v_{[2]}))=0.
\end{eqnarray*}
Thus $((V,\nabla),\rho)$ is a representation coalgebra of $(A,\cdot)$.

\textbf{Step 5.} We show that $((V,\circ),\vp)$ is a corepresentation algebra of $(A,\D)$.
\begin{eqnarray*}
&&\hspace{-6mm}\vp(u\circ v)+v_{-1}\o u\circ v_0+u_{-1}\o v\circ u_0\\
&&=\pi((u\circ v)_{[1]})\o (u\circ v)_{[2]}+\pi(v_{[1]})\o u\circ v_{[2]}+\pi(u_{[1]})\o v\circ u_{[2]}\\
&&=-\pi(u\circ v_{[1]})\o v_{[2]}-\pi(v_{[1]})\o u\circ v_{[2]}-\pi(v\circ u_{[1]})\o u_{[2]}-\pi(u_{[1]})\o v\circ u_{[2]}\\
&&\quad+\pi(v_{[1]})\o u\circ v_{[2]}+\pi(u_{[1]})\o v\circ u_{[2]}=0.
\end{eqnarray*}
Thus $((V,\circ),\vp)$ is a corepresentation algebra of $(A,\D)$.

\textbf{Step 6.} We show that $((V,\rho,\vp),\a|_{V},\b|_{V})$ is a crossed module of $((A,\cdot,\D),N,S)$.

First of all, we verify Eqs. \eqref{eq:ah1} and \eqref{eq:ah2} hold:
\begin{eqnarray*}
&&\hspace{-6mm}\b(\rho(N(x))v)+\rho(x)\b^2(v)-\rho(N(x))\b(v)-\b(\rho(x)\b(v))\\
&&=\b(i(N(x))\circ v)+i(x)\circ \b^2(v)-i(N(x))\circ \b(v)-\b(i(x)\circ \b(v))\\
&&=\b(\a(i(x))\circ v)+i(x)\circ \b^2(v)-\a(i(x))\circ \b(v)-\b(i(x)\circ \b(v))\stackrel{(\ref{eq:af3})}{=}0,\\
&&\hspace{-6mm}\b(\rho(x)\a(v))+\rho(S^2(x))v-\rho(S(x))\a(v)-\b(\rho(S(x))v)\\
&&=\b(i(x)\circ \a(v))+i(S^2(x))\circ v-i(S(x))\circ \a(v)-\b(i(S(x))\circ v)\\
&&=\b(i(x)\circ \a(v))+\b^2(i(x))\circ v-\b(i(x))\circ \a(v)-\b(\b(i(x))\circ v)\stackrel{(\ref{eq:af3})}{=}0.
\end{eqnarray*}
Thus $((V,\rho),\a|_{V},\b|_{V})$ is a representation of the $S$-adjoint-admissible Nijenhuis Jacobi-Jordan algebra $((A,\cdot),N)$.
 Next we show Eqs.\eqref{eq:ai1} and \eqref{eq:ai2} hold:
\begin{eqnarray*}
&&\hspace{-6mm}S(\a(v)_{-1})\o \a(v)_{0}+v_{-1}\o \a^2(v_{0})-S(v_{-1})\o \a(v_0)-\a(v)_{-1}\o \a(\a(v)_0)\\
&&=S(\pi(\a(v)_{[1]}))\o \a(v)_{[2]}+\pi(v_{[1]})\o \a^2(v_{[2]})-S(\pi(v_{[1]}))\o \a(v_{[2]})-\pi(\a(v)_{[1]})\o \a(\a(v)_{[2]})\\
&&=(\pi\o\id)(\b(\a(v)_{[1]})\o \a(v)_{[2]}+v_{[1]}\o \a^2(v_{[2]})-\b(v_{[1]})\o \a(v_{[2]})-\a(v)_{[1]}\o \a(\a(v)_{[2]}))\\
&&\stackrel{(\ref{eq:af4})}=0,\\
&&\hspace{-6mm}\a(v)_{-1}\o \b(\a(v)_0)+N^2(v_{-1})\o v_0-N(v_{-1})\o \b(v_0)-N(\a(v)_{-1})\o \a(v)_0\\
&&=\pi(\a(v)_{[1]})\o \b(\a(v)_{[2]})+N^2(\pi(v_{[1]}))\o v_{[2]}-N(\pi(v_{[1]}))\o \b(v_{[2]})-N(\pi(\a(v)_{[1]}))\o \a(v)_{[2]}\\
&&=(\pi\o\id)(\a(v)_{[1]}\o \b(\a(v)_{[2]})+\a^2(v_{[1]})\o v_{[2]}-\a(v_{[1]})\o \b(v_{[2]})-\a(\a(v)_{[1]})\o \a(v)_{[2]})\\
&&\stackrel{(\ref{eq:af4})}=0.
\end{eqnarray*}
Thus $((V,\vp),\a|_{V},\b|_{V})$ is a corepresentation of the $N$-coadjoint-admissible Nijenhuis Jacobi-Jordan coalgebra $((A,\D),S)$.
 Next we show Eq.\eqref{eq:ba1} holds:
\begin{eqnarray*}
&&\hspace{-6mm}(\rho(x)v)_{-1}\o (\rho(x)v)_{0}+x\cdot v_{-1}\o v_{0}+v_{-1}\o \rho(x)v_0+x_{(1)}\o \rho(x_{(2)})v\\
&&=-\pi(i(x)\circ v_{[1]})\o v_{[2]}-\pi(v_{[1]})\o i(x)\circ v_{[2]}-\pi(v\circ i(x)_{[1]})\o i(x)_{[2]}-\pi(i(x)_{[1]})\o v\circ i(x)_{[2]}\\
&&\quad+x\cdot\pi(v_{[1]})\o v_{[2]}+\pi(v_{[1]})\o i(x)\circ v_{[2]}+x_{(1)}\o i(x_{(2)})\circ v=0.
\end{eqnarray*}
Thus Eq.\eqref{eq:ba1} holds.

\textbf{Step 7.} We verify that Eqs.\eqref{eq:cg1} and \eqref{eq:cg2} hold, Eq.\eqref{eq:cg1} follows directly since $((B,\circ,\nabla_{B}),$ $\a,\b)$ is a Nijenhuis Jacobi-Jordan bialgebra. Next we show Eq.\eqref{eq:cg2} holds:
As $p=\id-i\pi$ commutes with both $\a$ and $\b$, then we have:
\begin{align*}
&\hspace{-6mm}(\b\otimes\id)\nabla(\a(v))
 +(\id\otimes\a^2)\nabla(v)
 -(\b\otimes\a)\nabla(v)
 -(\id\otimes\a)\nabla(\a(v))\\
&=(p\otimes p)\Bigl(
 (\b\otimes\id)\nabla_B(\a(v))
 +(\id\otimes\a^2)\nabla_B(v)
 -(\b\otimes\a)\nabla_B(v)
 -(\id\otimes\a)\nabla_B(\a(v))\Bigr)\stackrel{(\ref{eq:af4})}{=}0.
\end{align*}
Thus Eq.\eqref{eq:cg2} holds.

\textbf{Step 8.} We verify that Eq.\eqref{eq:cg3} holds:
{\small\begin{eqnarray*}
 \nabla(u\circ v)
\hspace{-3mm}&=&\hspace{-3mm}-u\circ v_{[1]}\o v_{[2]}+u\circ v_{[1]}\o i\circ\pi(v_{[2]})+i\circ\pi(u\circ v_{[1]})\o v_{[2]}-i\circ\pi(u\circ v_{[1]})\\
&&\o i\circ\pi(v_{[2]})-v_{[1]}\o u\circ v_{[2]}+v_{[1]}\o i\circ\pi(u\circ v_{[2]})+i\circ\pi(v_{[1]})\o u\circ v_{[2]}\\
&&-i\circ\pi(v_{[1]})\o i\circ\pi(u\circ v_{[2]})-v\circ u_{[1]}\o u_{[2]}+v\circ u_{[1]}\o i\circ\pi(u_{[2]})\\
&&+i\circ\pi(v\circ u_{[1]})\o u_{[2]}-i\circ\pi(v\circ u_{[1]})\o i\circ\pi(u_{[2]})-u_{[1]}\o v\circ u_{[2]}\\
&&+u_{[1]}\o i\circ\pi(v\circ u_{[2]})+i\circ\pi(u_{[1]})\o v\circ u_{[2]}-i\circ\pi(u_{[1]})\o i\circ\pi(v\circ u_{[2]})\\
\hspace{-3mm}&=&\hspace{-3mm}-u\circ v_{[1]}\o v_{[2]}-v_{[1]}\o u\circ v_{[2]}-v\circ u_{[1]}\o u_{[2]}-u_{[1]}\o v\circ u_{[2]}\\
&&+u\circ v_{[1]}\o i\circ\pi(v_{[2]})+i\circ\pi(v_{[1]})\o u\circ v_{[2]}+v\circ u_{[1]}\o i\circ\pi(u_{[2]})\\
&&+i\circ\pi(u_{[1]})\o v\circ u_{[2]},\\
&=&\hspace{-3mm}-u\circ v_{[1]}\o v_{[2]}-v_{[1]}\o u\circ v_{[2]}+u\circ v_{[1]}\o i\circ\pi(v_{[2]})+v_{[1]}\o u\circ (i\circ\pi(v_{[2]}))\\
&&+u\circ (i\circ\pi(v_{[1]}))\o v_{[2]}+i\circ\pi(v_{[1]})\o u\circ v_{[2]}-u\circ (i\circ\pi(v_{[1]}))\o i\circ\pi(v_{[2]})\\
&&-i\circ\pi(v_{[1]})\o u\circ (i\circ\pi(v_{[2]}))-v\circ u_{[1]}\o u_{[2]}-u_{[1]}\o v\circ u_{[2]}+v\circ u_{[1]}\o i\circ\pi(u_{[2]})\\
&&+u_{[1]}\o v\circ (i\circ\pi(u_{[2]}))+v\circ (i\circ\pi(u_{[1]}))\o u_{[2]}+i\circ\pi(u_{[1]})\o v\circ u_{[2]}\\
&&-v\circ (i\circ\pi(u_{[1]}))\o i\circ\pi(u_{[2]})-i\circ\pi(u_{[1]})\o v\circ (i\circ\pi(u_{[2]}))-(i\circ\pi(v_{[1]}))\circ u\o v_{[2]}\\
&&-v_{[2]}\o (i\circ\pi(v_{[1]}))\circ u-(i\circ\pi(u_{[1]}))\circ v\o u_{[2]}-u_{[2]}\o (i\circ\pi(u_{[1]}))\circ v\\
&=&\hspace{-3mm}-(L(u)\o \id+\id \o L(u))\nabla(v)-(L(v)\o \id+\id \o L(v))\nabla(u)-\rho(v_{-1})u\o v_0 \\
&&\hspace{5cm}-v_0\o\rho(v_{-1})u-\rho(u_{-1})v\o u_0-u_0\o\rho(u_{-1})v.
\end{eqnarray*}}
Hence we obtain Eq.\eqref{eq:cg3} holds.

\textbf{Step 9.} We finally prove that the given Nijenhuis Jacobi-Jordan bialgebra $((B,\circ,\nabla_B),\alpha,\beta)$ is isomorphic to the bosonisation of the braided Nijenhuis Jacobi-Jordan bialgebra obtained on $V=\ker\pi$.

Put $q=i\circ\pi, p=\id_B-q=\id_B-i\circ\pi$. Since $\pi\circ i=\id_A$, we have $p^2=p,q^2=q,pq=qp=0$. Moreover, $B=i(A)\oplus V$. Indeed, for every $b\in B$, $b=i(\pi(b))+\bigl(b-i(\pi(b))\bigr)$, and $\pi\bigl(b-i(\pi(b))\bigr)=\pi(b)-\pi i(\pi(b))=0$, thus $b-i(\pi(b))\in V$. The sum is direct because $i(A)\cap V=\{0\}$.

Recall that $\Phi(x+v)=i(x)+v$, with inverse $\Phi^{-1}(b)=\pi(b)+(\id_B-i\circ\pi)(b)$. Hence $\Phi$ is a vector-space isomorphism.

We next verify that $\Phi$ preserves the coproduct. For $v\in V$, $(q\otimes q)\nabla_B(v)
=(i\otimes i)(\pi\otimes\pi)\nabla_B(v)=(i\otimes i)\D(\pi(v))=0$. Using $\id_B=p+q$, we obtain $\nabla_B(v)=(p\otimes p)\nabla_B(v)+(q\otimes p)\nabla_B(v)+(p\otimes q)\nabla_B(v)+(q\otimes q)\nabla_B(v)$. The first term is $\nabla(v)$ by definition. Since
$\vp(v)\in A\otimes V$ and $p$ acts as the identity on $V$, $(q\otimes p)\nabla_B(v)
=(i\otimes\id_V)\vp(v)$. Since $\nabla_B$ is cocommutative, $(p\otimes q)\nabla_B(v)
=\sigma(q\otimes p)\nabla_B(v)=\sigma(i\otimes\id_V)\vp(v)$. Consequently, $\nabla_B(v)
=\nabla(v)+(i\otimes\id_V)\vp(v)+\sigma(i\otimes\id_V)\vp(v)$. Writing $\vp(v)=v_{-1}\otimes v_0$, this becomes $\nabla_B(v)=\nabla(v)+i(v_{-1})\otimes v_0
+v_0\otimes i(v_{-1})$.

On the other hand, since $i$ is a coalgebra homomorphism, $\nabla_B(i(x))=(i\otimes i)\D(x)$. Therefore, for the bosonisation coproduct on $A\oplus V$, $\D_{\mathrm{bos}}(x+v)=\D(x)+\nabla(v)+v_{-1}\otimes v_0 +v_0\otimes v_{-1}$,
we have $(\Phi\otimes\Phi)\D_{\mathrm{bos}}(x+v)=\nabla_B(\Phi(x+v))$. Thus $\Phi$ preserves the coproduct.

We now verify that $\Phi$ preserves the product. Since $\pi$ is an algebra homomorphism and $V=\ker\pi$, we have $B\circ V\subseteq V$. For $x,y\in A$ and $u,v\in V$,
\begin{equation*}
\begin{aligned}
\Phi\bigl((x+u)\cdot_{\mathrm{bos}}(y+v)\bigr)
=\Phi\bigl(x\cdot y+\rho(x)v+\rho(y)u+u\circ v\bigr)=i(x\cdot y)+\rho(x)v+\rho(y)u+u\circ v\\
=i(x)\circ i(y)+i(x)\circ v+i(y)\circ u+u\circ v=(i(x)+u)\circ(i(y)+v)=\Phi(x+u)\circ\Phi(y+v),
\end{aligned}
\end{equation*}
where we used $\rho(x)v=i(x)\circ v$. Hence $\Phi$ is an algebra homomorphism.

Finally, since $i$ and $\pi$ are homomorphisms of Nijenhuis Jacobi-Jordan bialgebras, we have $\a\circ i=i\circ N, \b\circ i=i\circ S$, and $\pi\circ\a=N\circ\pi$, $\pi\circ\b=S\circ\pi$. Thus, for $x\in A$ and $v\in V$, $\Phi\bigl((N+\a|_{V})(x+v)\bigr)=i(N(x))+\a(v)=\a(i(x)+v)=\a(\Phi(x+v))$,
and similarly, $\Phi\bigl((S+\b|_{V})(x+v)\bigr)=\b(\Phi(x+v))$. Therefore $\Phi$ is an isomorphism of Nijenhuis Jacobi-Jordan bialgebras. Hence $((B,\circ,\nabla_B),\alpha,\beta)$ is the bosonisation of the braided Nijenhuis Jacobi-Jordan bialgebra induced on $V=\ker\pi$.
These finish the proof.
\end{proof}

 The split-projection reconstruction explains when a bialgebra is a bosonisation. The next construction instead starts from a bialgebra morphism and a quasitriangular structure, yielding a braided coproduct by transmutation.

\begin{thm}\label{thm:cj} Let $i:((A,\cdot,\D_{r}),N,S)\rightarrow ((B,\circ,\nabla_{B}),\a,\b)$ be a map of Nijenhuis Jacobi-Jordan bialgebras, with $((A,\cdot,\D_{r}),N,S)$ quasitriangular. Let $V$ denote the vector space
underlying $B$, and identify $V$ with $B$ as vector spaces.  Endow $V$ with
the product and the Nijenhuis operators inherited from $B$: $u\circ_V v:=u\circ v,~~
\alpha_V:=\alpha,~~\beta_V:=\beta$. For all $x\in A, v\in V$, define $\rho:A\to\operatorname{End}(V)$ and a linear map
$\nabla:V\to V\otimes V$ by
\begin{equation*}
\rho(x)v=i(x)\circ v
\quad and \quad
\nabla(v)=\nabla_B(v)
+i(r^1)\otimes\rho(r^2)v
+\rho(r^2)v\otimes i(r^1).
\end{equation*}
Then $(((V,\circ_V,\nabla),\rho),\alpha_V,\beta_V)
\in{}_{((A,\cdot,\D_r),N,S)}\mathcal{CM}$
is a braided Nijenhuis Jacobi-Jordan bialgebra.  It is called the
\textbf{transmutation} of
$((B,\circ,\nabla_B),\alpha,\beta)$ with respect to the morphism $i$.
\end{thm}

\begin{proof} We only show that Eq.\eqref{eq:ci1} holds as follows and the rest can be checked similarly. For all $u,v \in V$, one calculates
\begin{eqnarray*}
\nabla(u\circ v)\hspace{-3mm}&=&\hspace{-3mm}-(L(u)\o \id +\id \o L(u))\nabla_{B}(v)-(L(v)\o \id +\id \o L(v))\nabla_{B}(u)+i(r^1)\o i(r^2)\\
&&\circ (u\circ v)+i(r^2)\circ(u\circ v)\o i(r^1)\\
&\stackrel{(\ref{eq:a2})}=&\hspace{-3mm}-(L(u)\o \id +\id \o L(u))\nabla_{B}(v)-(L(v)\o \id +\id \o L(v))\nabla_{B}(u)-i(r^1)\o v\\
&&\circ(i(r^2)\circ u)-i(r^1)\o u\circ(i(r^2)\circ v)-u\circ (i(r^2)\circ v)\o i(r^1)\\
&&-v\circ (i(r^2)\circ u)\o i(r^1)\\ 
&=&\hspace{-3mm}-(L(u)\o \id +\id \o L(u))\nabla(v)-(L(v)\o \id +\id \o L(v))\nabla(u)+i(r^1)\circ u\\
&&\o i(r^2)\circ v+i(r^2)\circ v\o i(r^1)\circ u+i(r^1)\circ v\o i(r^2)\circ u+i(r^2)\circ u\o i(r^1)\circ v,
\end{eqnarray*}
finishing the proof.
\end{proof}

\begin{cor}\label{cor:ck} Every quasitriangular Nijenhuis Jacobi-Jordan bialgebra $((A,\cdot,\D_{r}),N,S)$ has a transmutation $(((A,\cdot,\underline{\D}),L),N,S) \in {}_{((A,\cdot,\D_{r}),N,S)}\mathcal{CM}$ by $L$, the same product, and $\underline{\D}(x)=x\cdot r^1\o r^2+x\cdot r^2\o r^1.$
\end{cor}

\begin{proof} We take the identity map $i=\id:((A,\cdot,\D_{r}),N,S)\rightarrow ((A,\cdot,\D_{r}),N,S)$. Its braided coproduct from Theorem \ref{thm:cj} is $\underline{\D}(x)=x\cdot r^1\o r^2-r^1\o x\cdot r^2+r^1\o \rho(r^2)x+\rho(r^2)x\o r^1=x\cdot r^1\o r^2+x\cdot r^2\o r^1$ using the quasitriangular form of $\D_{r}$.
\end{proof}

Dual to Theorem \ref{thm:cj}, we have
\begin{thm}
\label{thm:coquasi-transmutation}
Let $((A,\cdot_{\omega},\D),N,S)$ be a coquasitriangular
Nijenhuis Jacobi-Jordan bialgebra and let
$((B,\circ,\nabla_B),\a,\b)$ be a Nijenhuis Jacobi-Jordan
bialgebra. Suppose that $\pi:((B,\circ,\nabla_B),\a,\b)
\to
((A,\cdot_{\omega},\D),N,S)$
is a homomorphism of Nijenhuis Jacobi-Jordan bialgebras.
Let $V=B$ as a vector space and write
$\nabla_B(v)=v_{[1]}\o v_{[2]}.$
Define $\vp(v)=\pi(v_{[1]})\o v_{[2]},
\rho(x)v=-\omega\bigl(x,\pi(v_{[1]})\bigr)v_{[2]}$ and a product on $V$ by
\begin{equation*} 
u\circ_{\mathrm{tr}}v=u\circ v+\omega\bigl(\pi(u),\pi(v_{[1]})\bigr)v_{[2]}
+\omega\bigl(\pi(v),\pi(u_{[1]})\bigr)u_{[2]}.
\end{equation*}
Keep the coproduct and the Nijenhuis operators: $\nabla=\nabla_B, \a_V=\a,\b_V=\b$.
Then $(((V,\circ_{\mathrm{tr}},\nabla),$ $\vp),\a_V,\b_V)$ is a braided Nijenhuis Jacobi-Jordan bialgebra in ${}^{((A,\cdot_{\omega},\D),N,S)}\mathcal{CM}$. It is called the \textbf{coquasitriangular transmutation} of $((B,\circ,\nabla_B),\a,\b)$ with respect to $\pi$.
\end{thm}

\begin{cor}\label{cor:coquasi-transmutation} Let $((A,\cdot_{\omega},\D),N,S)$ be a coquasitriangular Nijenhuis Jacobi-Jordan bialgebra. For all $x,y \in A$, we define a new product
$\underline{\cdot}_{\omega}$ on $A$ by $x\underline{\cdot}_{\omega} y=\omega(x_{(2)},y)x_{(1)}+\omega(y,x_{(2)})x_{(1)}$. Then $(((A,\underline{\cdot}_{\omega},\D),\D),N,S)$ is a braided Nijenhuis Jacobi-Jordan bialgebra in ${}^{((A,\cdot_{\omega},\D),N,S)}\mathcal{CM}$. Here the corepresentation is
$\vp(x)=\D(x)=x_{(1)}\o x_{(2)}$, and the induced representation is $\rho(x)y=-\omega(x,y_{(1)})y_{(2)}$.
\end{cor}

\begin{proof} Dual to Corollary \ref{cor:ck}.
\end{proof}

 The quasitriangular and coquasitriangular transmutation results are dual in form. We next make this duality explicit for finite-dimensional braided bialgebras by interchanging the product and coproduct and transposing the structure maps.

\begin{lem}\label{lem:cl} If $(((V,\circ,\nabla),\rho,\vp),\a,\b)\in {}^{((A,\cdot,\D),N,S)}_{((A,\cdot,\D),N,S)}\mathcal{CM}$ is a finite-dimensional braided Nijenhuis Jacobi-Jordan bialgebra, then there is a dual braided Nijenhuis Jacobi-Jordan bialgebra $(((V^*,\nabla^*,\circ^*),\rho^*,\vp^*),\b^*,\a^*)\in {}^{((A,\cdot,\D),N,S)}_{((A,\cdot,\D),N,S)}\mathcal{CM}$. It is built on the vector space $V^*$, where $x\in A, \xi\in A^*, v\in V, v^*\in V^*$ with $\langle \rho^*(x)v^*,v\rangle=\langle v^*,\rho(x)v\rangle, \langle \vp^*(v^*), \xi\o v\rangle=\langle \xi\o v^*, \vp(v)\rangle, \langle \a^*(v^*), v\rangle=\langle v^*, \a(v)\rangle, \langle \b^*(v^*),v\rangle=\langle v^*, \b(v)\rangle$ and (co)product structure maps given by dualisation.
\end{lem}

\begin{proof} By dualising the structure maps, the Nijenhuis (co)algebra identities on $V^*$ follow from those on $V$. Under the natural pairings, the representation, corepresentation, crossed-module and (co)representation-(co)algebra identities are exactly the transposes of the corresponding identities on $V$. In particular, Eqs.~\eqref{eq:cg1} and \eqref{eq:cg2} are interchanged under duality, while Eq.~\eqref{eq:cg3} is equivalent to its dual form. The nondegeneracy of the pairings therefore gives all the required identities on $V^*$.
\end{proof}

\subsection{Factorisability case}
 After constructing the finite-dimensional dual braided bialgebra, we consider when this dual object can be identified with the original one. Factorisability supplies the required vector-space isomorphism, leading to the following self-duality result.

\begin{defi}\label{de:cmm} Let $((A, \cdot, \Delta_r),N,S)$ be a finite-dimensional quasitriangular Nijenhuis Jacobi-Jordan bialgebra. Define \(r_+, r_- : A^* \to A\) by
\begin{equation*}
\langle r_+(\xi), \eta \rangle = -\langle \xi, r_-(\eta) \rangle = \langle r, \xi \otimes \eta \rangle, \quad \forall\, \xi, \eta \in A^*.
\end{equation*}
Then $((A, \cdot, \Delta_r),N,S)$ is called {\bf factorizable} if the linear map $I = r_+ - r_- : A^* \to A$ is a linear isomorphism of vector spaces.
\end{defi}

\begin{pro}\label{ex:cm} Let $((A,\cdot,\D_{r}),N,S)$ be a finite-dimensional factorisable Nijenhuis Jacobi-Jordan bialgebra. Then the braided Nijenhuis Jacobi-Jordan bialgebra $(((A,\cdot,\underline{\D}),L),N,S)$ is self-dual under the isomorphism $I:(((A^*,\underline{\D}^*,\cdot^*),L^*),S^*,N^*)\cong (((A,\cdot,\underline{\D}),L),N,S)$.
\end{pro}

\begin{proof} Let $I(\xi)=\langle r^1,\xi\rangle r^2+\langle r^2,\xi\rangle r^1$ denote the isomorphism $I:A^*\cong A$ resulting from our factorisability assumption. We verify that $I:(((A^*,\underline{\D}^*,\cdot^*),L^*),S^*,N^*)\rightarrow (((A,\cdot,\underline{\D}),L),N,S)$ preserves the relevant structures. We first verify that $I$ is a Nijenhuis Jacobi-Jordan algebra homomorphism. For all $\xi,\eta \in A^*$, we have:
\begin{eqnarray*}
&&\hspace{-6mm}I(\xi)\cdot I(\eta)=\langle r^1,\xi\rangle \langle \bar{r}^1,\eta\rangle r^2\cdot\bar{r}^2+\langle r^1,\xi\rangle \langle \bar{r}^2,\eta\rangle r^2\cdot\bar{r}^1+\langle r^2,\xi\rangle \langle \bar{r}^1,\eta\rangle r^1\cdot\bar{r}^2+\langle r^2,\xi\rangle \langle \bar{r}^2,\eta\rangle r^1\cdot\bar{r}^1,\\
&&\hspace{-6mm}I(\xi\underline{\D}^* \eta)=\langle r^1\cdot\bar{r}^1,\xi\rangle \langle\bar{r}^2,\eta\rangle r^2+\langle r^1\cdot\bar{r}^2,\xi\rangle \langle\bar{r}^1,\eta\rangle r^2+\langle r^2\cdot\bar{r}^1,\xi\rangle \langle\bar{r}^2,\eta\rangle r^1+\langle r^2\cdot\bar{r}^2,\xi\rangle \langle\bar{r}^1,\eta\rangle r^1.
\end{eqnarray*}
Thus $I(\xi)\cdot I(\eta)=I(\xi\cdot_{A^*} \eta)$ since Eq.\eqref{eq:aeeee1} holds. Next we show $I(S^*(\xi))=N(I(\xi))$,
\begin{eqnarray*}
 I(S^*(\xi))\hspace{-3mm}&=&\hspace{-3mm}\langle r^1,S^*(\xi)\rangle r^2+\langle r^2,S^*(\xi)\rangle r^1=\langle S(r^1),\xi\rangle r^2+\langle S(r^2),\xi\rangle r^1\\
 &\stackrel{(\ref{eq:ag2})}{=}&\hspace{-3mm}\langle r^1,\xi\rangle N(r^2)+\langle r^2,\xi\rangle N(r^1)=N(I(\xi)).
\end{eqnarray*}
Similarly, we have $I(N^*(\xi))=S(I(\xi))$. Next, we verify that $I$ is a Jacobi-Jordan coalgebra map. For all $\xi\in A^*$, we have:
\begin{eqnarray*}
 \underline{\D}(I(\xi))\hspace{-3mm}&=&\hspace{-3mm}\langle r^1,\xi\rangle (r^2\cdot \bar{r}^1\o \bar{r}^2+r^2\cdot \bar{r}^2\o \bar{r}^1)+\langle r^2,\xi\rangle (r^1\cdot \bar{r}^1\o \bar{r}^2+r^1\cdot \bar{r}^2\o \bar{r}^1),\\
 (I\o I)\cdot^*(\xi)\hspace{-3mm}&=&\hspace{-3mm}\langle r^1\cdot \bar{r}^1,\xi\rangle r^2\o \bar{r}^2+\langle r^1\cdot \bar{r}^2,\xi\rangle r^2\o \bar{r}^1+\langle r^2\cdot \bar{r}^1,\xi\rangle r^1\o \bar{r}^2+\langle r^2\cdot \bar{r}^2,\xi\rangle r^1\o \bar{r}^1.
\end{eqnarray*}
Thus $I$ is a coalgebra map since Eq.\eqref{eq:aeeee1} holds. Finally, we show that $I$ is a homomorphism of representations. For all $x\in A,\xi\in A^*$, we have:
\begin{eqnarray*}
 I(L^*(x)\xi)\hspace{-3mm}&=&\hspace{-3mm}\langle\xi_1,x\rangle I(\xi_2)=\langle \xi,x\cdot r^1\rangle r^2+\langle \xi,x\cdot r^2\rangle r^1, \\
 L(x)(I(\xi))\hspace{-3mm}&=&\hspace{-3mm}x\cdot I(\xi)=\langle \xi,r^1\rangle x\cdot r^2+\langle \xi,r^2\rangle x\cdot r^1.
\end{eqnarray*}
Then $I$ is a homomorphism of representations since Eq.\eqref{eq:aeeee1} holds, which completes the proof.\end{proof}

\section{Low-dimensional classifications over \texorpdfstring{$\mathbb{C}$}{C} and braided examples}\label{sec:low-dimensional-classifications}

 We now complement the structural theory with explicit low-dimensional calculations over $\mathbb{C}$. In dimensions two and three, we start from fixed representatives of the nonzero Jacobi-Jordan algebra types classified by D.~Burde and A.~Fialowski~\cite{BF} and derive the admissible additional structures from their defining identities. For a general cocommutative linear coproduct, we solve the bialgebra compatibility equations and then impose the co-Jacobi identity to determine all admissible coproducts. We also determine the quasitriangular structures by imposing the appropriate invariance and Jacobi-Jordan Yang-Baxter conditions. We then solve the Nijenhuis identity and impose the remaining compatibility conditions to classify the corresponding Nijenhuis Jacobi-Jordan bialgebra structures. Finally, we give explicit two-dimensional braided examples. Unless otherwise indicated, all parameters lie in $\mathbb{C}$ and the families are expressed relative to the indicated bases.

\subsection{Two-dimensional Nijenhuis Jacobi-Jordan bialgebras}\label{subsec:two-dimensional}
 The two-dimensional case provides the simplest instance of this procedure and makes the successive restrictions on the coproduct and the operators explicit.
\begin{thm}\label{thm:1d} All parameters below lie in $\mathbb{C}$ and $\mathrm{i}$ denotes the imaginary unit. Up to isomorphism, there is exactly one nonzero two-dimensional Jacobi-Jordan algebra $(A,\cdot)$ over $\mathbb{C}$. With respect to a basis $\{e_1,e_2\}$, its multiplication table is given by
 \begin{tabular}{r|cc}
          $\cdot$ & $e_1$  & $e_2$  \\
          \hline
           $e_1$ & $e_2$  & $0$  \\
           $e_2$ & $0$  &  $0$ \\
        \end{tabular} .

 The two-dimensional Jacobi-Jordan bialgebra structures $(A,\cdot,\D)$ on $A$ are given by  the comultiplication $\D:A\to A\o A$ defined as
 $\left\{\begin{array}{l}
             \D(e_1)=ce_2\o e_2\\
             \D(e_2)=0 \\
            \end{array}\right. .$

Furthermore, the quasitriangular Jacobi-Jordan bialgebras $(A,\cdot,r,\D_{r})$ on $A$ are classified by the element $r=\lambda e_1\o e_2+\gamma e_2\o e_1+\kappa e_2\o e_2$, subject to $\lambda^2-\lambda\gamma+\gamma^2=0$, where the induced comultiplications $\D_{r}: A\to A\o A$ are given by
\begin{equation*}\left\{\begin{array}{l}
             \D_{r}(e_1)=(\frac{1+\sqrt{3}\mathrm{i}}{2}\gamma-\gamma)e_2\o e_2\\
             \D_{r}(e_2)=0
            \end{array}\right. ,\hspace{1mm} \hbox{or} \hspace{1mm} \left\{
                  \begin{array}{l}
                    \D_{r}(e_1)=(\frac{1-\sqrt{3}\mathrm{i}}{2}\gamma-\gamma)e_2\o e_2\\
                    \D_{r}(e_2)=0
                  \end{array}
                  \right.(\gamma\neq0).\end{equation*}\vskip-3mm
 The Nijenhuis operator $N:A\to A$ on $(A,\cdot)$ is given by
$\left\{\begin{array}{l}
             N(e_1)=ue_1+ve_2\\
             N(e_2)=ue_2 \\
            \end{array}\right..$
 Furthermore, if $c\neq0$, equipped with the above Nijenhuis operator $N$ and linear map $S:A\to A$ defined by
 $\left\{\begin{array}{l}
             S(e_1)=s_1e_1+s_2e_2\\
             S(e_2)=s_1e_2 \\
            \end{array}\right.,$
 then the triple $((A,\cdot,\Delta),N,S)$ is a Nijenhuis Jacobi-Jordan bialgebra.
\end{thm}

\begin{proof} Let $e_1,e_2$ be the fixed basis of $A$. We first determine all compatible Jacobi-Jordan bialgebra coproducts by solving the linear compatibility equations and then checking the co-Jacobi identity. Since the coproduct is cocommutative, we set\vskip-3mm
$$\left\{
\begin{aligned}
\D(e_1)&=a\,e_1\o e_1
+b(e_1\o e_2+e_2\o e_1)
+c\,e_2\o e_2\\
\D(e_2)&=d\,e_1\o e_1
+e(e_1\o e_2+e_2\o e_1)
+f\,e_2\o e_2
\end{aligned}
\right.,$$\vskip-3mm
\noindent where $a,b,c,d,e,f\in\mathbb C$.

The bialgebra compatibility condition \eqref{eq:ae1} holds if and only if the parameters satisfy the following condition
$\left\{
\begin{array}{l}
a=d=e=0\\
f=-4b
\end{array}
\right..$
 Under the above constraints, the co-Jacobi identity \eqref{eq:ac2} holds if and only if $f=0$. Thus, the comultiplication is given by
$\left\{\begin{array}{l}
             \D(e_1)=ce_2\o e_2\\
             \D(e_2)=0 \\
            \end{array}\right..$

We next determine the quasitriangular case. Set $r=\alpha\,e_1\o e_1+\lambda\,e_1\o e_2
+\gamma\,e_2\o e_1+\kappa\,e_2\o e_2$. The
JJYBe holds if and only if
$\left\{
\begin{array}{l}
\a=0\\
\lambda^2+\gamma^2-\lambda\gamma=0
\end{array}
\right.,$
and invariance condition \eqref{eq:aeeee1} holds automatically.
Thus the $\D_{r}$ is obtained as follows
\begin{enumerate}[(I)]
\item if $\lambda=\frac{1+\sqrt{3}\mathrm{i}}{2}\gamma$,
$\left\{\begin{array}{l}
             \D_{r}(e_1)=(\frac{1+\sqrt{3}\mathrm{i}}{2}\gamma-\gamma)e_2\o e_2\\
             \D_{r}(e_2)=0
            \end{array}\right., $
\item if $\lambda\neq\frac{1+\sqrt{3}\mathrm{i}}{2}\gamma$,
$\left\{\begin{array}{l}
             \D_{r}(e_1)=(\frac{1-\sqrt{3}\mathrm{i}}{2}\gamma-\gamma)e_2\o e_2\\
             \D_{r}(e_2)=0
            \end{array}\right.. $
\end{enumerate}

We now determine all Nijenhuis operators. Set
 $\left\{
\begin{aligned}
N(e_1)&=ue_1+ve_2\\
N(e_2)&=we_1+ze_2
\end{aligned}
\right..$
Then \eqref{eq:af1} holds if and only if
 $\left\{
\begin{aligned}
w=0\\
u=z
\end{aligned}
\right..$
 Consequently, the Nijenhuis operator is given by
 $\left\{
\begin{aligned}
N(e_1)&=ue_1+ve_2\\
N(e_2)&=ue_2
\end{aligned}
\right..$

Finally, set
 $\left\{
\begin{aligned}
S(e_1)&=s_1e_1+s_2e_2\\
S(e_2)&=t_1e_1+t_2e_2
\end{aligned}
\right..$
Then Eqs.\eqref{eq:af2}, \eqref{eq:af3} and \eqref{eq:af4} hold if and only if\\
 $\left\{
\begin{array}{l}
t_1^2=0\\
(s_1-u)(s_1-t_2)=0\\
c(s_1-t_2)^2=0
\end{array}
\right.\hspace{-2mm}.$
Since $c\neq 0$, otherwise, $\D=0$, thus $S$ is given by
$\left\{\begin{array}{l}
             S(e_1)=s_1e_1+s_2e_2\\
             S(e_2)=s_1e_2 \\
            \end{array}\right.\hspace{-2mm}.$
\end{proof}

\subsection{Three-dimensional Nijenhuis Jacobi-Jordan bialgebras}\label{subsec:three-dimensional}\vskip-4mm
 The two-dimensional calculation supplies a template, but in dimension three there are two nonzero underlying algebra types. We therefore classify the compatible coproducts separately for each algebra before determining the Nijenhuis operators and the remaining bialgebra compatibility data.

\begin{thm}\label{thm:a} All parameters below lie in $\mathbb{C}$ and $\mathrm{i}$ denotes the imaginary unit. Up to isomorphism, there are two nonzero three-dimensional Jacobi-Jordan algebra types. For fixed representatives with basis $\{e_1,e_2,e_3\}$, the corresponding bialgebra coproduct families are described below:
 \begin{enumerate}[(I)]
 \item \label{it:thm:a1}For Jacobi-Jordan algebra
 \begin{tabular}{r|ccc}
          $\cdot$ & $e_1$  & $e_2$ &$e_3$ \\
          \hline
           $e_1$ & $e_2$  & $0$ & $0$ \\
           $e_2$ & $0$  &  $0$  & $0$\\
           $e_3$ & $0$  &  $0$  & $0$\\
        \end{tabular} .
 The three-dimensional Jacobi-Jordan bialgebra structures $(A,\cdot,\D)$ on this algebra are given by  the following cases:
 \begin{enumerate}[(i)]
 \item \label{it:thm:aa1} The comultiplication $\D: A\to A\o A$ is given by
 \begin{equation} \label{eq:a01}
 \left\{
            \begin{array}{l}
            \D(e_1)=a_1e_2\o e_2+a_2e_2\o e_3+a_2e_3\o e_2+a_4e_3\o e_3\\
             \D(e_2)=0 \\
             \D(e_3)=0\\
            \end{array}
            \right.. 
            \end{equation}
 \item \label{it:thm:aa2} The comultiplication $\D: A\to A\o A$ is given by
  \begin{equation}\label{eq:a02}\left\{
                  \begin{array}{l}
                    \D(e_1)=a_1e_2\o e_2\\
                    \D(e_2)=0\\
                    \D(e_3)=b_1e_2\o e_2\\
                  \end{array}
                  \right. ~(b_1\neq 0).\end{equation}
  \end{enumerate}

  Furthermore, the quasitriangular Jacobi-Jordan bialgebras $(A,\cdot,r,\D_{r})$ on $A$ are classified by the element $r=r_{12} e_1\o e_2+r_{21} e_2\o e_1+r_{22} e_2\o e_2+r_{23} e_2\o e_3+r_{32} e_3\o e_2+r_{33} e_3\o e_3$, subject to $r_{12}^{2}-r_{12}r_{21}+r_{21}^{2}=0$, where the induced comultiplications $\D_{r}$ are given by
   \begin{enumerate}[(i)]\vskip-3mm
   \item \begin{equation}\label{eq:a03}\left\{\begin{array}{l}
            \D_{r}(e_1)=(\frac{1+\sqrt{3} \mathrm{i}} {2}r_{21}-r_{21})e_2\o e_2\\
             \D_{r}(e_2)=0\\
             \D_{r}(e_3)=0
            \end{array}\right.. \end{equation}
   \item \begin{equation}\label{eq:a003}\left\{\begin{array}{l}
            \D_{r}(e_1)=(\frac{1-\sqrt{3} \mathrm{i}} {2}r_{21}-r_{21})e_2\o e_2\\
             \D_{r}(e_2)=0\\
             \D_{r}(e_3)=0
            \end{array}\right.(r_{21}\neq0 ). \end{equation}
   \end{enumerate}
\item \label{it:thm:a2}For Jacobi-Jordan algebra
 \begin{tabular}{r|ccc}
          $\cdot$ & $e_1$  & $e_2$ &$e_3$ \\
          \hline
           $e_1$ & $e_2$  & $0$ & $0$ \\
           $e_2$ & $0$  &  $0$  & $0$\\
           $e_3$ & $0$  &  $0$  & $e_2$\\
        \end{tabular} .
 The three-dimensional Jacobi-Jordan bialgebra structures $(A,\cdot,\D)$ on this algebra are given by the comultiplication $\D:A\to A\o A$ defined as follow:
 \begin{equation}\label{eq:a04}\left\{ \begin{array}{l}
            \D(e_1)=a_1e_2\o e_2\\
             \D(e_2)=0 \\
             \D(e_3)=b_1e_2\o e_2\\
            \end{array}
            \right.  .\end{equation}

  Furthermore, the quasitriangular Jacobi-Jordan bialgebras $(A,\cdot,r,\D_{r})$ on $A$ are classified by the element $r=r_{12} e_1\o e_2+r_{21} e_2\o e_1+r_{22} e_2\o e_2+r_{23} e_2\o e_3+r_{32} e_3\o e_2$, subject to $r_{12}^{2}-r_{12}r_{21}+r_{21}^{2}+r_{23}^{2}-r_{23}r_{32}+r_{32}^{2}=0$, where the induced comultiplications $\D_{r}$ are given by
  \begin{enumerate}[(i)]
  \item
  \begin{equation}\label{eq:a05}\left\{\begin{array}{l}
             \D_{r}(e_1)=(\frac{r_{21}+\mathrm{i}\sqrt{3r_{21}^2+4(r_{32}^2+r_{23}^2-r_{32}r_{23})}}{2}-r_{21})e_2\o e_2\\
             \D_{r}(e_2)=0 \\
             \D_{r}(e_3)=(r_{32}-r_{23})e_2\o e_2\\
            \end{array}\right., \end{equation}
  \item
   {\small\begin{equation}\label{eq:a005}\hspace{1mm}\left\{\begin{array}{l}
             \D_{r}(e_1)=(\frac{r_{21}-\mathrm{i}\sqrt{3r_{21}^2+4(r_{32}^2+r_{23}^2-r_{32}r_{23})}}{2}-r_{21})e_2\o e_2\\
             \D_{r}(e_2)=0 \\
             \D_{r}(e_3)=(r_{32}-r_{23})e_2\o e_2\\
            \end{array}\right.(3r_{21}^2+4(r_{32}^2+r_{23}^2-r_{32}r_{23})\neq0). \end{equation}}
  \end{enumerate}
 \end{enumerate}
 \end{thm}

\begin{proof}First of all, we set
\begin{equation*}\left\{
\begin{aligned}
\D(e_1)&=
a_1 e_2\o e_2
+a_2(e_2\o e_3+e_3\o e_2)+a_3(e_1\o e_3+e_3\o e_1)+a_4 e_3\o e_3\\
&\hspace{1mm}+a_5(e_1\o e_2+e_2\o e_1)+a_6e_1\o e_1\\
\D(e_2)&=c_1e_1\o e_1+c_2(e_1\o e_2+e_2\o e_1)+c_3(e_1\o e_3+e_3\o e_1)+c_4 e_2\o e_2\\
&\hspace{1mm}+c_5(e_2\o e_3+e_3\o e_2)+c_6 e_3\o e_3\\
\D(e_3)&=b_1 e_2\o e_2+b_2(e_2\o e_3+e_3\o e_2)
+b_3 e_3\o e_3+b_4e_1\o e_1\\
&\hspace{1mm}+b_5(e_1\o e_2+e_2\o e_1)+b_6(e_1\o e_3+e_3\o e_1)
\end{aligned}
\right.\end{equation*}

For case \ref{it:thm:a1}, the compatibility identity \eqref{eq:ae1} holds if and only if
$\left\{
\begin{array}{l}
a_6=c_1=c_2=c_3=0,\\
c_6=b_4=b_5=b_6=0,\\
c_4+4a_5=0,\\
c_5+2a_3=0
\end{array}
\right..$
Under the above constraints, the co-Jacobi identity \eqref{eq:ac2} holds if and only if
%\begin{equation*}
$\left\{
\begin{array}{l}
b_2=a_3=0,\\
a_5=b_3=0,\\
b_1a_2=b_1a_4=0.
\end{array}
\right..$
%\end{equation*}
Thus if $b_1=0$, giving \ref{it:thm:a1}-\ref{it:thm:aa1}, and if $b_1\ne0$, giving \ref{it:thm:a1}-\ref{it:thm:aa2}.

 For case \ref{it:thm:a2}, the compatibility identity \eqref{eq:ae1} holds if and only if $\left\{
\begin{array}{l}
a_3=a_4=a_6=c_1=0\\
c_2=c_3=c_5=c_6=0\\
b_3=b_4=b_6=0\\
a_2+b_5=0\\
c_4+4a_5=0\\
c_4+4b_2=0
\end{array}
\right..$
Under these constraints, the co-Jacobi identity \eqref{eq:ac2} forces $c_4=b_5=0$, and hence $a_2=a_5=b_2=0$. Thus the only potentially nonzero coefficients are $a_1$ and $b_1$, giving exactly the coproduct \eqref{eq:a04}.

For the quasitriangular case, we set $r=\sum_{i,j=1}^{3}r_{ij}e_i\o e_j$.

For case \ref{it:thm:a1}, the invariance identity \eqref{eq:aeeee1} holds if and only if $\left\{
\begin{array}{l}
 r_{11}=0\\
 r_{13}+r_{31}=0
\end{array}
\right..$
Under the above constraints, the JJYBe holds if and only if
$\left\{
\begin{array}{l}
r_{13}=0\\
r_{12}^{2}+r_{21}^{2}-r_{12}r_{21}=0
\end{array}
\right..$
Thus if $r_{12}=\frac{1+\sqrt{3} \mathrm{i}} {2}r_{21}$, $\D_{r}$ is given by \eqref{eq:a03}, and if $r_{12}\neq\frac{1+\sqrt{3} \mathrm{i}} {2}r_{21}$, $\D_{r}$ is given by Eq.\eqref{eq:a003}.

For case \ref{it:thm:a2}, the invariance identity \eqref{eq:aeeee1} holds if and only if $\left\{
\begin{array}{l}
 r_{11}=r_{33}=0\\
 r_{13}+r_{31}=0
\end{array}
\right..$
Under the above constraints, the JJYBe \eqref{eq:aeee1} holds if and only if
$\left\{
\begin{array}{l}
r_{13}=0\\
r_{12}^{2}+r_{21}^{2}-r_{12}r_{21}
+r_{23}^{2}+r_{32}^{2}-r_{23}r_{32}=0
\end{array}
\right.\hspace{-2mm}.$
Thus if $r_{12}=\frac{r_{21}+\mathrm{i}\sqrt{3r_{21}^2+4(r_{32}^2+r_{23}^2-r_{32}r_{23})}}{2}$, $\D_{r}$ is given by \eqref{eq:a05}, and if $r_{12}\neq \frac{r_{21}+\mathrm{i}\sqrt{3r_{21}^2+4(r_{32}^2+r_{23}^2-r_{32}r_{23})}}{2}$, $\D_{r}$ is given by Eq.\eqref{eq:a005}.
\end{proof}

 With the three-dimensional Jacobi-Jordan bialgebra structures fixed, the next step is to solve the Nijenhuis identity on each underlying algebra. These operator families do not yet impose the compatibility with the coproduct.

 Theorems~\ref{thm:aa} and~\ref{thm:aaa} are obtained by solving the defining identities successively, as in the calculations in Theorems~\ref{thm:1d} and~\ref{thm:a}. The detailed calculations are omitted for brevity.

\begin{thm} \label{thm:aa}
Let $(A,\cdot)$ be the three-dimensional Jacobi-Jordan algebras given in Theorem \mref{thm:a}. All the Nijenhuis operators on $(A,\cdot)$ are given as follows and all parameters appearing below are complex scalars.
\begin{enumerate}[(I)]
\item \label{it:thm:b1} For case \ref{it:thm:a1} in Theorem \mref{thm:a}, the Nijenhuis operators $N:A\to A$ are given by
    \begin{enumerate}[(i)]
   \item\label{it:thm:b11} \begin{equation}\label{eq:b11}\left\{\begin{array}{l}
             N(e_1)=\lambda e_1+c_2e_2+c_3e_3\\
             N(e_2)=\lambda e_2 \\
             N(e_3)=f_1e_2+f_2e_3\\
            \end{array}\right.. \end{equation}
   \item \label{it:thm:b12}  \begin{equation}\nonumber %\label{eq:b12}
   \left\{
                  \begin{array}{l}
                    N(e_1)=\lambda e_1+ c_2e_2+c_3e_3\\
                    N(e_2)=d_1e_2+d_2e_3\\
                    N(e_3)=-\dfrac {(\lambda -d_1)^2}{d_2}e_2+(2\lambda-d_1)e_3\\
                  \end{array}
                  \right. ~(d_2\neq 0).\end{equation}
   \end{enumerate}
\item \label{it:thm:b2} For case \ref{it:thm:a2} in Theorem \mref{thm:a}, all Nijenhuis operators $N:A\to A$ are given by the following family, where $\varepsilon\in\{1,-1\}$ and $\mathrm{i}$ denotes the imaginary unit:
 \begin{equation*}%\label{eq:b2}
 \left\{\begin{aligned}
 N(e_1)&=(\lambda+a)e_1+ce_2+\varepsilon\mathrm{i}a\,e_3\\
 N(e_2)&=\lambda e_2\\
 N(e_3)&=be_1+de_2+(\lambda+\varepsilon\mathrm{i}b)e_3
 \end{aligned}\right. .\end{equation*}
    \end{enumerate}
\end{thm} 

 We now combine the two independently determined sets of data: the coproducts from Theorem~\ref{thm:a} and the Nijenhuis operators from Theorem~\ref{thm:aa}. Imposing Eqs.~\eqref{eq:af2}, \eqref{eq:af3} and \eqref{eq:af4} then determines the admissible second operators $S$.

\begin{thm}\label{thm:aaa} Let $(A,\cdot,\D)$ be one of the three-dimensional
Jacobi-Jordan bialgebras in Theorem~\ref{thm:a}, and let $N$ be one of the Nijenhuis operators in Theorem~\ref{thm:aa}. The following lists give all linear maps
$S:A\to A$ such that $((A,\cdot,\D),N,S)$ is a Nijenhuis Jacobi-Jordan bialgebra.
\begin{enumerate}[(I)]
\item (A) For the Jacobi-Jordan bialgebra structure from item \ref{it:thm:a1}-\ref{it:thm:aa1} of Theorem~\ref{thm:a} and the Nijenhuis operator from item \ref{it:thm:b1}-\ref{it:thm:b11} of Theorem~\ref{thm:aa}, if we define $N,S:A\rightarrow A$ as follows, then $((A,\cdot,\D),N,S)$ is a Nijenhuis Jacobi-Jordan bialgebra :
\begin{enumerate}[(i)]
\item If $(a_1,a_2,a_4)=(0,0,0)$, that is, the comultiplication is trivial, we omit the discussion of $S$.

\item If $(a_1,a_2,a_4)\neq(0,0,0)$, then $((A,\cdot,\D),N,S)$ is a Nijenhuis Jacobi-Jordan bialgebra when $\D:A\rightarrow A\o A$, $N,S:A\rightarrow A$ are defined as follows:
\begin{enumerate}[(1)]
\item Under the conditions $a_1\neq 0$, $s_1\neq \lambda$, 
\begin{equation*} \left\{\hspace{-2mm}
\begin{array}{l}
            \D(e_1)=a_1e_2\o e_2\\
             \D(e_2)=0 \\
             \D(e_3)=0\\
            \end{array}
            \right.\hspace{-2mm},  
            \left\{\hspace{-2mm}\begin{array}{l}
             N(e_1)=\lambda e_1+c_2e_2+c_3e_3\\
             N(e_2)=\lambda e_2 \\
             N(e_3)=f_1e_2+f_2e_3\\
            \end{array}\right.\hspace{-3mm}, 
            \left\{\hspace{-2mm}
 \begin{array}{l}
 S(e_1)=s_1e_1+s_2e_2+s_3e_3\\
 S(e_2)=s_1e_2\\
 S(e_3)=u_2e_2+u_3e_3
 \end{array}\right.\hspace{-2mm}.
            \end{equation*}
            
   \item Under the conditions $a_2\neq 0$, $f_2\neq \lambda$, 
     \begin{equation*} \left\{\hspace{-2mm}
            \begin{array}{l}
            \D(e_1)=a_1e_2\o e_2+a_2(e_2\\
             \hspace{14mm}\o e_3+e_3\o e_2)\\
             \D(e_2)=0 \\
             \D(e_3)=0\\
            \end{array}
            \right.\hspace{-2mm}, 
            \left\{\hspace{-2mm}\begin{array}{l}
             N(e_1)=\lambda e_1+c_2e_2\\
             \hspace{14mm}+c_3e_3\\
             N(e_2)=\lambda e_2 \\
             N(e_3)=f_1e_2+f_2e_3\\
            \end{array}\right.\hspace{-5mm}, 
            \left\{\hspace{-2mm}
 \begin{array}{l}
 S(e_1)=f_2e_1+s_2e_2\\
             \hspace{14mm}+s_3e_3\\
 S(e_2)=f_2e_2\\
 S(e_3)=u_2e_2+u_3e_3
 \end{array}\right.\hspace{-2mm}.
            \end{equation*}
            
\item Under the conditions $a_2\neq 0$, $s_1\neq \lambda$, 
\begin{equation*} \left\{\hspace{-2mm}
            \begin{array}{l}
            \D(e_1)=a_1e_2\o e_2+a_2(e_2\\
             \hspace{14mm}\o e_3+e_3\o e_2)\\
             \D(e_2)=0 \\
             \D(e_3)=0\\
            \end{array}
            \right.\hspace{-2mm}, 
            \left\{\hspace{-2mm}\begin{array}{l}
             N(e_1)=\lambda e_1+c_2e_2\\
             \hspace{14mm}+c_3e_3\\
             N(e_2)=\lambda e_2 \\
             N(e_3)=\lambda e_3\\
            \end{array}\right.\hspace{-3mm}, 
            \left\{\hspace{-2mm}
 \begin{array}{l}
 S(e_1)=s_1e_1+s_2e_2\\
             \hspace{14mm}+s_3e_3\\
 S(e_2)=s_1e_2\\
 S(e_3)=u_2e_2+u_3e_3
 \end{array}\right.\hspace{-2mm}.
            \end{equation*}
            
 \item Under the conditions $a_4\neq 0$, $f_2\neq \lambda$, 
\begin{equation*} \left\{\hspace{-2mm}
            \begin{array}{l}
            \D(e_1)=a_1e_2\o e_2+a_2(e_2\o e_3\\
             \hspace{7mm}+e_3\o e_2)+a_4e_3\o e_3\\
             \D(e_2)=0 \\
             \D(e_3)=0\\
            \end{array}
            \right.\hspace{-3mm}, 
            \left\{\hspace{-2mm}\begin{array}{l}
             N(e_1)=\lambda e_1+c_2e_2\\
             \hspace{14mm}+c_3e_3\\
             N(e_2)=\lambda e_2 \\
             N(e_3)=f_1e_2+f_2e_3\\
            \end{array}\right.\hspace{-3mm}, 
            \left\{\hspace{-2mm}
 \begin{array}{l}
 S(e_1)=f_2e_1+s_2e_2\\
             \hspace{14mm}+s_3e_3\\
 S(e_2)=f_2e_2\\
 S(e_3)=f_2e_3
 \end{array}\right.\hspace{-3mm}.
            \end{equation*}

\item Under the conditions $a_4\neq 0$, $s_1\neq \lambda$, 
 \begin{equation*} \left\{\hspace{-2mm}
            \begin{array}{l}
            \D(e_1)=a_1e_2\o e_2+a_2(e_2\o e_3\\
             \hspace{7mm}+e_3\o e_2)+a_4e_3\o e_3\\
             \D(e_2)=0 \\
             \D(e_3)=0\\
            \end{array}
            \right.\hspace{-3mm}, 
            \left\{\hspace{-2mm}\begin{array}{l}
             N(e_1)=\lambda e_1+c_2e_2\\
             \hspace{14mm}+c_3e_3\\
             N(e_2)=\lambda e_2 \\
             N(e_3)=\lambda e_3\\
            \end{array}\right.\hspace{-3mm}, 
            \left\{\hspace{-2mm}
 \begin{array}{l}
 S(e_1)=s_1e_1+s_2e_2\\
             \hspace{14mm}+s_3e_3\\
 S(e_2)=s_1e_2\\
 S(e_3)=s_1e_3
 \end{array}\right.\hspace{-3mm}.
            \end{equation*}

\item Under the conditions $a_2\neq 0$, 
\begin{equation*} \left\{\hspace{-2mm}
            \begin{array}{l}
            \D(e_1)=a_2(e_2\o e_3\\
             \hspace{14mm}+e_3\o e_2)\\
             \D(e_2)=0 \\
             \D(e_3)=0\\
            \end{array}
            \right. , 
            \left\{\hspace{-2mm}\begin{array}{l}
             N(e_1)=\lambda e_1+c_2e_2\\
             \hspace{14mm}+c_3e_3\\
             N(e_2)=\lambda e_2 \\
             N(e_3)=f_1e_2+\lambda e_3\\
            \end{array}\right., 
            \left\{\hspace{-2mm}
 \begin{array}{l}
 S(e_1)=\lambda e_1+s_2e_2\\
             \hspace{14mm}+s_3e_3\\
 S(e_2)=\lambda e_2\\
 S(e_3)=u_2e_2+u_3e_3
 \end{array}\right..
            \end{equation*}
            
\item Under the conditions $a_2\neq 0$, $f_2\neq \lambda$, 
\begin{equation*} \left\{\hspace{-2mm}
            \begin{array}{l}
            \D(e_1)=a_2(e_2\o e_3\\
             \hspace{14mm}+e_3\o e_2)\\
             \D(e_2)=0 \\
             \D(e_3)=0\\
            \end{array}
            \right.\hspace{-3mm}, 
            \left\{\hspace{-2mm}\begin{array}{l}
             N(e_1)=\lambda e_1+c_2e_2\\
             \hspace{14mm}+c_3e_3\\
             N(e_2)=\lambda e_2 \\
             N(e_3)=f_1e_2+f_2 e_3\\
            \end{array}\right.\hspace{-2mm}, 
            \left\{\hspace{-2mm}
 \begin{array}{l}
 S(e_1)=\lambda e_1+s_2e_2\\
             \hspace{14mm}+s_3e_3\\
 S(e_2)=f_2 e_2\\
 S(e_3)=\lambda e_3
 \end{array}\right.\hspace{-2mm}.
            \end{equation*}

\item Under the conditions $a_2\neq 0$, $t_2\neq \lambda$, 
\begin{equation*} \left\{\hspace{-2mm}
            \begin{array}{l}
            \D(e_1)=a_2(e_2\o e_3\\
             \hspace{14mm}+e_3\o e_2)\\
             \D(e_2)=0 \\
             \D(e_3)=0\\
            \end{array}
            \right.\hspace{-3mm}, 
            \left\{\hspace{-2mm}\begin{array}{l}
             N(e_1)=\lambda e_1+c_2e_2\\
             \hspace{14mm}+c_3e_3\\
             N(e_2)=\lambda e_2 \\
             N(e_3)=\lambda e_3\\
            \end{array}\right.\hspace{-2mm}, 
            \left\{\hspace{-2mm}
 \begin{array}{l}
 S(e_1)=\lambda e_1+s_2e_2\\
             \hspace{14mm}+s_3e_3\\
 S(e_2)=t_2 e_2\\
 S(e_3)=\lambda e_3
 \end{array}\right.\hspace{-2mm}.
            \end{equation*}
            
\item Under the conditions $a_2\neq 0$, $t_3\neq 0$, 
\begin{equation*} \left\{\hspace{-2mm}
            \begin{array}{l}
            \D(e_1)=a_2(e_2\o e_3\\
             \hspace{14mm}+e_3\o e_2)\\
             \D(e_2)=0 \\
             \D(e_3)=0\\
            \end{array}
            \right.\hspace{-2mm}, 
            \left\{\hspace{-2mm}\begin{array}{l}
             N(e_1)=\lambda e_1+c_2e_2\\
             \hspace{14mm}+c_3e_3\\
             N(e_2)=\lambda e_2 \\
             N(e_3)=\lambda e_3\\
            \end{array}\right.\hspace{-2mm}, 
            \left\{\hspace{-2mm}
 \begin{array}{l}
 S(e_1)=\lambda e_1+s_2e_2\\
             \hspace{14mm}+s_3e_3\\
 S(e_2)=t_2 e_2+t_3e_3\\
 S(e_3)=\lambda e_3
 \end{array}\right.\hspace{-2mm}.
            \end{equation*}
            
    \item Under the conditions $a_4\neq 0$,  
     \begin{equation*} \left\{\hspace{-2mm}
            \begin{array}{l}
            \D(e_1)=a_4e_3\o e_3\\
             \D(e_2)=0 \\
             \D(e_3)=0\\
            \end{array}
            \right.\hspace{-3mm},
            \left\{\hspace{-2mm}\begin{array}{l}
             N(e_1)=\lambda e_1+c_2e_2+c_3e_3\\
             N(e_2)=\lambda e_2 \\
             N(e_3)=f_1e_2+\lambda e_3\\
            \end{array}\right.,\hspace{1mm}
            \left\{\hspace{-2mm}
 \begin{array}{l}
 S(e_1)=\lambda e_1+s_2e_2+s_3e_3\\
 S(e_2)=t_2 e_2+t_3e_3\\
 S(e_3)=\lambda e_3
 \end{array}\right..
            \end{equation*}
            
 \item Under the conditions $a_2,a_4\neq 0$, 
  \begin{equation*} \left\{\hspace{-2mm}
            \begin{array}{l}
            \D(e_1)=a_2(e_2\o e_3+e_3\\
             \hspace{7mm}\o e_2)+a_4e_3\o e_3\\
             \D(e_2)=0 \\
             \D(e_3)=0\\
            \end{array}
            \right.\hspace{-3mm}, 
            \left\{\hspace{-2mm}\begin{array}{l}
             N(e_1)=\lambda e_1+c_2e_2\\
             \hspace{14mm}+c_3e_3\\
             N(e_2)=\lambda e_2 \\
             N(e_3)=\lambda e_3\\
            \end{array}\right.\hspace{-2mm}, 
            \left\{\hspace{-2mm}
 \begin{array}{l}
 S(e_1)=\lambda e_1+s_2e_2\\
             \hspace{14mm}+s_3e_3\\
 S(e_2)=t_2 e_2+t_3e_3\\
 S(e_3)=\lambda e_3
 \end{array}\right..
            \end{equation*}
            
 \item Under the conditions $a_2,a_4\neq 0$, $f_1\neq 0$, 
 \begin{equation*} \left\{\hspace{-2mm}
            \begin{array}{l}
            \D(e_1)=a_2(e_2\o e_3+e_3\\
             \hspace{14mm}\o e_2)+a_4e_3\o e_3\\
             \D(e_2)=0 \\
             \D(e_3)=0\\
            \end{array}
            \right.\hspace{-3mm}, 
            \left\{\hspace{-2mm}\begin{array}{l}
             N(e_1)=\lambda e_1+c_2e_2\\
             \hspace{14mm}+c_3e_3\\
             N(e_2)=\lambda e_2 \\
             N(e_3)=f_1e_2+\lambda e_3\\
            \end{array}\right.\hspace{-3mm}, 
            \left\{\hspace{-2mm}
 \begin{array}{l}
 S(e_1)=\lambda e_1+s_2e_2\\
             \hspace{14mm}+s_3e_3\\
 S(e_2)=\lambda e_2\\
 S(e_3)=\lambda e_3
 \end{array}\right.\hspace{-2mm}.
            \end{equation*}
            
 \item Under the conditions $a_2,a_4\neq 0$, $f_2\neq \lambda$, 
 \begin{equation*} \left\{\hspace{-2mm}
            \begin{array}{l}
            \D(e_1)=a_2(e_2\o e_3+e_3\\
             \hspace{14mm}\o e_2)+a_4e_3\o e_3\\
             \D(e_2)=0 \\
             \D(e_3)=0\\
            \end{array}
            \right.\hspace{-3mm}, 
            \left\{\hspace{-2mm}\begin{array}{l}
             N(e_1)=\lambda e_1+c_2e_2\\
             \hspace{14mm}+c_3e_3\\
             N(e_2)=\lambda e_2 \\
             N(e_3)=f_1e_2+f_2 e_3\\
            \end{array}\right.\hspace{-3mm}, 
            \left\{\hspace{-2mm}
 \begin{array}{l}
 S(e_1)=\lambda e_1+s_2e_2+s_3e_3\\
 S(e_2)=f_2 e_2-\frac{a_4(\lambda-f_2)}{a_2} e_3\\
 S(e_3)=\lambda e_3
 \end{array}\right.\hspace{-2mm}.
            \end{equation*}
            
  \item Under the conditions $a_2,a_4\neq 0$, $t_3\neq 0$, 
    \begin{equation*} \left\{\hspace{-2mm}
            \begin{array}{l}
            \D(e_1)=a_2(e_2\o e_3+e_3\\
             \hspace{14mm}\o e_2)+a_4e_3\o e_3\\
             \D(e_2)=0 \\
             \D(e_3)=0\\
            \end{array}
            \right.,
            \left\{\hspace{-2mm}\begin{array}{l}
             N(e_1)=\lambda e_1+c_2e_2\\
             \hspace{14mm}+c_3e_3\\
             N(e_2)=\lambda e_2 \\
             N(e_3)=\lambda e_3\\
            \end{array}\right.\hspace{-2mm},\hspace{1mm}
            \left\{\hspace{-2mm}
 \begin{array}{l}
 S(e_1)=\lambda e_1+s_2e_2\\
             \hspace{14mm}+s_3e_3\\
 S(e_2)=\lambda e_2+t_3e_3\\
 S(e_3)=(\lambda-\frac{2a_2t_3}{a_4})e_3
 \end{array}\right.\hspace{-2mm}.
            \end{equation*}
            
 \item Under the conditions $a_2,a_4\neq 0$, $f_2\neq \lambda$, 
    \begin{equation*} \left\{\hspace{-2mm}
            \begin{array}{l}
            \D(e_1)=a_2(e_2\o e_3+e_3\\
             \hspace{14mm}\o e_2)+a_4e_3\o e_3\\
             \D(e_2)=0 \\
             \D(e_3)=0\\
            \end{array}
            \right.\hspace{-2mm},
            \left\{\hspace{-2mm}\begin{array}{l}
             N(e_1)=\lambda e_1+c_2e_2\\
             \hspace{14mm}+c_3e_3\\
             N(e_2)=\lambda e_2 \\
             N(e_3)=f_1e_2+f_2e_3\\
            \end{array}\right.\hspace{-2mm}, 
            \left\{\hspace{-2mm}
 \begin{array}{l}
 S(e_1)=\lambda e_1+s_2e_2+s_3e_3\\
 S(e_2)=(2\lambda-f_2) e_2+\frac{a_4(\lambda-f_2)}{a_2}e_3\\
 S(e_3)=-\frac{2a_2(\lambda-f_2)}{a_4}e_2+(2f_2-\lambda)e_3
 \end{array}\right.\hspace{-2mm}.
            \end{equation*}
            
 \item  Under the conditions $a_2,a_4\neq 0$, $t_2\neq \lambda$, 
     \begin{equation*} \left\{\hspace{-2mm}
            \begin{array}{l}
            \D(e_1)=a_2(e_2\o e_3+e_3\\
             \hspace{14mm}\o e_2)+a_4e_3\o e_3\\
             \D(e_2)=0 \\
             \D(e_3)=0\\
            \end{array}
            \right.\hspace{-2mm},
            \left\{\hspace{-2mm}\begin{array}{l}
             N(e_1)=\lambda e_1+c_2e_2\\
             \hspace{14mm}+c_3e_3\\
             N(e_2)=\lambda e_2 \\
             N(e_3)=\lambda e_3\\
            \end{array}\right.\hspace{-2mm},\hspace{1mm}
            \left\{\hspace{-2mm}
 \begin{array}{l}
 S(e_1)=\lambda e_1+s_2e_2+s_3e_3\\
 S(e_2)=t_2 e_2+t_3e_3\\
 S(e_3)=-\frac{2a_2(t_2-\lambda)}{a_4}e_2+(\lambda-\frac{2a_2t_3}{a_4})e_3
 \end{array}\right.\hspace{-2mm}.
            \end{equation*}

  \item Under the conditions $a_1\neq 0$,  
  \begin{equation*} \left\{\hspace{-2mm}
            \begin{array}{l}
            \D(e_1)=a_1e_2\o e_2+a_2(e_2\o e_3\\
             \hspace{14mm}+e_3\o e_2)+a_4e_3\o e_3\\
             \D(e_2)=0 \\
             \D(e_3)=0\\
            \end{array}
            \right.\hspace{-2mm}, 
            \left\{\hspace{-2mm}\begin{array}{l}
             N(e_1)=\lambda e_1\\
             \hspace{6mm}+c_2e_2+c_3e_3\\
             N(e_2)=\lambda e_2 \\
             N(e_3)=\lambda e_3\\
            \end{array}\right.\hspace{-2mm}, 
            \left\{\hspace{-2mm}
 \begin{array}{l}
 S(e_1)=\lambda e_1+s_2e_2+s_3e_3\\
 S(e_2)=(\frac{-a_2+\sqrt{a_2^2-a_1a_4}}{a_1}u_2+\lambda) e_2\\
             \hspace{14mm}+\frac{-a_2+\sqrt{a_2^2-a_1a_4}}{a_1}(u_3-\lambda)e_3\\
 S(e_3)=u_2e_2+ u_3e_3
 \end{array}\right.\hspace{-2mm}.
            \end{equation*}
            
   \item Under the conditions $a_1\neq 0$, $f_2\neq \lambda$, 
     \begin{equation*} \left\{\hspace{-2mm}
            \begin{array}{l}
            \D(e_1)=a_1e_2\o e_2\\
             \D(e_2)=0 \\
             \D(e_3)=0\\
            \end{array}
            \right.,
            \left\{\hspace{-2mm}\begin{array}{l}
             N(e_1)=\lambda e_1+c_2e_2+c_3e_3\\
             N(e_2)=\lambda e_2 \\
             N(e_3)=f_2 e_3\\
            \end{array}\right.,\hspace{1mm}
            \left\{\hspace{-2mm}
 \begin{array}{l}
 S(e_1)=\lambda e_1+s_2e_2+s_3e_3\\
 S(e_2)=\lambda e_2\\
 S(e_3)=u_2e_2+ u_3e_3
 \end{array}\right..
            \end{equation*}
            
   \item Under the conditions $a_1\neq 0$, $\frac{a_1a_4-a_2^2+a_2\sqrt{a_2^2-a_1a_4}}{a_1}\neq0)$, $f_2\neq \lambda$,
   \begin{equation*} \left\{\hspace{-2mm}
            \begin{array}{l}
            \D(e_1)=a_1e_2\o e_2+a_2(e_2\o e_3+e_3\o e_2)+a_4e_3\o e_3\\
             \D(e_2)=0 \\
             \D(e_3)=0\\
            \end{array}
            \right.,
            \left\{\hspace{-2mm}\begin{array}{l}
             N(e_1)=\lambda e_1+c_2e_2+c_3e_3\\
             N(e_2)=\lambda e_2 \\
             N(e_3)=f_2 e_3\\
            \end{array}\right. ,
            \end{equation*}
            \begin{equation*}
            \left\{\hspace{-2mm}
 \begin{array}{l}
 S(e_1)=\lambda e_1+s_2e_2+s_3e_3\\
 S(e_2)=(\frac{a_2(-a_2+\sqrt{a_2^2-a_1a_4})(\lambda-f_2)}{a_1a_4-a_2^2+a_2\sqrt{a_2^2-a_1a_4}}+\lambda) e_2+\frac{a_4(-a_2+\sqrt{a_2^2-a_1a_4})(\lambda-f_2)}{a_1a_4-a_2^2+a_2\sqrt{a_2^2-a_1a_4}}e_3\\
 S(e_3)=-\frac{a_1a_2(\lambda-f_2)}{a_1a_4-a_2^2+a_2\sqrt{a_2^2-a_1a_4}}e_2+ (-\frac{a_1a_4(\lambda-f_2)}{a_1a_4-a_2^2+a_2\sqrt{a_2^2-a_1a_4}}+\lambda)e_3
 \end{array}\right..
            \end{equation*}
            
 \item Under the conditions $a_1\neq 0$, $f_1\neq 0$, 
 \begin{equation*} \left\{\hspace{-2mm}
            \begin{array}{l}
            \D(e_1)=a_1e_2\o e_2+a_2(e_2\o e_3\\
             \hspace{14mm}+e_3\o e_2)+\frac{a_2^2}{a_1}e_3\o e_3\\
             \D(e_2)=0 \\
             \D(e_3)=0\\
            \end{array}
            \right.\hspace{-2mm},
            \left\{\hspace{-2mm}\begin{array}{l}
             N(e_1)=\lambda e_1+c_2e_2\\
             \hspace{14mm}+c_3e_3\\
             N(e_2)=\lambda e_2 \\
             N(e_3)=f_1e_2+\lambda e_3\\
            \end{array}\right.\hspace{-2mm}, 
            \left\{\hspace{-2mm}
 \begin{array}{l}
 S(e_1)=\lambda e_1+s_2e_2+s_3e_3\\
 S(e_2)=(-\frac{a_2}{a_1}u_2+\lambda) e_2\\
             \hspace{14mm}-\frac{a_2}{a_1}(u_3-\lambda)e_3\\
 S(e_3)=u_2e_2+ u_3e_3
 \end{array}\right.\hspace{-2mm}.
            \end{equation*}

 \item Under the conditions $a_1,a_2\neq 0, \sqrt{a_2^2}=a_2$, $f_1\neq 0$, 
 \begin{equation*} \left\{\hspace{-2mm}
            \begin{array}{l}
            \D(e_1)=a_1e_2\o e_2+a_2(e_2\\
             \hspace{14mm}\o e_3+e_3\o e_2)\\
             \D(e_2)=0 \\
             \D(e_3)=0\\
            \end{array}
            \right.,
            \left\{\hspace{-2mm}\begin{array}{l}
             N(e_1)=\lambda e_1+c_2e_2\\
             \hspace{14mm}+c_3e_3\\
             N(e_2)=\lambda e_2 \\
             N(e_3)=f_1e_2+\lambda e_3\\
            \end{array}\right.,
            \left\{\hspace{-2mm}
 \begin{array}{l}
 S(e_1)=\lambda e_1+s_2e_2\\
             \hspace{14mm}+s_3e_3\\
 S(e_2)=\lambda e_2\\
 S(e_3)=u_2e_2+ u_3e_3
 \end{array}\right..
            \end{equation*}
            
 \item Under the conditions $a_1\neq 0$, $f_1\neq 0,f_2\neq \lambda$, 
 \begin{equation*} \left\{\hspace{-2mm}
            \begin{array}{l}
            \D(e_1)=a_1e_2\o e_2\\
             \D(e_2)=0 \\
             \D(e_3)=0\\
            \end{array}
            \right.,
            \left\{\hspace{-2mm}\begin{array}{l}
             N(e_1)=\lambda e_1+c_2e_2+c_3e_3\\
             N(e_2)=\lambda e_2 \\
             N(e_3)=f_1e_2+f_2 e_3\\
            \end{array}\right.,\hspace{1mm}
            \left\{\hspace{-2mm}
 \begin{array}{l}
 S(e_1)=\lambda e_1+s_2e_2+s_3e_3\\
 S(e_2)=\lambda e_2\\
 S(e_3)=u_2e_2+ u_3e_3
 \end{array}\right..
            \end{equation*}
            
  \item Under the conditions $a_1\neq 0, 
            a_1a_4-a_2^2+a_2\sqrt{a_2^2-a_1a_4}\neq 0$, $f_1\neq 0$, 
  \begin{equation*} \left\{\hspace{-2mm}
            \begin{array}{l}
            \D(e_1)=a_1e_2\o e_2+a_2(e_2\o e_3\\
             \hspace{14mm}+e_3\o e_2)+a_4e_3\o e_3\\
             \D(e_2)=0 \\
             \D(e_3)=0\\
            \end{array}\right.,
            \left\{\hspace{-2mm}\begin{array}{l}
             N(e_1)=\lambda e_1+c_2e_2 +c_3e_3\\
             N(e_2)=\lambda e_2 \\
             N(e_3)=f_1e_2+f_2 e_3\\
            \end{array}\right.,
            \end{equation*}
            \begin{equation*}
            \left\{\hspace{-2mm}
 \begin{array}{l}
 S(e_1)=\lambda e_1+s_2e_2+s_3e_3\\
 S(e_2)=(\frac{a_2(-a_2+\sqrt{a_2^2-a_1a_4})(\lambda-f_2)}{a_1a_4-a_2^2+a_2\sqrt{a_2^2-a_1a_4}}+\lambda) e_2+\frac{a_4(-a_2+\sqrt{a_2^2-a_1a_4})(\lambda-f_2)}{a_1a_4-a_2^2+a_2\sqrt{a_2^2-a_1a_4}}e_3\\
 S(e_3)=-\frac{a_1a_2(\lambda-f_2)}{a_1a_4-a_2^2+a_2\sqrt{a_2^2-a_1a_4}}e_2+ (-\frac{a_1a_4(\lambda-f_2)}{a_1a_4-a_2^2+a_2\sqrt{a_2^2-a_1a_4}}+\lambda)e_3
 \end{array}\right..
            \end{equation*}
            
   \item Under the conditions $a_1,a_4\neq 0$, $f_2\neq \lambda$, 
   \begin{equation*} \left\{\hspace{-2mm}
            \begin{array}{l}
            \D(e_1)=a_1e_2\o e_2\\
             \hspace{14mm}+a_4e_3\o e_3\\
             \D(e_2)=0 \\
             \D(e_3)=0\\
            \end{array}
            \right.,
            \left\{\hspace{-2mm}\begin{array}{l}
             N(e_1)=\lambda e_1+c_2e_2\\
             \hspace{14mm}+c_3e_3\\
             N(e_2)=\lambda e_2 \\
             N(e_3)=f_1e_2+f_2 e_3\\
            \end{array}\right.,
            \left\{\hspace{-2mm}
 \begin{array}{l}
 S(e_1)=\lambda e_1+s_2e_2+s_3e_3\\
 S(e_2)=\lambda e_2-\frac{\sqrt{-a_1a_4}}{a_1}(f_2-\lambda)e_3\\
 S(e_3)= f_2e_3
 \end{array}\right..
            \end{equation*}

 \item Under the conditions $a_1,a_4\neq 0$, $u_3\neq \lambda$, 
   \begin{equation*} \left\{\hspace{-2mm}
            \begin{array}{l}
            \D(e_1)=a_1e_2\o e_2\\
             \hspace{14mm}+a_4e_3\o e_3\\
             \D(e_2)=0 \\
             \D(e_3)=0\\
            \end{array}
            \right.,
            \left\{\hspace{-2mm}\begin{array}{l}
             N(e_1)=\lambda e_1+c_2e_2\\
             \hspace{14mm}+c_3e_3\\
             N(e_2)=\lambda e_2 \\
             N(e_3)=\lambda e_3\\
            \end{array}\right., 
            \left\{\hspace{-2mm}
 \begin{array}{l}
 S(e_1)=\lambda e_1+s_2e_2+s_3e_3\\
 S(e_2)=\lambda e_2-\frac{\sqrt{-a_1a_4}}{a_1}(u_3-\lambda)e_3\\
 S(e_3)= u_3e_3
 \end{array}\right..
            \end{equation*}
            
 \item Under the conditions $a_1,a_2\neq 0,a_2^2\neq a_1a_4$, $u_3\neq \lambda$, 
 \begin{equation*} \left\{\hspace{-2mm}
            \begin{array}{l}
            \D(e_1)=a_1e_2\o e_2+a_2(e_2\o e_3 +e_3\o e_2)+a_4e_3\o e_3\\
             \D(e_2)=0 \\
             \D(e_3)=0\\
            \end{array}
            \right.,
            \left\{\hspace{-2mm}\begin{array}{l}
             N(e_1)=\lambda e_1+c_2e_2 +c_3e_3\\
             N(e_2)=\lambda e_2 \\
             N(e_3)=\lambda e_3\\
            \end{array}\right.,
            \end{equation*}
            \begin{equation*}
            \left\{\hspace{-2mm}
 \begin{array}{l}
 S(e_1)=\lambda e_1+s_2e_2+s_3e_3\\
 S(e_2)=\lambda e_2-\frac{a_2+\sqrt{a_2^2-a_1a_4}}{a_1}(u_3-\lambda)e_3\\
 S(e_3)= u_3e_3
 \end{array}\right..
            \end{equation*}
            
 \item Under the conditions $a_1,a_2\neq 0,\sqrt{a_2^2}=-a_2$, $f_1\neq 0$,$u_3\neq \lambda$,
 \begin{equation*} \left\{\hspace{-2mm}
            \begin{array}{l}
            \D(e_1)=a_1e_2\o e_2+a_2(e_2\\
             \hspace{14mm}\o e_3+e_3\o e_2)\\
             \D(e_2)=0 \\
             \D(e_3)=0\\
            \end{array}
            \right.,
            \left\{\hspace{-2mm}\begin{array}{l}
             N(e_1)=\lambda e_1+c_2e_2\\
             \hspace{14mm}+c_3e_3\\
             N(e_2)=\lambda e_2 \\
             N(e_3)=f_1e_2+\lambda e_3\\
            \end{array}\right.,\hspace{1mm}
            \left\{\hspace{-2mm}
 \begin{array}{l}
 S(e_1)=\lambda e_1+s_2e_2\\
             \hspace{14mm}+s_3e_3\\
 S(e_2)=\lambda e_2\\
 S(e_3)= u_3e_3
 \end{array}\right..
            \end{equation*}
            
 \item Under the conditions $a_1,a_2\neq 0$, $u_2\neq 0$, 
  \begin{equation*} \left\{\hspace{-2mm}
            \begin{array}{l}
            \D(e_1)=a_1e_2\o e_2+a_2(e_2\o e_3+e_3\o e_2)\\
             \D(e_2)=0\\
             \D(e_3)=0\\
            \end{array}
            \right.,
            \end{equation*}
            \begin{equation*}
            \left\{\hspace{-2mm}\begin{array}{l}
             N(e_1)=\lambda e_1+c_2e_2+c_3e_3\\
             N(e_2)=\lambda e_2 \\
             N(e_3)=f_1e_2+(\lambda-\frac{a_2+\sqrt{a_2^2}}{a_1}u_2) e_3\\
            \end{array}\right.,\hspace{1mm}
            \left\{\hspace{-2mm}
 \begin{array}{l}
 S(e_1)=\lambda e_1+s_2e_2+s_3e_3\\
 S(e_2)=(\lambda-\frac{a_2+\sqrt{a_2^2}}{a_1}u_2)e_2\\
 S(e_3)= u_2e_2+\lambda e_3
 \end{array}\right. .
            \end{equation*}
            
 \item Under the conditions $a_1,a_2\neq 0$, $u_2\neq 0$, 
 \begin{equation*} \left\{\hspace{-2mm}
            \begin{array}{l}
            \D(e_1)=a_1e_2\o e_2+a_2(e_2\\
             \hspace{14mm}\o e_3+e_3\o e_2)\\
             \D(e_2)=0\\
             \D(e_3)=0\\
            \end{array}
            \right.,
            \left\{\hspace{-2mm}\begin{array}{l}
             N(e_1)=\lambda e_1+c_2e_2\\
             \hspace{14mm}+c_3e_3\\
             N(e_2)=\lambda e_2 \\
             N(e_3)=\lambda e_3\\
            \end{array}\right.,\hspace{1mm}
            \left\{\hspace{-2mm}
 \begin{array}{l}
 S(e_1)=\lambda e_1+s_2e_2+s_3e_3\\
 S(e_2)=(\lambda-\frac{a_2+\sqrt{a_2^2}}{a_1}u_2)e_2\\
 S(e_3)= u_2e_2+\lambda e_3
 \end{array}\right..
            \end{equation*}
            
   \item Under the conditions $a_1,a_4\neq 0,a_2^2\neq a_1a_4$, $u_2\neq 0$, 
   \begin{equation*} \left\{\hspace{-2mm}
            \begin{array}{l}
            \D(e_1)=a_1e_2\o e_2+a_2(e_2\o e_3\\
             \hspace{14mm}+e_3\o e_2)+a_4e_3\o e_3\\
             \D(e_2)=0\\
             \D(e_3)=0\\
            \end{array}
            \right.\hspace{-2mm},
            \left\{\hspace{-2mm}\begin{array}{l}
             N(e_1)=\lambda e_1\\
             \hspace{5mm}+c_2e_2+c_3e_3\\
             N(e_2)=\lambda e_2 \\
             N(e_3)=\lambda e_3\\
            \end{array}\right.\hspace{-2mm}, 
            \left\{\hspace{-2mm}
 \begin{array}{l}
 S(e_1)=\lambda e_1+s_2e_2+s_3e_3\\
 S(e_2)=(\lambda-\frac{a_2+\sqrt{a_2^2-a_1a_4}}{a_1}u_2)e_2\\
 S(e_3)= u_2e_2+\lambda e_3
 \end{array}\right.\hspace{-2mm}.
            \end{equation*}
            
\item Under the conditions $a_1\neq 0,a_2^2\neq a_1a_4$, $u_2\neq 0,u_3\neq \lambda$,
\begin{equation*} \left\{\hspace{-2mm}
            \begin{array}{l}
            \D(e_1)=a_1e_2\o e_2+a_2(e_2\o e_3\\
             \hspace{14mm}+e_3\o e_2)+a_4e_3\o e_3\\
             \D(e_2)=0\\
             \D(e_3)=0\\
            \end{array}
            \right.\hspace{-2mm},
            \left\{\hspace{-2mm}\begin{array}{l}
             N(e_1)=\lambda e_1\\
             \hspace{14mm}+c_2e_2\\
             \hspace{14mm}+c_3e_3\\
             N(e_2)=\lambda e_2 \\
             N(e_3)=\lambda e_3\\
            \end{array}\right.\hspace{-2mm},
            \left\{\hspace{-2mm}
 \begin{array}{l}
 S(e_1)=\lambda e_1+s_2e_2+s_3e_3\\
 S(e_2)=(\lambda-\frac{a_2+\sqrt{a_2^2-a_1a_4}}{a_1}u_2)e_2\\
             \hspace{14mm}-\frac{a_2+\sqrt{a_2^2-a_1a_4}}{a_1}(u_3-\lambda)e_3\\
 S(e_3)= u_2e_2+u_3 e_3
 \end{array}\right.\hspace{-2mm}.
            \end{equation*}
            
 \item Under the conditions $a_1,a_2,a_4\neq 0,a_2^2\neq a_1a_4$, $f_2\neq \lambda$, 
   \begin{equation*} \left\{\hspace{-2mm}
            \begin{array}{l}
            \D(e_1)=a_1e_2\o e_2+a_2(e_2\o e_3+e_3\o e_2)+a_4e_3\o e_3\\
             \D(e_2)=0\\
             \D(e_3)=0\\
            \end{array}
            \right.,
            \left\{\hspace{-2mm}\begin{array}{l}
             N(e_1)=\lambda e_1+c_2e_2+c_3e_3\\
             N(e_2)=\lambda e_2 \\
             N(e_3)=f_2 e_3\\
            \end{array}\right.,
            \end{equation*}
            \begin{equation*}
            \left\{\hspace{-2mm}
 \begin{array}{l}
 S(e_1)=\lambda e_1+s_2e_2+s_3e_3\\
 S(e_2)=(\lambda+\frac{a_2(a_2+\sqrt{a_2^2-a_1a_4})(\lambda-f_2)}{a_1a_4-a_2^2-a_2\sqrt{a_2^2-a_1a_4}})e_2+\frac{a_4(a_2+\sqrt{a_2^2-a_1a_4})(\lambda-f_2)}{a_1a_4-a_2^2-a_2\sqrt{a_2^2-a_1a_4}}e_3\\
 S(e_3)= -\frac{a_1a_2(\lambda-f_2)}{a_1a_4-a_2^2-a_2\sqrt{a_2^2-a_1a_4}}e_2+(-\frac{a_1a_4(\lambda-f_2)}{a_1a_4-a_2^2-a_2\sqrt{a_2^2-a_1a_4}}+\lambda)e_3
 \end{array}\right..
            \end{equation*}
            
 \item Under the conditions $a_1,a_2\neq 0,\sqrt{a_2^2}=-a_2$, $f_1\neq 0, u_2\neq 0,u_3\neq \lambda$,
 \begin{equation*} \left\{\hspace{-2mm}
            \begin{array}{l}
            \D(e_1)=a_1e_2\o e_2+a_2(e_2\\
             \hspace{14mm}\o e_3+e_3\o e_2)\\
             \D(e_2)=0\\
             \D(e_3)=0\\
            \end{array}
            \right.,
            \left\{\hspace{-2mm}\begin{array}{l}
             N(e_1)=\lambda e_1+c_2e_2\\
             \hspace{14mm}+c_3e_3\\
             N(e_2)=\lambda e_2 \\
             N(e_3)=f_1e_2+\lambda e_3\\
            \end{array}\right.,
            \left\{\hspace{-2mm}
 \begin{array}{l}
 S(e_1)=\lambda e_1+s_2e_2\\
             \hspace{14mm}+s_3e_3\\
 S(e_2)=\lambda e_2\\
 S(e_3)= u_2e_2+u_3e_3
 \end{array}\right..
            \end{equation*}

 \item Under the conditions $a_1,a_2,a_4\neq 0, a_2^2\neq a_1a_4$, $f_1\neq 0,f_2\neq \lambda$,
 \begin{equation*} \left\{\hspace{-2mm}
            \begin{array}{l}
            \D(e_1)=a_1e_2\o e_2+a_2(e_2\o e_3+e_3\o e_2)+a_4e_3\o e_3\\
             \D(e_2)=0\\
             \D(e_3)=0\\
            \end{array}
            \right. ,
            \left\{\hspace{-2mm}\begin{array}{l}
             N(e_1)=\lambda e_1+c_2e_2+c_3e_3\\
             N(e_2)=\lambda e_2 \\
             N(e_3)=f_1e_2+f_2 e_3\\
            \end{array}\right.,
            \end{equation*}
            \begin{equation*}
            \left\{\hspace{-2mm}
 \begin{array}{l}
 S(e_1)=\lambda e_1+s_2e_2+s_3e_3\\
 S(e_2)=(\lambda+\frac{a_2(a_2+\sqrt{a_2^2-a_1a_4})(\lambda-f_2)}{a_1a_4-a_2^2-a_2\sqrt{a_2^2-a_1a_4}})e_2+\frac{a_4(a_2+\sqrt{a_2^2-a_1a_4})(\lambda-f_2)}{a_1a_4-a_2^2-a_2\sqrt{a_2^2-a_1a_4}}e_3\\
 S(e_3)= -\frac{a_1a_2(\lambda-f_2)}{a_1a_4-a_2^2-a_2\sqrt{a_2^2-a_1a_4}}e_2+(-\frac{a_1a_4(\lambda-f_2)}{a_1a_4-a_2^2-a_2\sqrt{a_2^2-a_1a_4}}+\lambda)e_3
 \end{array}\right..
            \end{equation*}  

\item Under the conditions $u_1\neq 0$, 
 $$ \left\{\hspace{-2mm}
            \begin{array}{l}
            \D(e_1)=a_1e_2\o e_2\\
             \D(e_2)=0 \\
             \D(e_3)=0\\
            \end{array}
            \right., \hspace{1mm}
    \left\{\hspace{-2mm}\begin{array}{l}
             N(e_1)=\lambda e_1+c_2e_2\\
             \hspace{14mm}+c_3e_3\\
             N(e_2)=\lambda e_2 \\
             N(e_3)=f_1e_2+f_2 e_3\\
            \end{array}
            \right., \left\{\hspace{-2mm}
\begin{array}{l}
S(e_1)=s_1e_1+s_2e_2 -\frac{(s_1-\lambda)^2}{u_1}e_3\\
S(e_2)=\lambda e_2\\
S(e_3)=u_1e_1+u_2e_2 +(2\lambda-s_1)e_3
\end{array}
\right..$$
\end{enumerate}
\end{enumerate}

(B) For the Jacobi-Jordan bialgebra structure from item \ref{it:thm:a1}-\ref{it:thm:aa1} of Theorem~\ref{thm:a} and the Nijenhuis operator from item \ref{it:thm:b1}-\ref{it:thm:b12} of Theorem~\ref{thm:aa}, if we define $N,S:A\rightarrow A$ as follows, then $((A,\cdot,\D),N,S)$ is a Nijenhuis Jacobi-Jordan bialgebra :

\begin{enumerate}[(i)]
\item If $(a_1,a_2,a_4)=(0,0,0)$, that is, the comultiplication is trivial, we omit the discussion of $S$.
\item  If $(a_1,a_2,a_4)\neq(0,0,0)$, then $((A,\cdot,\D),N,S)$ is a Nijenhuis Jacobi-Jordan bialgebra when $\D:A\rightarrow A\o A$, $N,S:A\rightarrow A$ are defined as follows:
\begin{enumerate}[(1)]
\item Under the conditions $a_2\neq 0, d_2\neq0$, $s_1\neq \lambda$, 
\begin{equation*}\left\{\hspace{-2mm}
            \begin{array}{l}
            \D(e_1)=a_1e_2\o e_2+a_2(e_2 \o e_3+e_3\o e_2)\\
             \D(e_2)=0 \\
             \D(e_3)=0\\
            \end{array}
            \right.,
            \end{equation*}
            \begin{equation*}
\left\{\hspace{-2mm}
\begin{array}{l}
N(e_1)=\lambda e_1+c_2e_2+c_3e_3\\
N(e_2)=d_1e_2+d_2e_3\\
N(e_3)=-\frac{(\lambda-d_1)^2}{d_2}e_2
 +(2\lambda-d_1)e_3
\end{array}
\right. ,
\left\{\hspace{-2mm}
\begin{array}{l}
S(e_1)=s_1e_1+s_2e_2 +s_3e_3\\
S(e_2)=s_1e_2\\
S(e_3)=(-\frac{a_1(s_1-\lambda)}{a_2}+\frac{(d_1-\lambda)(s_1-\lambda)}{d_2})e_2+\lambda e_3
\end{array}
\right..
\end{equation*}

\item Under the conditions $a_4\neq 0, d_2\neq0$, $s_1\neq \lambda$,
    \begin{equation*}\left\{\hspace{-2mm}
            \begin{array}{l}
            \D(e_1)=\frac{a_2^2}{a_4}e_2\o e_2+a_2(e_2\o e_3\\
             \hspace{14mm}+e_3\o e_2)+a_4e_3\o e_3\\
             \D(e_2)=0 \\
             \D(e_3)=0\\
            \end{array}
            \right.\hspace{-2mm}, 
\left\{\hspace{-2mm}
\begin{array}{l}
N(e_1)=\lambda e_1+c_2e_2+c_3e_3\\
N(e_2)=(\lambda+\frac{a_2d_2}{a_4})e_2+d_2e_3\\
N(e_3)=-\frac{a_2^2d_2}{a_4^2}e_2
 +(\lambda-\frac{a_2d_2}{a_4})e_3
\end{array}
\right.\hspace{-2mm},
\left\{\hspace{-2mm}
\begin{array}{l}
S(e_1)=s_1e_1\\
             \hspace{7mm}+s_2e_2+s_3e_3\\
S(e_2)=s_1e_2\\
S(e_3)=s_1 e_3
\end{array}
\right.\hspace{-2mm}.
\end{equation*}

\item Under the conditions $a_4\neq 0$, $d_2\neq0$, \begin{equation*}\left\{\hspace{-2mm}
            \begin{array}{l}
            \D(e_1)=a_4e_3\o e_3\\
             \D(e_2)=0 \\
             \D(e_3)=0\\
            \end{array}
            \right.\hspace{-2mm},
\left\{\hspace{-2mm}
\begin{array}{l}
N(e_1)=\lambda e_1+c_2e_2+c_3e_3\\
N(e_2)=d_1e_2+d_2e_3\\
N(e_3)=-\frac{(\lambda-d_1)^2}{d_2}e_2
 +(2\lambda-d_1)e_3
\end{array}
\right.\hspace{-2mm},
\left\{\hspace{-2mm}
\begin{array}{l}
S(e_1)=\lambda e_1+s_2e_2+s_3e_3\\
S(e_2)=t_2e_2+t_3e_3\\
S(e_3)=\lambda e_3
\end{array}
\right.\hspace{-2mm}.
\end{equation*}

\item Under the conditions $a_2\neq 0$, $d_2\neq0$, \begin{equation*}\left\{\hspace{-2mm}
            \begin{array}{l}
            \D(e_1)=a_2(e_2\o e_3+e_3\\
             \hspace{14mm}\o e_2)+a_4e_3\o e_3\\
             \D(e_2)=0 \\
             \D(e_3)=0\\
            \end{array}
            \right.,
\left\{\hspace{-2mm}
\begin{array}{l}
N(e_1)=\lambda e_1+c_2e_2\\
             \hspace{14mm}+c_3e_3\\
N(e_2)=\lambda e_2+d_2e_3\\
N(e_3)=\lambda e_3
\end{array}
\right.,
\left\{\hspace{-2mm}
\begin{array}{l}
S(e_1)=\lambda e_1+s_2e_2\\
             \hspace{14mm}+s_3e_3\\
S(e_2)=t_2e_2+t_3e_3\\
S(e_3)=\lambda e_3
\end{array}
\right..
\end{equation*}

\item Under the conditions $a_2\neq 0$, $d_2\neq0,d_1\neq \lambda$, \begin{equation*}\left\{\hspace{-2mm}
            \begin{array}{l}
            \D(e_1)=a_2(e_2\o e_3+e_3\\
             \hspace{14mm}\o e_2)+a_4e_3\o e_3\\
             \D(e_2)=0 \\
             \D(e_3)=0\\
            \end{array}
            \right.\hspace{-2mm},
\left\{\hspace{-2mm}
\begin{array}{l}
N(e_1)=\lambda e_1+c_2e_2+c_3e_3\\
N(e_2)=d_1 e_2+d_2e_3\\
N(e_3)=-\frac{(\lambda-d_1)^2}{d_2}e_2
 +(2\lambda-d_1)e_3
\end{array}
\right.\hspace{-2mm},  
\left\{\hspace{-2mm}
\begin{array}{l}
S(e_1)=\lambda e_1+s_2e_2\\
             \hspace{14mm}+s_3e_3\\
S(e_2)=\lambda e_2\\
S(e_3)=\lambda e_3
\end{array}
\right.\hspace{-2mm}.
\end{equation*}

\item Under the conditions $a_2,a_4\neq 0, d_2\neq0$, $u_3\neq \lambda$, \begin{equation*}\left\{\hspace{-2mm}
            \begin{array}{l}
            \D(e_1)=a_2(e_2\o e_3+e_3\\
             \hspace{14mm}\o e_2)+a_4e_3\o e_3\\
             \D(e_2)=0 \\
             \D(e_3)=0\\
            \end{array}
            \right.\hspace{-2mm},
\left\{\hspace{-2mm}
\begin{array}{l}
N(e_1)=\lambda e_1+c_2e_2+c_3e_3\\
N(e_2)=(\lambda+2\frac{a_2d_2}{a_4})e_2+d_2e_3\\
N(e_3)=-\frac{4a_2^2d_2}{a_4^2}e_2
 +(\lambda-2\frac{a_2d_2}{a_4})e_3
\end{array}
\right.\hspace{-2mm},
\left\{\hspace{-2mm}
\begin{array}{l}
S(e_1)=\lambda e_1+s_2e_2\\
             \hspace{14mm}+s_3e_3\\
S(e_2)=\lambda e_2+\frac{a_4(\lambda-u_3)}{2a_2}e_3\\
S(e_3)=u_3 e_3
\end{array}
\right.\hspace{-2mm}.
\end{equation*}

\item Under the conditions $a_2,a_4\neq 0, d_2\neq0$, $u_2\neq 0$,  \begin{equation*}\left\{\hspace{-2mm}
            \begin{array}{l}
            \D(e_1)=a_2(e_2\o e_3+e_3\o e_2)+a_4e_3\o e_3\\
             \D(e_2)=0 \\
             \D(e_3)=0\\
            \end{array}
            \right.,
            \end{equation*}
            \begin{equation*}
\left\{\hspace{-2mm}
\begin{array}{l}
N(e_1)=\lambda e_1+c_2e_2+c_3e_3\\
N(e_2)=(\lambda+2\frac{a_2d_2}{a_4})e_2+d_2e_3\\
N(e_3)=-\frac{4a_2^2d_2}{a_4^2}e_2
 +(\lambda-2\frac{a_2d_2}{a_4})e_3
\end{array}
\right. ,
\left\{\hspace{-2mm}
\begin{array}{l}
S(e_1)=\lambda e_1+s_2e_2+s_3e_3\\
S(e_2)=(\lambda-\frac{a_4u_2}{2a_2}) e_2+\frac{a_4(\lambda-u_3)}{2a_2}e_3\\
S(e_3)=u_2e_2+u_3 e_3
\end{array}
\right. .
\end{equation*}

\item Under the conditions $a_1\neq 0$, $d_2\neq 0$, \begin{equation*}\left\{\hspace{-2mm}
            \begin{array}{l}
            \D(e_1)=a_1e_2\o e_2+a_2(e_2\o e_3+e_3\o e_2)+\frac{a_2^2}{a_1}e_3\o e_3\\
             \D(e_2)=0 \\
             \D(e_3)=0\\
            \end{array}
            \right. ,
            \end{equation*}
            \begin{equation*}
\left\{\hspace{-2mm}
\begin{array}{l}
N(e_1)=\lambda e_1+c_2e_2+c_3e_3\\
N(e_2)=d_1e_2+d_2e_3\\
N(e_3)=-\frac{(\lambda-d_1)^2}{d_2}e_2
 +(2\lambda-d_1)e_3
\end{array}
\right.,
\left\{\hspace{-2mm}
\begin{array}{l}
S(e_1)=\lambda e_1+s_2e_2+s_3e_3\\
S(e_2)=(\lambda-\frac{a_2u_2}{a_1}) e_2+\frac{a_2(\lambda-u_3)}{a_1}e_3\\
S(e_3)=u_2e_2+u_3 e_3
\end{array}
\right..
\end{equation*}

\item Under the conditions $a_1\neq 0,
            a_1a_4-a_2^2+a_2\sqrt{a_2^2-a_1a_4}\neq 0$, $d_2\neq0$, \begin{equation*}\left\{\hspace{-2mm}
            \begin{array}{l}
            \D(e_1)=a_1e_2\o e_2+a_2(e_2\o e_3\\
            \hspace{14mm}+e_3\o e_2)+a_4e_3\o e_3\\
             \D(e_2)=0 \\
             \D(e_3)=0\\
            \end{array}
            \right.\hspace{-2mm}, 
\left\{\hspace{-2mm}
\begin{array}{l}
N(e_1)=\lambda e_1+c_2e_2+c_3e_3\\
N(e_2)=(\lambda+\frac{a_1d_2}{a_2-\sqrt{a_2^2-a_1a_4}})e_2+d_2e_3\\
N(e_3)=-\frac{d_2a_1^2}{(a_2-\sqrt{a_2^2-a_1a_4})^2}e_2
 +(\lambda-\frac{a_1d_2}{a_2-\sqrt{a_2^2-a_1a_4}})e_3
\end{array}
\right.\hspace{-2mm},
\end{equation*}
\begin{equation*}
\left\{\hspace{-2mm}
\begin{array}{l}
S(e_1)=\lambda e_1+s_2e_2+s_3e_3\\
S(e_2)=(\lambda+\frac{-a_2+\sqrt{a_2^2-a_1a_4}}{a_1}u_2) e_2+\frac{-a_2+\sqrt{a_2^2-a_1a_4}}{a_1}(u_3-\lambda)e_3\\
S(e_3)=u_2e_2+u_3 e_3
\end{array}
\right..
\end{equation*}

\item Under the conditions $a_1\neq 0$, $d_2\neq0,a_1d_2\sqrt{a_2^2-a_1a_4}-(a_1a_4-a_2^2+a_2\sqrt{a_2^2-a_1a_4})(d_1-\lambda)\neq 0$, \begin{equation*}\left\{\hspace{-2mm}
            \begin{array}{l}
            \D(e_1)=a_1e_2\o e_2+a_2(e_2\o e_3\\
            \hspace{14mm}+e_3\o e_2)+a_4e_3\o e_3\\
             \D(e_2)=0 \\
             \D(e_3)=0\\
            \end{array}
            \right.\hspace{-2mm},
\left\{\hspace{-2mm}
\begin{array}{l}
N(e_1)=\lambda e_1+c_2e_2+c_3e_3\\
N(e_2)=d_1e_2+d_2e_3\\
N(e_3)=-\frac{(\lambda-d_1)^2}{d_2}e_2
 +(2\lambda-d_1)e_3
\end{array}
\right.\hspace{-2mm}, 
\left\{\hspace{-2mm}
\begin{array}{l}
S(e_1)=\lambda e_1\\
            \hspace{6mm}+s_2e_2+s_3e_3\\
S(e_2)=\lambda e_2\\
S(e_3)=\lambda e_3
\end{array}
\right.\hspace{-2mm}.
\end{equation*}

 \item Under the conditions $a_1\neq 0,
            a_1a_4-a_2^2\neq 0,a_2+\sqrt{a_2^2-a_1a_4}\neq 0$, $d_2\neq0$, $u_3\neq \lambda$, \begin{equation*}\left\{\hspace{-2mm}
            \begin{array}{l}
            \D(e_1)=a_1e_2\o e_2+a_2(e_2\o e_3+e_3\o e_2)+a_4e_3\o e_3\\
             \D(e_2)=0 \\
             \D(e_3)=0\\
            \end{array}
            \right.,
            \end{equation*}
            \begin{equation*}
\left\{\hspace{-2mm}
\begin{array}{l}
N(e_1)=\lambda e_1+c_2e_2+c_3e_3\\
N(e_2)=(\lambda+\frac{a_1d_2}{a_2+\sqrt{a_2^2-a_1a_4}})e_2+d_2e_3\\
N(e_3)=-\frac{d_2a_1^2}{(a_2+\sqrt{a_2^2-a_1a_4})^2}e_2
 +(\lambda-\frac{a_1d_2}{a_2+\sqrt{a_2^2-a_1a_4}})e_3
\end{array}
\right.\hspace{-2mm}, 
\left\{\hspace{-2mm}
\begin{array}{l}
S(e_1)=\lambda e_1+s_2e_2+s_3e_3\\
S(e_2)=\lambda e_2+\frac{-a_2-\sqrt{a_2^2-a_1a_4}}{a_1}(u_3-\lambda)e_3\\
S(e_3)=u_3 e_3
\end{array}
\right.\hspace{-2mm}. 
\end{equation*}

\item Under the conditions $a_1\neq 0,
            a_1a_4-a_2^2\neq 0,a_2+\sqrt{a_2^2-a_1a_4}\neq 0$, $d_2\neq0, u_2\neq 0$, \begin{equation*}\left\{\hspace{-2mm}
            \begin{array}{l}
            \D(e_1)=a_1e_2\o e_2+a_2(e_2\o e_3+e_3\o e_2) +a_4e_3\o e_3\\
             \D(e_2)=0 \\
             \D(e_3)=0\\
            \end{array}
            \right. ,
            \end{equation*}
            \begin{equation*}
\left\{\hspace{-2mm}
\begin{array}{l}
N(e_1)=\lambda e_1+c_2e_2+c_3e_3\\
N(e_2)=(\lambda+\frac{a_1d_2}{a_2+\sqrt{a_2^2-a_1a_4}})e_2+d_2e_3\\
N(e_3)=-\frac{d_2a_1^2}{(a_2+\sqrt{a_2^2-a_1a_4})^2}e_2
 +(\lambda-\frac{a_1d_2}{a_2+\sqrt{a_2^2-a_1a_4}})e_3
\end{array}
\right., 
\left\{\hspace{-2mm}
\begin{array}{l}
S(e_1)=\lambda e_1+s_2e_2+s_3e_3\\
S(e_2)=(\lambda+\frac{-a_2-\sqrt{a_2^2-a_1a_4}}{a_1}u_2) e_2\\
S(e_3)=u_2e_2+\lambda e_3
\end{array}
\right..
\end{equation*}

\item Under the conditions $a_1\neq 0,
            a_1a_4-a_2^2\neq 0,a_2+\sqrt{a_2^2-a_1a_4}\neq 0, d_2\neq0$, $u_2\neq 0, u_3\neq \lambda$, 
            \begin{equation*}\left\{\hspace{-2mm}
            \begin{array}{l}
            \D(e_1)=a_1e_2\o e_2+a_2(e_2\o e_3+e_3\o e_2) +a_4e_3\o e_3\\
             \D(e_2)=0 \\
             \D(e_3)=0\\
            \end{array}
            \right.,
            \end{equation*}
            \begin{equation*}
\left\{\hspace{-2mm}
\begin{array}{l}
N(e_1)=\lambda e_1+c_2e_2+c_3e_3\\
N(e_2)=(\lambda+\frac{a_1d_2}{a_2+\sqrt{a_2^2-a_1a_4}})e_2+d_2e_3\\
N(e_3)=-\frac{d_2a_1^2}{(a_2+\sqrt{a_2^2-a_1a_4})^2}e_2
 +(\lambda-\frac{a_1d_2}{a_2+\sqrt{a_2^2-a_1a_4}})e_3
\end{array}
\right.,
\end{equation*}
\begin{equation*}
\left\{\hspace{-2mm}
\begin{array}{l}
S(e_1)=\lambda e_1+s_2e_2+s_3e_3\\
S(e_2)=(\lambda+\frac{-a_2-\sqrt{a_2^2-a_1a_4}}{a_1}u_2) e_2+\frac{-a_2-\sqrt{a_2^2-a_1a_4}}{a_1}(u_3-\lambda)e_3\\
S(e_3)=u_2e_2+u_3 e_3
\end{array}
\right..
\end{equation*}

\item Under the conditions $d_2\neq 0$, $u_1\neq0$, 
 $$ \left\{\hspace{-2mm}
            \begin{array}{l}
            \D(e_1)=a_1e_2\o e_2\\
             \D(e_2)=0 \\
             \D(e_3)=0\\
            \end{array}
            \right.,
            \hspace{1mm}
            \left\{\hspace{-2mm}
                  \begin{array}{l}
                    N(e_1)=\lambda e_1+ c_2e_2+c_3e_3\\
                    N(e_2)=d_1e_2+d_2e_3\\
                    N(e_3)=-\dfrac {(\lambda -d_1)^2}{d_2}e_2+(2\lambda-d_1)e_3\\
                  \end{array}
                  \right. \left\{\hspace{-2mm}
\begin{array}{l}
S(e_1)=
s_1e_1+s_2e_2\\
            \hspace{14mm}-\frac{(s_1-\lambda)^2}{u_1}e_3\\
S(e_2)=\lambda e_2\\
S(e_3)=
u_1e_1+u_2e_2\\
            \hspace{14mm}+(2\lambda-s_1)e_3
\end{array}
\right. .$$
\end{enumerate}
\end{enumerate}

(C) For the Jacobi-Jordan bialgebra structure from item \ref{it:thm:a1}-\ref{it:thm:aa2} of Theorem~\ref{thm:a} and the Nijenhuis operator from item \ref{it:thm:b1}-\ref{it:thm:b11} of Theorem~\ref{thm:aa}, if we define $N,S:A\rightarrow A$ as follows, then $((A,\cdot,\D),N,S)$ is a Nijenhuis Jacobi-Jordan bialgebra :
\begin{enumerate}[(i)]
\item We define $\D$ by Eq.\eqref{eq:a02} and let $N$ be the operator defined by Eq. \eqref{eq:b11}.
   For this fixed $N$, the corresponding $S$ takes the following forms:
   \begin{enumerate} [(1)]
   \item $$\left\{\hspace{-2mm}
\begin{array}{l}
S(e_1)=\lambda e_1+s_2e_2+s_3 e_3\\
S(e_2)=\lambda e_2\\
S(e_3)=u_2e_2+\lambda e_3
\end{array}
\right..$$
   \item Under the conditions $u_1\neq0$, 
   $$\left\{\hspace{-2mm}
\begin{array}{l}
S(e_1)=s_1e_1+s_2e_2-\frac{(s_1-\lambda)^2}{u_1} e_3\\
S(e_2)=\lambda e_2\\
S(e_3)=u_1e_1+u_2e_2+(2\lambda-s_1) e_3
\end{array}
\right..$$
   \end{enumerate}
   \item We define $\D$  by Eq.\eqref{eq:a02}, $N$ by
    $$\left\{\hspace{-2mm}
\begin{array}{l}
N(e_1)=\lambda e_1+c_2e_2\\
N(e_2)=\lambda e_2\\
N(e_3)=f_1e_2+\lambda e_3
\end{array}
\right.$$
    and define $S$ as follows:
\begin{enumerate}[(1)]
\item $$\left\{\hspace{-2mm}
\begin{array}{l}
S(e_1)=s_1e_1+s_2e_2+s_3 e_3\\
S(e_2)=s_1e_2\\
S(e_3)=u_2e_2+s_1e_3
\end{array}
\right.$$
\item  Under the conditions $\lambda\neq t_2,b_1\neq 0$, 
$$\left\{\hspace{-2mm}
\begin{array}{l}
S(e_1)=\lambda e_1+s_2e_2-\frac{a_1(\lambda-t_2)}{b_1} e_3\\
S(e_2)=t_2e_2\\
S(e_3)=u_2e_2+t_2e_3
\end{array}
\right..$$
\item  Under the conditions $\lambda\neq t_2,u_1\neq 0$,
 $$ \hspace{3cm}\left\{\hspace{-2mm}
\begin{array}{l}
S(e_1)=(\lambda+\frac{a_1u_1}{b_1}) e_1+s_2e_2-\frac{a_1}{b_1}(\lambda-t_2+\frac{a_1u_1}{b_1}) e_3\\
S(e_2)=t_2e_2\\
S(e_3)=u_1e_1+u_2e_2+(t_2-\frac{a_1u_1}{b_1})e_3
\end{array}
\right..$$
\end{enumerate}
   \end{enumerate}

\item For the Jacobi-Jordan bialgebra structure from item \ref{it:thm:a2} of Theorem~\ref{thm:a} and the Nijenhuis operator from item \ref{it:thm:b2} of Theorem~\ref{thm:aa}, if we define $N,S:A\rightarrow A$ as follows, then $((A,\cdot,\D),N,S)$ is a Nijenhuis Jacobi-Jordan bialgebra :
\begin{enumerate}[(i)]
\item If $(a_1,b_1)=(0,0)$, that is, the comultiplication is trivial, we omit the discussion of $S$.
\item If $(a_1,b_1)\neq(0,0)$, then $((A,\cdot,\D),N,S)$ is a Nijenhuis Jacobi-Jordan bialgebra when $\D:A\rightarrow A\o A$, $N,S:A\rightarrow A$ are defined as follows, where $\varepsilon\in\{1,-1\}$ and $\mathrm{i}$ denotes the imaginary unit:
   \begin{enumerate}[(1)]
   \item \begin{equation*}
   \left\{\hspace{-2mm}
\begin{array}{l}
            \D(e_1)=a_1e_2\o e_2\\
             \D(e_2)=0 \\
             \D(e_3)=b_1e_2\o e_2\\
            \end{array}
            \right., ~~~
\left\{\hspace{-2mm}\begin{array}{l}
 N(e_1)=(\lambda+a)e_1+ce_2+\varepsilon\mathrm{i}a\,e_3\\
 N(e_2)=\lambda e_2\\
 N(e_3)=be_1+de_2+(\lambda+\varepsilon\mathrm{i}b)e_3
 \end{array}
 \right., ~~
 \left\{\hspace{-2mm}\begin{array}{l}
S(e_1)=\lambda e_1+s_2e_2\\
S(e_2)=\lambda e_2\\
S(e_3)=u_2e_2+\lambda e_3
\end{array}
\right..
   \end{equation*}
   \item  Under the conditions $u_1\neq 0$,
  \begin{equation*}
   \left\{\hspace{-2mm} \begin{array}{l}
            \D(e_1)=a_1e_2\o e_2\\
             \D(e_2)=0 \\
             \D(e_3)=b_1e_2\o e_2\\
            \end{array}
            \right., ~~~
\left\{\hspace{-2mm}\begin{array}{l}
 N(e_1)=\lambda e_1+ce_2\\
 N(e_2)=\lambda e_2\\
 N(e_3)=de_2+\lambda e_3
 \end{array}
 \right.,~~
 \left\{\hspace{-2mm}\begin{array}{l}
S(e_1)=\lambda e_1+s_2e_2\\
S(e_2)=\lambda e_2\\
S(e_3)=u_1e_1+u_2e_2+\lambda e_3
\end{array}
\right. .
\end{equation*}

\item   Under the conditions $b\neq 0, u_3\neq \lambda$, 
  \begin{equation*}
   \left\{\hspace{-2mm} \begin{array}{l}
            \D(e_1)=a_1e_2\o e_2\\
             \D(e_2)=0 \\
             \D(e_3)=\frac{a_1(\lambda+\varepsilon\mathrm{i}b-u_3)}{b}e_2\o e_2\\
            \end{array}
            \right.\hspace{-2mm}, 
\left\{\hspace{-2mm}\begin{array}{l}
 N(e_1)=(u_3-\varepsilon\mathrm{i}b)e_1+ce_2\\
            \hspace{14mm}+(b+\varepsilon\mathrm{i}(u_3-\lambda))e_3\\
 N(e_2)=\lambda e_2\\
 N(e_3)=be_1+de_2+(\lambda+\varepsilon\mathrm{i}b)e_3
 \end{array}
 \right.\hspace{-2mm} , 
 \left\{\hspace{-2mm}\begin{array}{l}
S(e_1)=\lambda e_1+s_2e_2\\
S(e_2)=\lambda e_2\\
S(e_3)=\frac{(\lambda+\varepsilon\mathrm{i}b-u_3)(\lambda-u_3)}{b}e_1\\
            \hspace{14mm}+u_2e_2+u_3e_3
\end{array}
\right.\hspace{-2mm}.
\end{equation*}

\item Under the conditions $a_1\neq 0, s_3\neq 0$, 
 \begin{equation*}
   \left\{\hspace{-2mm} \begin{array}{l}
            \D(e_1)=a_1e_2\o e_2\\
             \D(e_2)=0 \\
             \D(e_3)=0\\
            \end{array}
            \right. , ~~~
\left\{\hspace{-2mm}\begin{array}{l}
 N(e_1)=\lambda e_1+ce_2\\
 N(e_2)=\lambda e_2\\
 N(e_3)=be_1+de_2+(\lambda+\varepsilon\mathrm{i}b)e_3
 \end{array}
 \right., 
 \left\{\hspace{-2mm}\begin{array}{l}
S(e_1)=\lambda e_1+s_2e_2+s_3e_3\\
S(e_2)=\lambda e_2\\
S(e_3)=u_2e_2+(\lambda+\varepsilon\mathrm{i}b)e_3
\end{array}
\right. .
\end{equation*}

\item Under the conditions $b_1\neq 0, s_3\neq 0$,
 \begin{equation*}
   \left\{\hspace{-2mm} \begin{array}{l}
            \D(e_1)=a_1e_2\o e_2\\
             \D(e_2)=0 \\
             \D(e_3)=b_1e_2\o e_2\\
            \end{array}
            \right. , ~~~
\left\{\hspace{-2mm}\begin{array}{l}
 N(e_1)=\lambda e_1+ce_2\\
 N(e_2)=\lambda e_2\\
 N(e_3)=de_2+\lambda e_3
 \end{array}
 \right.,~~
 \left\{\hspace{-2mm}\begin{array}{l}
S(e_1)=\lambda e_1+s_2e_2+s_3e_3\\
S(e_2)=\lambda e_2\\
S(e_3)=u_2e_2+\lambda e_3
\end{array}
\right. .
\end{equation*}

\item Under the conditions $b_1\neq 0, a\neq 0$,
 \begin{equation*}
   \left\{\hspace{-2mm} \begin{array}{l}
            \D(e_1)=0\\
             \D(e_2)=0 \\
             \D(e_3)=b_1e_2\o e_2\\
            \end{array}
            \right.\hspace{-2mm}, ~~~
\left\{\hspace{-2mm}\begin{array}{l}
 N(e_1)=(\lambda+a)e_1+ce_2+\varepsilon\mathrm{i}a\,e_3\\
 N(e_2)=\lambda e_2\\
 N(e_3)=de_2+\lambda e_3
 \end{array}
 \right.\hspace{-2mm}, 
 \left\{\hspace{-2mm}\begin{array}{l}
S(e_1)=(\lambda+a)e_1+s_2e_2\\
S(e_2)=\lambda e_2\\
S(e_3)=u_1e_1+u_2e_2+\lambda e_3
\end{array}
\right.\hspace{-2mm}.
\end{equation*}

\item  Under the conditions $b\neq 0$,
\begin{equation*}
   \left\{\hspace{-2mm} \begin{array}{l}
            \D(e_1)=a_1e_2\o e_2\\
             \D(e_2)=0 \\
             \D(e_3)=b_1e_2\o e_2\\
            \end{array}
            \right., ~~~
\left\{\hspace{-2mm}\begin{array}{l}
 N(e_1)=(\lambda-\varepsilon\mathrm{i}b)e_1\\
            \hspace{14mm}+ce_2+b e_3\\
 N(e_2)=\lambda e_2\\
 N(e_3)=be_1+de_2\\
            \hspace{14mm}+(\lambda+\varepsilon\mathrm{i}b)e_3
 \end{array}
 \right.,
 \left\{\hspace{-2mm}\begin{array}{l}
S(e_1)=(\lambda-\varepsilon\mathrm{i}b)e_1\\
            \hspace{14mm}+s_2e_2+be_3\\
S(e_2)=\lambda e_2\\
S(e_3)=be_1+u_2e_2\\
            \hspace{14mm}+(\lambda+\varepsilon\mathrm{i}b)e_3
\end{array}
\right..
\end{equation*}

\item Under the conditions $a\neq 0, b\neq 0, a\neq -\varepsilon\mathrm{i}b$,
\begin{equation*}
   \left\{\hspace{-2mm} \begin{array}{l}
            \D(e_1)=a_1e_2\o e_2\\
             \D(e_2)=0 \\
             \D(e_3)=-\frac{a_1a}{b}e_2\o e_2\\
            \end{array}
            \right.,
\left\{\hspace{-2mm}\begin{array}{l}
 N(e_1)=(\lambda+a)e_1\\
            \hspace{14mm}+ce_2+\varepsilon\mathrm{i}a\,e_3\\
 N(e_2)=\lambda e_2\\
 N(e_3)=be_1+de_2\\
            \hspace{14mm}+(\lambda+\varepsilon\mathrm{i}b)e_3
 \end{array}
 \right.,
 \left\{\hspace{-2mm}\begin{array}{l}
S(e_1)=(\lambda+a)e_1\\
            \hspace{14mm}+s_2e_2+be_3\\
S(e_2)=\lambda e_2\\
S(e_3)=\varepsilon\mathrm{i}ae_1+u_2e_2\\
            \hspace{14mm}+(\lambda+\varepsilon\mathrm{i}b)e_3
\end{array}
\right..
\end{equation*}

\item Under the conditions $a\neq 0,b\neq \varepsilon\mathrm{i}a$,
    \begin{equation*}
   \left\{\hspace{-2mm} \begin{array}{l}
            \D(e_1)=a_1e_2\o e_2\\
             \D(e_2)=0 \\
             \D(e_3)=b_1e_2\o e_2\\
            \end{array}
            \right., ~~~
\left\{\hspace{-2mm}\begin{array}{l}
 N(e_1)=(\lambda+a)e_1\\
            \hspace{14mm}+ce_2+\varepsilon\mathrm{i}a\,e_3\\
 N(e_2)=\lambda e_2\\
 N(e_3)=be_1+de_2\\
            \hspace{14mm}+(\lambda+\varepsilon\mathrm{i}b)e_3
 \end{array}
 \right.,
 \left\{\hspace{-2mm}\begin{array}{l}
S(e_1)=(\lambda+a)e_1\\
            \hspace{14mm}+s_2e_2+\varepsilon\mathrm{i}ae_3\\
S(e_2)=\lambda e_2\\
S(e_3)=\varepsilon\mathrm{i}ae_1+u_2e_2\\
            \hspace{14mm}+(\lambda-a)e_3
\end{array}
\right. .
\end{equation*}

\item Under the conditions $s_3\neq0,a+\varepsilon\mathrm{i}s_3\neq 0$,
    \begin{equation*}
   \left\{\hspace{-2mm} \begin{array}{l}
            \D(e_1)=a_1e_2\o e_2\\
             \D(e_2)=0 \\
             \D(e_3)=b_1e_2\o e_2\\
            \end{array}
            \right., ~~~
\left\{\hspace{-2mm}\begin{array}{l}
 N(e_1)=(\lambda+a)e_1\\
            \hspace{14mm}+ce_2+\varepsilon\mathrm{i}a\,e_3\\
 N(e_2)=\lambda e_2\\
 N(e_3)=be_1+de_2\\
            \hspace{14mm}+(\lambda+\varepsilon\mathrm{i}b)e_3
 \end{array}
 \right.,
 \left\{\hspace{-2mm}\begin{array}{l}
S(e_1)=(\lambda-\varepsilon\mathrm{i}s_3)e_1\\
            \hspace{14mm}+s_2e_2+s_3e_3\\
S(e_2)=\lambda e_2\\
S(e_3)=s_3e_1+u_2e_2\\
            \hspace{14mm}+(\lambda+\varepsilon\mathrm{i}s_3)e_3
\end{array}
\right. .
\end{equation*}

\item Under the conditions $s_1\neq \lambda,s_3\neq 0,s_1\neq \lambda-\varepsilon\mathrm{i}s_3$,
    \begin{equation*}
   \left\{\hspace{-2mm} \begin{array}{l}
            \D(e_1)=a_1e_2\o e_2\\
             \D(e_2)=0 \\
             \D(e_3)=b_1e_2\o e_2\\
            \end{array}
            \right., ~~~
\left\{\hspace{-2mm}\begin{array}{l}
 N(e_1)=\lambda e_1+ce_2\\
 N(e_2)=\lambda e_2\\
 N(e_3)=de_2+\lambda e_3
 \end{array}
 \right.,
 \left\{\hspace{-2mm}\begin{array}{l}
S(e_1)=s_1e_1+s_2e_2+s_3e_3\\
S(e_2)=\lambda e_2\\
S(e_3)=-\frac{(\lambda-s_1)^2}{s_3}e_1+u_2e_2\\
            \hspace{14mm}+(2\lambda-s_1)e_3
\end{array}
\right. .
\end{equation*}

\item Under the conditions $s_1\neq \lambda,a\neq 0,s_1\neq \lambda+a, s_3\neq 0, s_1\neq \lambda-\varepsilon\mathrm{i}s_3$,
\begin{equation*}
   \left\{\hspace{-2mm} \begin{array}{l}
            \D(e_1)=\frac{s_3b_1}{\lambda-s_1}e_2\o e_2\\
             \D(e_2)=0 \\
             \D(e_3)=b_1e_2\o e_2\\
            \end{array}
            \right.\hspace{-2mm},
\left\{\hspace{-2mm}\begin{array}{l}
 N(e_1)=(\lambda+a)e_1+ce_2\\
\hspace{14mm}+\varepsilon\mathrm{i}a\,e_3\\
 N(e_2)=\lambda e_2\\
 N(e_3)=-\frac{as_3}{\lambda-s_1}e_1+de_2
 \\
\hspace{14mm}+(\lambda-\varepsilon\mathrm{i}\frac{as_3}{\lambda-s_1})e_3
 \end{array}
 \right.\hspace{-2mm}, 
 \left\{\hspace{-2mm}\begin{array}{l}
S(e_1)=s_1e_1+s_2e_2+s_3e_3\\
S(e_2)=\lambda e_2\\
S(e_3)=(\varepsilon\mathrm{i}a-\frac{(\lambda+a-s_1)(\lambda-s_1)}{s_3})e_1+u_2e_2\\
\hspace{14mm}+(2\lambda-s_1+a-\frac{\varepsilon\mathrm{i}as_3}{\lambda-s_1})e_3
\end{array}
\right.\hspace{-2mm}.
\end{equation*}

\item Under the conditions $b_1\neq 0,s_1\neq \lambda$,
\begin{equation*}
   \left\{\hspace{-2mm} \begin{array}{l}
            \D(e_1)=-\varepsilon\mathrm{i}b_1e_2\o e_2\\
             \D(e_2)=0 \\
             \D(e_3)=b_1e_2\o e_2\\
            \end{array}
            \right. ,~~~
\left\{\hspace{-2mm}\begin{array}{l}
 N(e_1)=(\lambda+a)e_1+ce_2+\varepsilon\mathrm{i}a\,e_3\\
 N(e_2)=\lambda e_2\\
 N(e_3)=be_1+de_2+(\lambda+\varepsilon\mathrm{i}b)e_3
 \end{array}
 \right., 
 \left\{\hspace{-2mm}\begin{array}{l}
S(e_1)=s_1e_1+s_2e_2\\
S(e_2)=s_1 e_2\\
S(e_3)=u_2e_2+s_1e_3
\end{array}
\right. .
\end{equation*}

\item Under the conditions $b_1\neq 0,a\neq 0,u_1\neq 0$,
\begin{equation*}
   \left\{\hspace{-2mm} \begin{array}{l}
            \D(e_1)=-\varepsilon\mathrm{i}b_1e_2\o e_2\\
             \D(e_2)=0 \\
             \D(e_3)=b_1e_2\o e_2\\
            \end{array}
            \right. ,~~
\left\{\hspace{-2mm}\begin{array}{l}
 N(e_1)=(\lambda+a)e_1\\
\hspace{14mm}+ce_2+\varepsilon\mathrm{i}a\,e_3\\
 N(e_2)=\lambda e_2\\
 N(e_3)=de_2+\lambda e_3
 \end{array}
 \right. , 
 \left\{\hspace{-2mm}\begin{array}{l}
S(e_1)=(\lambda+a)e_1+s_2e_2\\
S(e_2)=(\lambda+a) e_2\\
S(e_3)=u_1e_1+u_2e_2+(\lambda+a)e_3
\end{array}
\right. .
\end{equation*}

\item Under the conditions $b_1\neq 0,s_1\neq \lambda$, \begin{equation*}
   \left\{\hspace{-2mm} \begin{array}{l}
            \D(e_1)=-\varepsilon\mathrm{i}b_1e_2\o e_2\\
             \D(e_2)=0 \\
             \D(e_3)=b_1e_2\o e_2\\
            \end{array}
            \right. , ~~~
\left\{\hspace{-2mm}\begin{array}{l}
 N(e_1)=(\lambda+a)e_1+ce_2+\varepsilon\mathrm{i}a\,e_3\\
 N(e_2)=\lambda e_2\\
 N(e_3)=be_1+de_2+(\lambda+\varepsilon\mathrm{i}b)e_3
 \end{array}
 \right., 
 \left\{\hspace{-2mm}\begin{array}{l}
S(e_1)=s_1e_1+s_2e_2\\
S(e_2)=s_1 e_2\\
S(e_3)=\varepsilon\mathrm{i}(s_1-\lambda)e_1\\
\hspace{14mm}+u_2e_2+\lambda e_3
\end{array}
\right. .
\end{equation*}

\item Under the conditions $b_1\neq 0,\mu\neq \lambda,s_1\neq \mu$, \begin{equation*}
   \left\{\hspace{-2mm} \begin{array}{l}
            \D(e_1)=-\varepsilon\mathrm{i}b_1e_2\o e_2\\
             \D(e_2)=0 \\
             \D(e_3)=b_1e_2\o e_2\\
            \end{array}
            \right. , ~~~
\left\{\hspace{-2mm}\begin{array}{l}
 N(e_1)=(\lambda+a)e_1\\
\hspace{14mm}+ce_2+\varepsilon\mathrm{i}a\,e_3\\
 N(e_2)=\lambda e_2\\
 N(e_3)=be_1+de_2\\
\hspace{14mm}+(\lambda+\varepsilon\mathrm{i}b)e_3
 \end{array}
 \right., 
 \left\{\hspace{-2mm}\begin{array}{l}
S(e_1)=s_1e_1+s_2e_2\\
\hspace{14mm}+(s_1-\mu)\varepsilon\mathrm{i} e_3\\
S(e_2)=\mu e_2\\
S(e_3)=(s_1-\lambda)\varepsilon\mathrm{i}e_1+u_2e_2\\
\hspace{14mm}+(\mu-s_1+\lambda)e_3
\end{array}
\right. .
\end{equation*}

\item Under the conditions $b_1\neq 0,s_3\neq 0,b\neq 0$, \begin{equation*}
   \left\{\hspace{-2mm} \begin{array}{l}
            \D(e_1)=-\varepsilon\mathrm{i}b_1 e_2\o e_2\\
             \D(e_2)=0 \\
             \D(e_3)=b_1e_2\o e_2\\
            \end{array}
            \right. , ~~~
\left\{\hspace{-2mm}\begin{array}{l}
 N(e_1)=\lambda e_1+ce_2\\
 N(e_2)=\lambda e_2\\
 N(e_3)=be_1+de_2\\
\hspace{14mm}+(\lambda+\varepsilon\mathrm{i}b)e_3
 \end{array}
 \right., 
 \left\{\hspace{-2mm}\begin{array}{l}
S(e_1)=(\lambda+\varepsilon\mathrm{i}b)e_1+s_2e_2\\
\hspace{14mm}+s_3e_3\\
S(e_2)=(\lambda+\varepsilon\mathrm{i}b) e_2\\
S(e_3)=u_2e_2+(\lambda+\varepsilon\mathrm{i}b)e_3
\end{array}
\right. .
\end{equation*}

\item Under the conditions $b_1\neq 0,a\neq 0,\lambda\neq \mu,\mu\neq s_1,\mu\neq \lambda+a$,\begin{equation*}
   \left\{\hspace{-2mm} \begin{array}{l}
            \D(e_1)=-\varepsilon\mathrm{i}b_1e_2\o e_2\\
             \D(e_2)=0 \\
             \D(e_3)=b_1e_2\o e_2\\
            \end{array}
            \right. ,~~~
\left\{\hspace{-2mm}\begin{array}{l}
 N(e_1)=(\lambda+a)e_1+ce_2\\
\hspace{14mm}+\varepsilon\mathrm{i}a\,e_3\\
 N(e_2)=\lambda e_2\\
 N(e_3)=\varepsilon\mathrm{i}(\lambda+a-\mu)e_1\\
\hspace{14mm}+de_2+(\mu-a)e_3
 \end{array}
 \right. , 
 \left\{\hspace{-2mm}\begin{array}{l}
S(e_1)=s_1e_1+s_2e_2\\
\hspace{14mm}-\varepsilon\mathrm{i}\frac{(\mu-s_1)(\lambda+a-\mu)}{a} e_3\\
S(e_2)=\mu e_2\\
S(e_3)=-\varepsilon\mathrm{i}\frac{(\mu-s_1)a}{\lambda+a-\mu}e_1\\
\hspace{14mm}+u_2e_2+(2\mu-s_1)e_3
\end{array}
\right. .
\end{equation*}

\item Under the conditions $a_1(1+\varepsilon\mathrm{i}\frac{u_1}{s_1-\lambda})\neq 0,s_1\neq \lambda$,\begin{equation*}
   \left\{\hspace{-2mm} \begin{array}{l}
            \D(e_1)=a_1e_2\o e_2\\
             \D(e_2)=0 \\
             \D(e_3)=\frac{a_1u_1}{s_1-\lambda}e_2\o e_2\\
            \end{array}
            \right. , 
\left\{\hspace{-2mm}\begin{array}{l}
 N(e_1)=\lambda e_1+ce_2\\
 N(e_2)=\lambda e_2\\
 N(e_3)=de_2+\lambda e_3
 \end{array}
 \right.,
 \left\{\hspace{-2mm}\begin{array}{l}
S(e_1)=s_1e_1+s_2e_2\\
S(e_2)=s_1 e_2\\
S(e_3)=u_1e_1+u_2e_2+\lambda e_3
\end{array}
\right. .
\end{equation*}

\item Under the conditions $a_1+\varepsilon\mathrm{i}b_1\neq 0,s_1\neq \lambda$, \begin{equation*}
   \left\{\hspace{-2mm} \begin{array}{l}
            \D(e_1)=a_1e_2\o e_2\\
             \D(e_2)=0 \\
             \D(e_3)=b_1e_2\o e_2\\
            \end{array}
            \right. , ~~~
\left\{\hspace{-2mm}\begin{array}{l}
 N(e_1)=\lambda e_1+ce_2\\
 N(e_2)=\lambda e_2\\
 N(e_3)=de_2+\lambda e_3
 \end{array}
 \right.,~~
 \left\{\hspace{-2mm}\begin{array}{l}
S(e_1)=s_1e_1+s_2e_2\\
S(e_2)=s_1 e_2\\
S(e_3)=u_2e_2+s_1e_3
\end{array}
\right. .
\end{equation*}

\item Under the conditions $b_1\neq 0,\mu\neq \lambda$, \begin{equation*}
   \left\{\hspace{-2mm} \begin{array}{l}
            \D(e_1)=0\\
             \D(e_2)=0 \\
             \D(e_3)=b_1e_2\o e_2\\
            \end{array}
            \right. , ~~~
\left\{\hspace{-2mm}\begin{array}{l}
 N(e_1)=\lambda e_1+ce_2\\
 N(e_2)=\lambda e_2\\
 N(e_3)=de_2+\lambda e_3
 \end{array}
 \right.,~~
 \left\{\hspace{-2mm}\begin{array}{l}
S(e_1)=\lambda e_1+s_2e_2\\
S(e_2)=\mu e_2\\
S(e_3)=u_1e_1+u_2e_2+\mu e_3
\end{array}
\right. .
\end{equation*}

\item Under the conditions $a_1(\mu-s_1+\varepsilon\mathrm{i}s_3)\neq 0,s_3\neq 0,\lambda\neq \mu$, \begin{equation*}
   \left\{\hspace{-2mm} \begin{array}{l}
            \D(e_1)=a_1e_2\o e_2\\
             \D(e_2)=0 \\
             \D(e_3)=\frac{a_1(\mu-s_1)}{s_3}e_2\o e_2\\
            \end{array}
            \right.,
\left\{\hspace{-2mm}\begin{array}{l}
 N(e_1)=\lambda e_1+ce_2\\
 N(e_2)=\lambda e_2\\
 N(e_3)=de_2+\lambda e_3
 \end{array}
 \right., 
 \left\{\hspace{-2mm}\begin{array}{l}
S(e_1)=s_1e_1+s_2e_2+s_3e_3\\
S(e_2)=\mu e_2\\
S(e_3)=-\frac{(\lambda-s_1)(\mu-s_1)}{s_3}e_1+u_2e_2\\
\hspace{14mm}+(\lambda+\mu-s_1)e_3
\end{array}
\right. .
\end{equation*}
\end{enumerate}
\end{enumerate}
\end{enumerate}
\end{thm}

\subsection{Examples of braided Nijenhuis Jacobi-Jordan bialgebras}
\label{subsec:braided-examples}
 We illustrate Section~\ref{sec:braided-bialgebras} through concrete two-dimensional braided examples. These exhibit the representations, corepresentations and structure operators explicitly.
\begin{ex} Let $(A,\cdot)$ be a 2-dimensional Jacobi-Jordan algebra, where $\cdot$ is given by
 \begin{tabular}{r|cc}
          $\cdot$ & $e_1$  & $e_2$  \\
          \hline
           $e_1$ & $e_2$  & $0$  \\
           $e_2$ & $0$  &  $0$   \\
        \end{tabular} ,
and $(V,\circ)$ is a two-dimensional Jacobi-Jordan algebra, where $\circ$ is given by
 \begin{tabular}{r|cc}
          $\circ$ & $v_1$  & $v_2$  \\
          \hline
           $v_1$ & $v_2$  & $0$  \\
           $v_2$ & $0$  &  $0$   \\
        \end{tabular}.
The following four parameter families give braided Nijenhuis Jacobi-Jordan bialgebras $(((V,\circ,\nabla),\rho,\vp),\a,\b)$ in ${}_{((A,\cdot,\D),N,S)}^{((A,\cdot,\D),N,S)}\mathcal{CM}$ with nontrivial action and coaction. Here $a_1,l_1,k_1,$ $r_1,b_t,c_t,i_t,j_t$ ($t=1,2$) denote scalar parameters.
\begin{enumerate}[(I)]
\item
 We define $\D:A\rightarrow A\o A$, $N,S:A\rightarrow A$ by
 \begin{equation*}\left\{ 
            \begin{aligned}
            \D(e_1)&=a_1e_2\o e_2\\
             \D(e_2)&=0 \\
            \end{aligned}
            \right. ~(a_1\neq 0),~~
            \left\{\hspace{-2mm}\begin{array}{l}
             N(e_1)=b_1e_1+b_2e_2\\
             N(e_2)=b_1e_2 \\
            \end{array}\right.,~~
            \left\{\hspace{-2mm}\begin{array}{l}
             S(e_1)=b_1e_1+c_1e_2\\
             S(e_2)=b_1e_2 \\
            \end{array}\right. .  \end{equation*}
Then $((A,\cdot,\D),N,S)$ is a Nijenhuis Jacobi-Jordan bialgebra.
Based on this Nijenhuis Jacobi-Jordan bialgebra, we define $\nabla:V\rightarrow V \o V$, $\a,\b:V\rightarrow V$, $\rho:A\rightarrow \End(V)$, $\vp:V\rightarrow A\o V$ by
 \begin{equation*}\left\{ 
            \begin{aligned}
            \nabla(v_1)&=k_1v_2\o v_2\\
             \nabla(v_2)&=0 \\
            \end{aligned}
            \right. ~(k_1\neq 0),~~
            \left\{\hspace{-2mm}\begin{array}{l}
             \a(v_1)=b_1v_1+i_1v_2\\
             \a(v_2)=b_1v_2 \\
            \end{array}\right.  ,~~~
            \left\{\hspace{-2mm}\begin{array}{l}
             \b(v_1)=j_1v_1+j_2v_2\\
             \b(v_2)=j_1v_2 \\
            \end{array}\right. ,~  \end{equation*}
            \begin{equation*}
            \left\{\hspace{-2mm}\begin{array}{l}
             \rho(e_1)v_1=l_1v_2\\
              \rho(e_1)v_2=0\\
              \rho(e_2)v_1=0\\
              \rho(e_2)v_2=0\\
            \end{array}\right. ~(l_1\neq 0),~~~~
            \left\{\hspace{-2mm}\begin{array}{l}
             \vp(v_1)=r_1e_2\o v_2\\
             \vp(v_2)=0\\
            \end{array}\right. ~(r_1\neq 0).  \end{equation*}
Then $(((V,\circ,\nabla),\rho,\vp),\a,\b)$ is a braided Nijenhuis Jacobi-Jordan bialgebra in ${}_{((A,\cdot,\D),N,S)}^{((A,\cdot,\D),N,S)}\mathcal{CM}$.
\item
 We define $\D:A\rightarrow A\o A$, $N,S:A\rightarrow A$ by
 \begin{equation*}\left\{ 
            \begin{aligned}
            \D(e_1)&=a_1e_2\o e_2\\
             \D(e_2)&=0 \\
            \end{aligned}
            \right. ~(a_1\neq 0), \hspace{1mm}
            \left\{\hspace{-2mm}\begin{array}{l}
             N(e_1)=b_1e_1+b_2e_2\\
             N(e_2)=b_1e_2 \\
            \end{array}\right.  ,~~~\left\{\hspace{-2mm}\begin{array}{l}
             S(e_1)=c_1e_1+c_2e_2\\
             S(e_2)=c_1e_2 \\
            \end{array}\right. ~(c_1\neq b_1).  \end{equation*}
Then $((A,\cdot,\D),N,S)$ is a Nijenhuis Jacobi-Jordan bialgebra.
Based on this Nijenhuis Jacobi-Jordan bialgebra, we define $\nabla:V\rightarrow V \o V$, $\a,\b:V\rightarrow V$, $\rho:A\rightarrow \End(V)$, $\vp:V\rightarrow A\o V$ by
 \begin{equation*}\left\{ 
            \begin{aligned}
            \nabla(v_1)&=k_1v_2\o v_2\\
             \nabla(v_2)&=0 \\
            \end{aligned}
            \right. ~(k_1\neq 0),~~\left\{\hspace{-2mm}\begin{array}{l}
             \a(v_1)=c_1v_1+i_1v_2\\
             \a(v_2)=c_1v_2 \\
            \end{array}\right. ~(c_1\neq b_1) , ~~~\left\{\hspace{-2mm}\begin{array}{l}
             \b(v_1)=b_1v_1+j_1v_2\\
             \b(v_2)=b_1v_2 \\
            \end{array}\right. , \end{equation*}
\begin{equation*}
            \left\{\hspace{-2mm}\begin{array}{l}
             \rho(e_1)v_1=l_1v_2\\
              \rho(e_1)v_2=0\\
              \rho(e_2)v_1=0\\
              \rho(e_2)v_2=0\\
            \end{array}\right. ~(l_1\neq 0),~~~~\left\{\hspace{-2mm}\begin{array}{l}
             \vp(v_1)=r_1e_2\o v_2\\
             \vp(v_2)=0\\
            \end{array}\right. ~(r_1\neq 0) . \end{equation*}
Then $(((V,\circ,\nabla),\rho,\vp),\a,\b)$ is a braided Nijenhuis Jacobi-Jordan bialgebra in ${}_{((A,\cdot,\D),N,S)}^{((A,\cdot,\D),N,S)}\mathcal{CM}$.

\item
 We define $\D:A\rightarrow A\o A$, $N,S:A\rightarrow A$ by
 \begin{equation*}\left\{ 
            \begin{aligned}
            \D(e_1)&=a_1e_2\o e_2\\
             \D(e_2)&=0 \\
            \end{aligned}
            \right. ~(a_1\neq 0),~~
            \left\{\hspace{-2mm}\begin{array}{l}
             N(e_1)=b_1e_1+b_2e_2\\
             N(e_2)=b_1e_2 \\
            \end{array}\right.,~~\left\{\hspace{-2mm}\begin{array}{l}
             S(e_1)=c_1e_1+c_2e_2\\
             S(e_2)=c_1e_2 \\
            \end{array}\right. ~(c_1\neq b_1).  \end{equation*}
Then $((A,\cdot,\D),N,S)$ is a Nijenhuis Jacobi-Jordan bialgebra.
Based on this Nijenhuis Jacobi-Jordan bialgebra, we define $\nabla:V\rightarrow V \o V$, $\a,\b:V\rightarrow V$, $\rho:A\rightarrow \End(V)$, $\vp:V\rightarrow A\o V$ by
 \begin{equation*}\left\{ 
            \begin{aligned}
            \nabla(v_1)&=k_1v_2\o v_2\\
             \nabla(v_2)&=0 \\
            \end{aligned}
            \right. ~(k_1\neq 0),~~~
            \left\{\hspace{-2mm}\begin{array}{l}
             \a(v_1)=b_1v_1+i_1v_2\\
             \a(v_2)=b_1v_2 \\
            \end{array}\right.  ,~~~\left\{\hspace{-2mm}\begin{array}{l}
             \b(v_1)=c_1v_1+j_1v_2\\
             \b(v_2)=c_1v_2 \\
            \end{array}\right.~(c_1\neq b_1) ,  \end{equation*}
\begin{equation*}\left\{\hspace{-2mm}\begin{array}{l}
             \rho(e_1)v_1=l_1v_2\\
              \rho(e_1)v_2=0\\
              \rho(e_2)v_1=0\\
              \rho(e_2)v_2=0\\
            \end{array}\right. ~(l_1\neq 0),  \hspace{1mm}
            \left\{\hspace{-2mm}\begin{array}{l}
             \vp(v_1)=r_1e_2\o v_2\\
             \vp(v_2)=0\\
            \end{array}\right. ~(r_1\neq 0).  \end{equation*}
Then $(((V,\circ,\nabla),\rho,\vp),\a,\b)$ is a braided Nijenhuis Jacobi-Jordan bialgebra in ${}_{((A,\cdot,\D),N,S)}^{((A,\cdot,\D),N,S)}\mathcal{CM}$.
\item
 We define $\D:A\rightarrow A\o A$, $N,S:A\rightarrow A$ by
 \begin{equation*}\left\{ 
            \begin{aligned}
            \D(e_1)&=a_1e_2\o e_2\\
             \D(e_2)&=0 \\
            \end{aligned}
            \right. ~(a_1\neq 0), \hspace{1mm}
            \left\{\hspace{-2mm}\begin{array}{l}
             N(e_1)=b_1e_1+b_2e_2\\
             N(e_2)=b_1e_2 \\
            \end{array}\right.  , ~~~\left\{\hspace{-2mm}\begin{array}{l}
             S(e_1)=b_1e_1+c_1e_2\\
             S(e_2)=b_1e_2 \\
            \end{array}\right. .  \end{equation*}
Then $((A,\cdot,\D),N,S)$ is a Nijenhuis Jacobi-Jordan bialgebra.
Based on this Nijenhuis Jacobi-Jordan bialgebra, we define $\nabla:V\rightarrow V \o V$, $\a,\b:V\rightarrow V$, $\rho:A\rightarrow \End(V)$, $\vp:V\rightarrow A\o V$ by
 \begin{equation*}\left\{ 
            \begin{aligned}
            \nabla(v_1)&=k_1v_2\o v_2\\
             \nabla(v_2)&=0 \\
            \end{aligned}
            \right. ~(k_1\neq 0), \hspace{1mm}
            \left\{\hspace{-2mm}\begin{array}{l}
             \a(v_1)=i_1v_1+i_2v_2\\
             \a(v_2)=i_1v_2 \\
            \end{array}\right. ~(i_1\neq b_1) ,~~~\left\{\hspace{-2mm}\begin{array}{l}
             \b(v_1)=b_1v_1+j_1v_2\\
             \b(v_2)=b_1v_2 \\
            \end{array}\right. , \end{equation*}
\begin{equation*}
            \left\{\hspace{-2mm}\begin{array}{l}
             \rho(e_1)v_1=l_1v_2\\
              \rho(e_1)v_2=0\\
              \rho(e_2)v_1=0\\
              \rho(e_2)v_2=0\\
            \end{array}\right. ~(l_1\neq 0),\left\{\hspace{-2mm}\begin{array}{l}
             \vp(v_1)=r_1e_2\o v_2\\
             \vp(v_2)=0\\
            \end{array}\right. ~(r_1\neq 0) . \end{equation*}
Then $(((V,\circ,\nabla),\rho,\vp),\a,\b)$ is a braided Nijenhuis Jacobi-Jordan bialgebra in ${}_{((A,\cdot,\D),N,S)}^{((A,\cdot,\D),N,S)}\mathcal{CM}$.
\end{enumerate}
\end{ex}

\begin{ex}We next consider an example with nonzero comultiplication.
Let $\l,\gamma,\kappa,b_1,l_1,k_1$ and $i_t,j_t$ ($t=1,2$) be parameters, and set $r=\l e_1\o e_2+\gamma e_2\o e_1+\kappa e_2\o e_2$.
The resulting $((A,\cdot,\D_{r}),N,S)$ is a quasitriangular Nijenhuis Jacobi-Jordan bialgebra with the following maps $\D_{r}: A\rightarrow A\o A$, $N:A\rightarrow A$, and $S:A\rightarrow A$:
 \begin{equation*}\left\{\hspace{-2mm}\begin{array}{l}
             \D_{r}(e_1)=(\lambda-\gamma)e_2\o e_2\\
             \D_{r}(e_2)=0 \\
            \end{array}\right. (\lambda^2+\gamma^2-\lambda\gamma=0), \hspace{1mm}
            \left\{\hspace{-2mm}\begin{array}{l}
             N(e_1)=b_1e_1\\
             N(e_2)=b_1e_2 \\
            \end{array}\right.  ,  \left\{\hspace{-2mm}\begin{array}{l}
             S(e_1)=b_1e_1\\
             S(e_2)=b_1e_2 \\
            \end{array}\right..  \end{equation*}
 The following two parameter families give braided Nijenhuis Jacobi-Jordan bialgebras $(((V,\circ,\nabla),$ $\rho),\a,\b)$ in ${}_{((A,\cdot,\D_r),N,S)}\mathcal{CM}$ with a nontrivial representation $\rho$.
 \begin{enumerate}[(I)]
 \item We define $\nabla:V\rightarrow V \o V$, $\a,\b:V\rightarrow V$, $\rho:A\rightarrow \End(V)$ by
 \begin{equation*}\left\{ 
            \begin{aligned}
            \nabla(v_1)&=k_1v_2\o v_2\\
             \nabla(v_2)&=0 \\
            \end{aligned}
            \right. ~(k_1\neq 0), \hspace{1mm}
            \left\{\hspace{-2mm}\begin{array}{l}
             \a(v_1)=b_1v_1+i_1v_2\\
             \a(v_2)=b_1v_2 \\
            \end{array}\right.  , \end{equation*}
 \begin{equation*}\left\{\hspace{-2mm}\begin{array}{l}
             \b(v_1)=j_1v_1+j_2v_2\\
             \b(v_2)=j_1v_2 \\
            \end{array}\right. ,  \hspace{1mm}
            \left\{\hspace{-2mm}\begin{array}{l}
             \rho(e_1)v_1=l_1v_2\\
              \rho(e_1)v_2=0\\
              \rho(e_2)v_1=0\\
              \rho(e_2)v_2=0\\
            \end{array}\right. ~(l_1\neq 0).  \end{equation*}
Then $(((V,\circ,\nabla),\rho),\a,\b)$ is a braided Nijenhuis Jacobi-Jordan bialgebra in ${}_{((A,\cdot,\D_{r}),N,S)}\mathcal{CM}$.
\item We define $\nabla:V\rightarrow V \o V$, $\a,\b:V\rightarrow V$,  $\rho:A\rightarrow \End(V)$ by
 \begin{equation*}\left\{ 
            \begin{aligned}
            \nabla(v_1)&=k_1v_2\o v_2\\
             \nabla(v_2)&=0 \\
            \end{aligned}
            \right. ~(k_1\neq 0), \hspace{1mm}
            \left\{\hspace{-2mm}\begin{array}{l}
             \a(v_1)=i_1v_1+i_2v_2\\
             \a(v_2)=i_1v_2 \\
            \end{array}\right.~(b_1\neq i_1)  , \end{equation*}
 \begin{equation*}\left\{\hspace{-2mm}\begin{array}{l}
             \b(v_1)=b_1v_1+j_1v_2\\
             \b(v_2)=b_1v_2 \\
            \end{array}\right. ,  \hspace{1mm}
            \left\{\hspace{-2mm}\begin{array}{l}
             \rho(e_1)v_1=l_1v_2\\
              \rho(e_1)v_2=0\\
              \rho(e_2)v_1=0\\
              \rho(e_2)v_2=0\\
            \end{array}\right. ~(l_1\neq 0).  \end{equation*}
Then $(((V,\circ,\nabla),\rho),\a,\b)$ is a braided Nijenhuis Jacobi-Jordan bialgebra in ${}_{((A,\cdot,\D_{r}),N,S)}\mathcal{CM}$.
\end{enumerate}
\end{ex}

\section{Conclusion}\label{sec:conclusion}
We have developed a crossed module approach to braided Nijenhuis Jacobi--Jordan bialgebras and studied bosonisation, transmutation and finite-dimensional duality, including a factorisable self-duality result. Starting from the nonzero two- and three-dimensional Jacobi--Jordan algebra types classified by Burde and Fialowski~\cite{BF}, we have determined compatible coproducts, quasitriangular structures and Nijenhuis data over $\mathbb{C}$, yielding classifications of the corresponding Nijenhuis Jacobi-Jordan bialgebra structures in these two dimensions. We have also constructed explicit two-dimensional braided examples. Further questions include extending the classifications to higher dimensions, reducing the parameter families under bialgebra isomorphisms and constructing further factorisable examples.

\medskip

\bigskip
\noindent{\bf Acknowledgments.}
This work is supported by National Natural Science Foundation of China (No. 12471033).

\smallskip

\noindent
{\bf Declaration of interests.} The authors have no conflicts of interest to disclose.

\noindent
{\bf Data availability.} Data sharing is not applicable as no data were created or analyzed.

\noindent
{\bf AI statement.} AI was used to assist the authors in correcting grammar and
spelling.

\end{document}